\documentclass[11pt]{amsart}
\usepackage{amssymb,amsmath}
\usepackage[margin=30mm]{geometry}
\usepackage{array}
\usepackage{tikz}
\usetikzlibrary{arrows.meta,calc}
\usepackage[colorlinks=true,linkcolor=blue,citecolor=blue,urlcolor=blue]{hyperref}

\newtheorem{theorem}{Theorem}[section]
\newtheorem{lemma}[theorem]{Lemma}
\newtheorem{corollary}[theorem]{Corollary}
\newtheorem{proposition}[theorem]{Proposition}

\newtheorem{claim}{Claim}[section]
\newtheorem*{conjecture*}{Conjecture}
\theoremstyle{definition}
\newtheorem{definition}[theorem]{Definition}

\newcommand{\R}{\mathbb{R}}
\newcommand{\Leb}{\mathrm{Leb}}

\title{Sets of critical values and a conjecture of Yomdin}
\author{Tomoo Yokoyama}
\address{Department of Mathematics, Faculty of Science, Saitama University, Shimo-Okubo 255, Sakura-ku, Saitama, 338-8570 Japan}
\address{Department of Mathematics and Statistics, McMaster University, 1280 Main Street West, Hamilton, Ontario L8S 4K1, Canada}
\address{The Fields Institute for Research in Mathematical Sciences, 222 College Street, Toronto, Ontario M5T 3J1, Canada}
\email{tyokoyama@rimath.saitama-u.ac.jp}
\thanks{The author was partially supported by JSPS KAKENHI Grant Number JP24K06733.}
\date{\today}

\begin{document}

\begin{abstract}
By the theorem of Morse and Sard, the set of the critical values of a $C^k$ function on an $n$-dimensional manifold has Lebesgue measure zero if $k \geq n$.
Which subsets of the real line are contained in such sets of critical values?
For $k > n$, Yomdin conjectured that a compact subset of the real line is the set of the critical values of such a function on a compact manifold if and only if its $n/k$-spread is finite, which is known for $n = 1$.
We show that this conjecture is false for any integers $k > n \geq 2$, and that the converse of the theorem of Morse and Sard does not hold for $k = n \geq 2$: there is a compact subset of the real line of Lebesgue measure zero which is not contained in the set of the critical values of any $C^n$ function on any $n$-dimensional manifold.
In place of the spread, we introduce numbers defined by successive divisions of finite subsets, and we show that, for any integers $n \geq 2$ and $k \geq 2$, a compact subset of the real line is the set of the critical values of a $C^k$ function on a compact $n$-dimensional manifold if and only if these numbers for its finite subsets are bounded; for non-compact manifolds, the subsets contained in the sets of the critical values are the subsets of countable unions of such compact subsets.
\end{abstract}

\maketitle

\section{Introduction}

By the theorem of Morse and Sard, the set of the critical values of a $C^k$ function on an $n$-dimensional manifold has Lebesgue measure zero if $k \geq n$.
Yomdin asked for a necessary and sufficient condition for a compact subset of $\R$ to be the set of the critical values of a $C^k$ function on a compact $n$-dimensional manifold, showed that the finiteness of the $n/k$-spread is necessary for $k > n$ \cite[Theorem~3.2]{YomdinSpread}, and stated the following conjecture, which goes back to his preprint of 1982 cited in \cite{BatesNorton}.

\begin{conjecture*}[Yomdin {\cite[Section~3]{YomdinSpread}}]
For any integers $k > n \geq 1$, a compact subset of $\R$ is the set of the critical values of a $C^k$ function on a compact $n$-dimensional manifold if and only if its $n/k$-spread is finite.
\end{conjecture*}

In \cite{BatesNorton}, the conjecture is stated in the following form: for $k > n$, a compact subset $A \subsetneq \R$ is the set of the critical values of a $C^k$ function on $\R^n$ whose derivative has compact support if and only if $A$ has Lebesgue measure zero and the sum of the $n/k$-th powers of the lengths of the bounded connected components of $\R - A$ is finite.
Here, for any subsets $X$ and $Y$ of a set, we write $X \setminus Y := \{ x \in X \mid x \notin Y \}$, and we write $X - Y := X \setminus Y$ if $Y \subseteq X$.
For $n = 1$, the conjecture is true \cite[Theorem~3.1]{YomdinSpread}, \cite[Theorem~1]{BatesNorton}, and the case $n = 1$ goes back to Kaufman \cite[Theorems~1 and~2]{Kaufman}; the case $n \geq 2$ is stated as an open question in \cite{BatesNorton}.
The statement \cite[Theorem~1]{BatesNorton} is also for the $C^k$ functions of one variable whose $k$-th derivatives are locally $\kappa$-H\"older for $\kappa \in (0,1)$, with the exponent $1/(k+\kappa)$ in place of $1/k$.
In \cite{Ainouline}, the conjecture is stated for $k \geq n$.
In this paper, we show that the conjecture is false for any $n \in \mathbb{Z}_{\geq 2}$.

In this paper, manifolds are second countable and may have boundary.

\begin{theorem}\label{cor:spread}
The following statements hold for any $n \in \mathbb{Z}_{\geq 2}$:
\begin{enumerate}
\item For any integer $k > n$, there is a compact subset $A \subsetneq \R$ of Lebesgue measure zero with finite $n/k$-spread which is not contained in the set of the critical values of any $C^k$ function on any $n$-dimensional $C^\infty$ manifold.
\item There is a compact subset $A \subsetneq \R$ of Lebesgue measure zero which is not contained in the set of the critical values of any $C^n$ function on any $n$-dimensional $C^\infty$ manifold.
\end{enumerate}
\end{theorem}

The known results and the results of this paper on the conjecture are summarized in Table~\ref{tab:intro}, and the relations of Theorem~\ref{cor:spread} and its consequences to the statements in the literature are summarized in Table~\ref{tab:literature}.
For any $n \in \mathbb{Z}_{\geq 2}$, there is a countable compact subset of $\R$ which is not contained in the set of the critical values of any $C^n$ function on any compact $n$-dimensional manifold (Corollary~\ref{cor:countable}), and, for any integer $k > n$, there is a countable compact subset of $\R$ with finite $n/k$-spread which is not contained in the set of the critical values of any $C^k$ function on any compact $n$-dimensional manifold (Corollary~\ref{cor:countablespread}).
For $n = 1$, there is no such subset by Table~\ref{tab:intro}, whereas the countable compact subset $\{0\} \cup \{ 1/m \mid m \in \mathbb{Z}_{\geq 1} \}$ is not contained in the set of the critical values of any $C^2$ function on $\R$ whose derivative has bounded support \cite[Section~1.2]{BatesNorton}.

\begin{table}[t]
\centering
\small
\renewcommand{\arraystretch}{1.35}
\begin{tabular}{l|>{\raggedright\arraybackslash}p{4.6cm}|>{\raggedright\arraybackslash}p{5.6cm}}
 & $k = n$ & $k > n$ \\ \hline
condition on $A$ & Lebesgue measure zero & finite $n/k$-spread \\ \hline
$n = 1$ & necessary (Morse and Sard) and sufficient (Proposition~\ref{prop:sum}) & necessary and sufficient (Yomdin \cite[Theorem~3.1]{YomdinSpread}, Bates and Norton \cite[Theorem~1]{BatesNorton}; see also Kaufman \cite[Theorems~1 and~2]{Kaufman}) \\ \hline
$n \geq 2$ & necessary (Morse and Sard) and not sufficient (Theorem~\ref{cor:spread}~(2)) & necessary (Yomdin \cite[Theorem~3.2]{YomdinSpread}) and not sufficient (Theorem~\ref{cor:spread}~(1))
\end{tabular}
\caption{The conditions on a non-empty compact subset $A \subsetneq \R$ for $A$ to be the set of the critical values of a $C^k$ function on an $n$-dimensional manifold, where the classes of the functions are those in the statements cited in the table.}
\label{tab:intro}
\end{table}

\begin{table}[t]
\centering
\small
\renewcommand{\arraystretch}{1.35}
\begin{tabular}{>{\raggedright\arraybackslash}p{3.4cm}|>{\raggedright\arraybackslash}p{5.5cm}|>{\raggedright\arraybackslash}p{3.5cm}}
source & statement & this paper \\ \hline
\cite{YomdinSpread}, \cite{BatesNorton} (conjecture) & finite $n/k$-spread $\Rightarrow$ $A$ is a set of critical values, for $k > n$ & false for $k > n \geq 2$ (Theorem~\ref{cor:spread}~(1)) \\ \hline
\cite{Ainouline} (conjecture) & the form for $k = n$ & false for $k = n \geq 2$ (Theorem~\ref{cor:spread}~(2)) \\ \hline
\cite[Theorem~2.12]{YomdinComte} (stated without proof) & finite $n/k$-spread $\Leftrightarrow$ $A$ is contained in a set of critical values & ``$\Rightarrow$'' is false for $k > n \geq 2$ (Theorem~\ref{cor:spread}~(1)) \\ \hline
\cite[Theorem~1.5]{YomdinNear} & entropy dimension less than $n/k$ $\Rightarrow$ $A$ is contained in a set of critical values & contained in Corollary~\ref{cor:entropy} for $n \geq 2$, $k \geq 2$
\end{tabular}
\caption{Statements in the literature and the corresponding results of this paper, where $A \subsetneq \R$ is a compact subset (a bounded subset in the last row) and the sets of critical values are those of $C^k$ functions of $n$ variables in the classes of the sources. The statement \cite[Theorem~2.12]{YomdinComte}, for the $C^k$ functions on the ball $B^n \subsetneq \R^n$, is stated there as a result, without proof, with references to a preprint of Yomdin in 1983 with the same title as \cite{YomdinSpread} and to \cite{BatesNorton}. The entropy dimension is the infimum of the numbers $\gamma > 0$ such that the minimal number of the intervals of length $2\varepsilon$ covering the subset is bounded by a constant multiple of $\varepsilon^{-\gamma}$ for any $\varepsilon \in (0,1]$.}
\label{tab:literature}
\end{table}

The subsets in Theorem~\ref{cor:spread} are Cantor subsets $K_g$ of $\R$ defined in Section~\ref{sec:results}.
For any $n \in \mathbb{Z}_{\geq 2}$, we characterize the subsets $K_g$ contained in the set of the critical values of a $C^k$ function of $n$ variables, and of a function of $n$ variables whose $k$-th derivative is locally H\"older continuous (Theorem~\ref{thm:nec}).
Any of these subsets is the set of the critical values of a compactly supported function of the same class on any $n$-dimensional manifold (Theorem~\ref{thm:suff}).

The characterization for the subsets $K_g$ is obtained from maps of the subsets into $\R^n$ (Corollary~\ref{cor:dictionary}).
For arbitrary compact subsets of $\R$, we characterize the existence of such maps by numbers $T_{n,\beta}(F)$ of the finite subsets $F$ of the subsets, which are defined by successive divisions of $F$ (Definition~\ref{def:T}).

\begin{theorem}\label{thm:mapchar}
For any $n \in \mathbb{Z}_{\geq 2}$, any $\beta > 1$, and any non-empty compact subset $A \subsetneq \R$, the following conditions are equivalent:
\begin{enumerate}
\item There are a map $e \colon A \to \R^n$ whose image is bounded and a number $C > 0$ with $\vert t - t'\vert \leq C\,\vert e(t) - e(t')\vert^{\beta}$ for any $t, t' \in A$.
\item The supremum of the numbers $T_{n,\beta}(F)$ for the non-empty finite subsets $F \subseteq A$ is finite.
\end{enumerate}
\end{theorem}

The numbers $T_{n,\beta}(F)$ are defined only by the diameters of subsets of $F$, without maps into $\R^n$, and are computed by a finite recursion.
For the subsets $K_g$, the supremum in the condition (2) is at least half of an explicit sum and at most the same sum (Proposition~\ref{prop:TKg}).
The results on sets of critical values in terms of the condition (2) are summarized in Table~\ref{tab:critical}.

\begin{table}[t]
\centering
\small
\renewcommand{\arraystretch}{1.35}
\begin{tabular}{l|l|l|l}
manifold & $n$, $k + \kappa$ & statement & Theorem \\ \hline
any & $n \geq 1$, any $k + \kappa$ & $(\mathrm{T}) \Rightarrow A = f(\mathrm{Crit}(f))$ & \ref{thm:equal} \\ \hline
compact & $n \geq 2$, $k + \kappa > 1$ & $A = f(\mathrm{Crit}(f)) \Leftrightarrow A \subseteq f(\mathrm{Crit}(f)) \Leftrightarrow (\mathrm{T})$ & \ref{thm:contained} \\ \hline
non-compact & $n \geq 2$, $k + \kappa > 1$ & $A \subseteq f(\mathrm{Crit}(f)) \Leftrightarrow A \subseteq \bigcup_{i} A_i$, $(\mathrm{T})$ for any $A_i$ & \ref{thm:noncompact}
\end{tabular}
\caption{Results on sets of critical values, where $A \subseteq \R$ is a non-empty compact subset (a non-empty subset in the last row), $(\mathrm{T})$ is the condition (2) in Theorem~\ref{thm:mapchar} for $\beta = k + \kappa$, the subsets $A_i$ are non-empty compact subsets of $\R$, and each formula with $f$ means that it holds for some function $f$ on the manifold of class $C^{k,\kappa}$ in the sense of Definition~\ref{def:class}.}
\label{tab:critical}
\end{table}

\begin{figure}[t]
\centering
\begin{tikzpicture}[
  box/.style={draw, rounded corners=2pt, align=center, text width=3.25cm, inner sep=3pt, font=\small},
  arr/.style={-{Stealth[length=2mm]}, shorten >=1pt, shorten <=1pt}]
\node[box] (norton) at (3.95,0) {Lemma~\ref{thm:norton}\\ \emph{theorem of Norton}};
\node[box] (per) at (7.9,0.35) {Lemmas~\ref{nec:fact:perimeter}, \ref{nec:lem:C},\\ Proposition~\ref{prop:Tnec},\\ Corollary~\ref{cor:Tnec}\\ \emph{minimal perimeter,}\\ \emph{numbers \mbox{$T_{n,\beta}$}}};
\node[box] (place) at (11.85,0) {Lemmas~\ref{lem:supergen}, \ref{lem:super}, and \ref{lem:split}\\ \emph{construction}\\ \emph{of maps by boxes}};
\node[box] (bm) at (0,-2.5) {Lemma~\ref{lem:bm}, Corollary~\ref{cor:bm}\\ \emph{Brunn--Minkowski,}\\ \emph{lengths \mbox{$g_j$}}};
\node[box] (reduce) at (3.95,-2.5) {Lemmas~\ref{lem:pieces}, \ref{lem:piecesZ}, and \ref{lem:reduce}\\ \emph{a function}\\ \emph{gives a map}};
\node[box] (maps) at (7.9,-2.5) {Theorem~\ref{thm:mapchar}\\ \emph{maps from}\\ \emph{compact subsets,}\\ \mbox{$n \geq 2$}};
\node[box] (mapsKg) at (7.9,-5) {Corollary~\ref{prop:embed}, Proposition~\ref{prop:TKg}, Theorem~\ref{thm:nec}~(1)\\ \emph{maps from \mbox{$K_g$},}\\ \mbox{$n \geq 2$}};
\node[box] (sum) at (11.85,-2.5) {Lemma~\ref{lem:onevar}, Proposition~\ref{prop:sum}\\ \emph{sums of functions}\\ \emph{of one variable}};
\node[box] (cv) at (0,-5) {Theorem~\ref{thm:cv}\\ \emph{necessary condition,}\\ \mbox{$n \geq 1$}};
\node[box] (suff) at (11.85,-5) {Theorem~\ref{thm:suff}\\ \emph{construction of}\\ \emph{functions,} \mbox{$n \geq 1$}};
\node[box] (spread) at (0,-7.5) {Theorem~\ref{cor:spread}\\ \emph{counterexamples}};
\node[box, text width=5.6cm] (char) at (7.9,-7.5) {Theorem~\ref{thm:nec}~(2), Proposition~\ref{prop:zygmund},\\ Corollaries~\ref{cor:char} and \ref{cor:dictionary}\\ \emph{characterizations}};
\draw[arr] (norton) -- (reduce);
\draw[arr] (bm) -- (cv);
\draw[arr] (reduce) -- (cv);
\draw[arr] (cv) -- (spread);
\draw[arr] (per) -- (maps);
\draw[arr] (place) -- (maps);
\draw[arr] (sum) -- (suff);
\draw[arr] (maps) -- (mapsKg);
\draw[arr] (mapsKg) -- (char);
\draw[arr] (reduce) -- (char.north west);
\draw[arr] (suff) -- (char.north east);
\draw[arr] (cv.south east) -- (char.west);
\end{tikzpicture}
\caption{Dependence among the statements, where an arrow means that the proof of the statement at the head uses the statement at the tail, and an arrow may be omitted if there is a path of arrows from its tail to its head. The statements needed for Theorem~\ref{cor:spread} are in the two columns on the left and Lemmas~\ref{lem:family} and \ref{lem:Kg}. Auxiliary statements and Sections~\ref{sec:tree} and \ref{sec:problems} are not shown; Lemma~\ref{lem:series} is used for Theorem~\ref{thm:nec} and Corollary~\ref{cor:char}.}
\label{fig:dependence}
\end{figure}
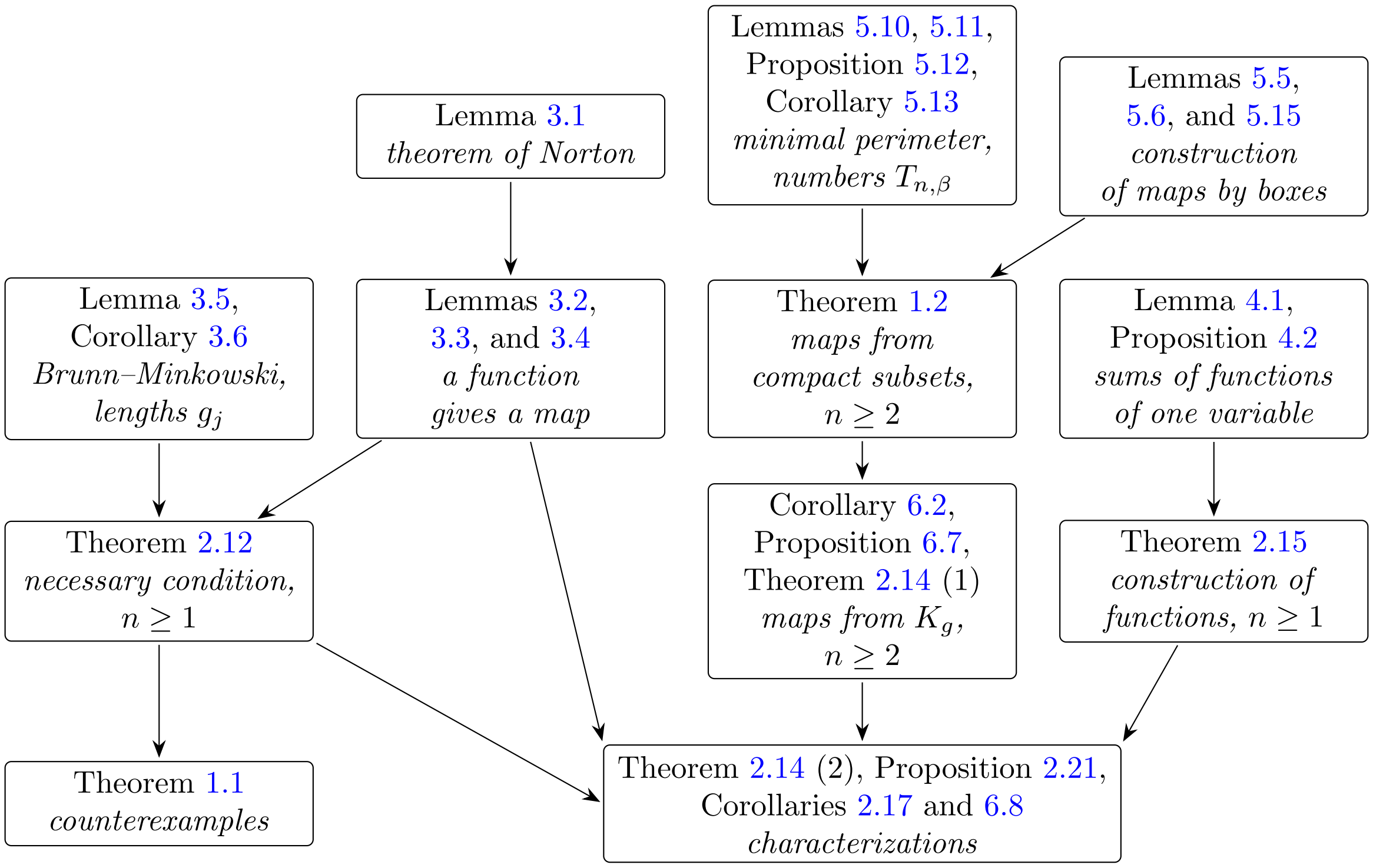

The results on the subsets $K_g$ are stated in Section~\ref{sec:results} and proved in Sections~\ref{sec:binary}, \ref{sec:suff}, and \ref{nec:sec:Kg}, Theorem~\ref{thm:mapchar} is proved in Section~\ref{sec:nec}, and the results in Table~\ref{tab:critical} are stated and proved in Section~\ref{sec:tree} by using a decomposition of the sets of the critical points, which is proved in Section~\ref{sec:problems}.
The dependence among the statements is shown in Figure~\ref{fig:dependence}, and the appendix contains the proof of the properties of the minimal perimeter.
An application to singular points of area-preserving flows on the torus will be given elsewhere.

\section{The subsets \texorpdfstring{$K_g$}{K\_g} and the results}\label{sec:results}

In this paper, from now on, let $n,k \in \mathbb{Z}_{>0}$ be integers, $\kappa \in [0,1]$ a number, and $M$ an $n$-dimensional $C^\infty$ manifold, unless otherwise stated.
For any $m \in \mathbb{Z}_{\geq 1}$, denote by $\Leb$ the Lebesgue measure on $\R^m$.
For any bounded interval $U \subseteq \R$, denote by $\vert U\vert$ the length of $U$.
For any $x \in \R^n$ and any $r > 0$, denote by $B_r(x)$ the open ball of radius $r$ around $x$, and put $B_0(x) := \{x\}$ and $\omega_n := \Leb(B_1(0))$.
For any subset $S \subseteq \R^n$ and any $r > 0$, denote by $B_r(S) := \bigcup_{x \in S} B_r(x)$ the open $r$-neighborhood of $S$, and put $B_0(S) := S$.
For any $m \in \mathbb{Z}_{\geq 1}$, any subsets $S, S' \subseteq \R^m$, and any $x \in \R^m$, put $S + S' := \{ y + y' \mid y \in S,\ y' \in S' \}$ and $S + x := x + S := \{ y + x \mid y \in S \}$.

The results of this section on the $C^{k,\kappa}$ functions are summarized in Table~\ref{tab:trichotomy}: the necessary condition in Theorem~\ref{thm:cv}, the sufficient condition in Theorem~\ref{thm:suff}, and the resulting characterizations, where the gap-length sequences $g$, the sequences $\hat{g}$, and the sums $\mathcal{S}_{n,\beta}$ are defined in Definitions~\ref{def:gapseq}, \ref{def:Kg}, and \ref{def:S}.

\subsection{The classes of functions and the Cantor subsets}

\begin{table}[t]
\centering
\small
\renewcommand{\arraystretch}{1.35}
\begin{tabular}{l|>{\raggedright\arraybackslash}p{2.5cm}|>{\raggedright\arraybackslash}p{2.5cm}|>{\raggedright\arraybackslash}p{4.4cm}|>{\raggedright\arraybackslash}p{2.1cm}}
 & necessary condition (Theorem~\ref{thm:cv}) & sufficient condition (Theorem~\ref{thm:suff}) & the subsets $K_g$ contained in sets of critical values & proof of the necessity \\ \hline
$\beta < n$ & holds for any $g$ & holds for any $g$ & any $g$ (Corollary~\ref{cor:char}~(2)) & \\ \hline
$\beta > n$ & $\mathcal{S}_{n,\beta}(g) < \infty$ & $\mathcal{S}_{n,\beta}(\hat{g}) < \infty$ & the two conditions are equivalent (Lemma~\ref{lem:series}~(4), Corollary~\ref{cor:char}~(1)) & Section~\ref{sec:binary} \\ \hline
$\beta = n \geq 2$ & $\mathcal{S}_{n,n}(g) < \infty$ & $\mathcal{S}_{n,n}(\hat{g}) < \infty$ & $\mathcal{S}_{n,n}(\hat{g}) < \infty$ (Theorem~\ref{thm:nec}); the necessary condition is not sufficient (Lemma~\ref{ex:critical}) & Sections~\ref{sec:nec} and \ref{nec:sec:Kg} \\ \hline
$\beta = n = 1$ & holds for any $g$ & $\mathcal{S}_{1,1}(\hat{g}) < \infty$ & any $g$; the sufficient condition is not necessary (Lemma~\ref{ex:line}) &
\end{tabular}
\caption{The conditions on a gap-length sequence $g$ for the existence of a $C^{k,\kappa}$ function $f$ on an $n$-dimensional $C^\infty$ manifold with $K_g \subseteq f(\mathrm{Crit}(f))$, where $\beta := k + \kappa$.}
\label{tab:trichotomy}
\end{table}

We fix the classes of functions, and we define the Cantor subsets $K_g$ and the sums in terms of which the results are stated.

\begin{definition}[Functions of class $C^{k,\kappa}$ on open subsets of $\R^n$]\label{def:class:open}
A function on an open subset of $\R^n$ is \emph{of class $C^{k,0}$} if it is $C^k$.
For any $\kappa \in (0,1]$, a function on an open subset of $\R^n$ is \emph{of class $C^{k,\kappa}$} if it is $C^k$ and any point of the open subset has a neighborhood on which its $k$-th derivative is $\kappa$-H\"older continuous.
\end{definition}

\begin{definition}[Functions of class $C^{k,\kappa}$ on subsets of $\R^n$]\label{def:class:subset}
A function on a subset $S \subseteq \R^n$ is \emph{of class $C^{k,\kappa}$} if any point of $S$ has an open neighborhood $U$ in $\R^n$ with a function on $U$ of class $C^{k,\kappa}$ which coincides with the function on $U \cap S$.
\end{definition}

\begin{definition}[Functions of class $C^{k,\kappa}$ on manifolds]\label{def:class}
A function on an $n$-dimensional $C^\infty$ manifold is \emph{of class $C^{k,\kappa}$} if so are its compositions with the inverses of the charts, whose images are open subsets of $\R^n$ or open subsets of the closed half-space $\R^{n-1} \times [0,\infty)$.
A $C^{k,0}$ function on a $C^\infty$ manifold is also called a $C^k$ function.
\end{definition}

For any $C^1$ function $f$ on $M$, a point $x \in M$ is a \emph{critical point} of $f$ if the differential $df_x \colon T_xM \to \R$ is zero, where $T_xM$ is the $n$-dimensional tangent space also for any point $x$ of the boundary of $M$.
Denote by $\mathrm{Crit}(f) \subseteq M$ the set of the critical points of $f$.

\begin{definition}[The $\beta$-spread]
For a non-empty closed bounded subset $A \subsetneq \R$ and $\beta \in (0,1)$, the \emph{$\beta$-spread} of $A$ is
\[
V_\beta(A) :=
\begin{cases}
\sum_U \vert U\vert^\beta & \text{if the Lebesgue measure of $A$ is zero} \\
\infty & \text{otherwise}
\end{cases}
\]
where $U$ runs over the bounded connected components of $\R - A$.
\end{definition}

By \cite[Theorem~2.5]{YomdinSpread}, the number $V_\beta(A)$ in the definition above is equal to the $\beta$-spread of $A$ defined in \cite[Definition~2.1]{YomdinSpread} for subsets of metric spaces.
For any integers $k > n \geq 1$, the $n/k$-spread of the set of the critical values of a $C^k$ function on a compact $n$-dimensional manifold is finite \cite[Theorem~3.2]{YomdinSpread}, where the case $n \geq 2$ is derived from a result of Ivanov cited there.

To simplify the statements and the computations below, we introduce the following sequences which define the Cantor subsets in this paper.

\begin{definition}[Gap-length sequences]\label{def:gapseq}
A \emph{gap-length sequence} is a non-increasing sequence $g = (g_j)_{j \geq 0}$ of positive numbers with $\sum_{j \geq 0} 2^j g_j \leq 1/2$.
\end{definition}

Put $\{0,1\}^* := \bigsqcup_{j \in \mathbb{Z}_{\geq 0}} \{0,1\}^j$, whose elements are called \emph{words}, where the unique element of $\{0,1\}^0$ is the empty word.
For any $j \in \mathbb{Z}_{\geq 0}$ and any $w \in \{0,1\}^j$, denote by $\vert w\vert := j$ the length of the word $w$.

\begin{definition}[The Cantor subset $K_g$]\label{def:Kg}
Let $g = (g_j)_{j \geq 0}$ be a gap-length sequence, and put
\[
\hat{g}_j := \sum_{i \geq j} 2^{i-j} g_i
\]
for any $j \in \mathbb{Z}_{\geq 0}$.
Define closed intervals $I_w \subseteq [0,\hat{g}_0]$ of length $\hat{g}_j$ for any $j \in \mathbb{Z}_{\geq 0}$ and any word $w \in \{0,1\}^j$ inductively as follows: $I_w := [0,\hat{g}_0]$ for the empty word $w$, and for any $w \in \{0,1\}^j$, the intervals $I_{w0}$ and $I_{w1}$ are the closed subintervals of $I_w$ of length $\hat{g}_{j+1}$ with $\min I_w \in I_{w0}$ and $\max I_w \in I_{w1}$.
The subset $K_g := \bigcap_{j \in \mathbb{Z}_{\geq 0}} \bigcup_{w \in \{0,1\}^j} I_w \subsetneq [0,\hat{g}_0]$ is called the \emph{Cantor subset defined by $g$}.
Denote by $\hat{g} := (\hat{g}_j)_{j \geq 0}$ the sequence of the numbers $\hat{g}_j$.
\end{definition}

The conditions for the subsets $K_g$ in this paper are stated in terms of the following sums.

\begin{definition}[The sums $\mathcal{S}_{n,\beta}$]\label{def:S}
For any $\beta > 0$ and any sequence $a = (a_j)_{j \geq 0}$ of non-negative numbers, put
\[
\mathcal{S}_{n,\beta}(a) := \sum_{j \geq 0} 2^{\frac{j}{n}} a_j^{\frac{1}{\beta}} \in [0,\infty].
\]
\end{definition}

The two conditions $\mathcal{S}_{n,\beta}(g) < \infty$ and $\mathcal{S}_{n,\beta}(\hat{g}) < \infty$ appear in most of the statements below, and so, to simplify the statements, we introduce the following terms.

\begin{definition}[Summable and strongly summable gap-length sequences]\label{def:summable}
For any $\beta > 0$, a gap-length sequence $g$ is \emph{$(n,\beta)$-summable} if $\mathcal{S}_{n,\beta}(g) < \infty$, and it is \emph{strongly $(n,\beta)$-summable} if $\mathcal{S}_{n,\beta}(\hat{g}) < \infty$.
\end{definition}

Since $g_j \leq \hat{g}_j$ for any $j \in \mathbb{Z}_{\geq 0}$, any strongly $(n,\beta)$-summable gap-length sequence is $(n,\beta)$-summable.
Several gap-length sequences in this paper are of the following form, and so, to carry out the computations for them at once, we introduce the following sequences.

\begin{definition}[The gap-length sequence defined by $(\beta,a,\xi)$]\label{def:family}
For any $\beta > 0$, any $a > 0$, and any non-increasing sequence $\xi = (\xi_j)_{j \geq 0}$ of positive numbers with $a \sum_{j \geq 0} 2^{j(1 - \beta/n)} \xi_j^{\beta} \leq 1/2$, the sequence $g = (g_j)_{j \geq 0}$ defined by
\[
g_j := a\, 2^{-\frac{j\beta}{n}}\, \xi_j^{\beta}
\]
is called the \emph{gap-length sequence defined by $(\beta,a,\xi)$}.
\end{definition}

The sequence $g$ in Definition~\ref{def:family} is a gap-length sequence, because it is a non-increasing sequence of positive numbers with
\[
\sum_{j \geq 0} 2^j g_j = \sum_{j \geq 0} 2^j \cdot a\, 2^{-\frac{j\beta}{n}}\, \xi_j^{\beta} = a \sum_{j \geq 0} 2^{j(1 - \frac{\beta}{n})}\, \xi_j^{\beta} \leq \frac{1}{2} .
\]

\begin{lemma}\label{lem:family}
The following statements hold for the gap-length sequence $g$ defined by $(\beta,a,\xi)$ for any $\beta$, $a$, and $\xi$ as in Definition~\ref{def:family}:
\begin{enumerate}
\item $\mathcal{S}_{n,\beta}(g) = a^{1/\beta} \sum_{j \geq 0} \xi_j$.
\item $\sum_{j \geq 0} 2^j g_j^{n/\beta} = a^{n/\beta} \sum_{j \geq 0} \xi_j^{n}$.
\item If $\beta = n$, then $\hat{g}_j = a\, 2^{-j} \sum_{i \geq j} \xi_i^{n}$ for any $j \in \mathbb{Z}_{\geq 0}$, and
\[
\mathcal{S}_{n,n}(\hat{g}) = a^{\frac{1}{n}} \sum_{j \geq 0} \Bigl( \sum_{i \geq j} \xi_i^{n} \Bigr)^{\frac{1}{n}}.
\]
\end{enumerate}
\end{lemma}

\begin{proof}
Fix any $\beta$, $a$, and $\xi$ as in Definition~\ref{def:family}.
For any $j \in \mathbb{Z}_{\geq 0}$, we have
\[
2^{\frac{j}{n}} g_j^{\frac{1}{\beta}} = 2^{\frac{j}{n}} \cdot a^{\frac{1}{\beta}}\, 2^{-\frac{j}{n}}\, \xi_j = a^{\frac{1}{\beta}}\, \xi_j
\]
and so $2^j g_j^{n/\beta} = a^{n/\beta}\, \xi_j^{n}$.
Taking the sums over $j \in \mathbb{Z}_{\geq 0}$, we obtain the statements (1) and (2).

Suppose that $\beta = n$.
Then we have $g_i = a\, 2^{-i} \xi_i^{n}$ for any $i \in \mathbb{Z}_{\geq 0}$, and so
\[
\hat{g}_j = \sum_{i \geq j} 2^{i-j} g_i = \sum_{i \geq j} 2^{i-j} \cdot a\, 2^{-i}\, \xi_i^{n} = a\, 2^{-j} \sum_{i \geq j} \xi_i^{n}
\]
and
\[
2^{\frac{j}{n}} \hat{g}_j^{\frac{1}{n}} = 2^{\frac{j}{n}} \cdot a^{\frac{1}{n}}\, 2^{-\frac{j}{n}} \Bigl( \sum_{i \geq j} \xi_i^{n} \Bigr)^{\frac{1}{n}} = a^{\frac{1}{n}} \Bigl( \sum_{i \geq j} \xi_i^{n} \Bigr)^{\frac{1}{n}}
\]
for any $j \in \mathbb{Z}_{\geq 0}$.
Taking the sum over $j \in \mathbb{Z}_{\geq 0}$, we obtain the statement (3).
\end{proof}

The sequences $\xi$ which we use in the examples of this section and in Lemma~\ref{ex:line}~(2) are listed in Table~\ref{tab:family}.

\begin{table}[t]
\centering
\small
\setlength{\tabcolsep}{4pt}
\renewcommand{\arraystretch}{1.5}
\begin{tabular}{l|>{\raggedright\arraybackslash}p{2.6cm}|>{\raggedright\arraybackslash}p{3.3cm}|>{\raggedright\arraybackslash}p{3.5cm}|>{\raggedright\arraybackslash}p{2.2cm}}
 & $n$, $\beta$ & $\xi_j$ & properties of $\xi$ & consequences \\ \hline
Theorem~\ref{cor:spread}~(1) & $\beta = k > n \geq 2$ & $(j+1)^{-1}$ & $\sum_{j} \xi_j = \infty$, \newline $\sum_{j} \xi_j^{n} < \infty$ & $\mathcal{S}_{n,k}(g) = \infty$, \newline $V_{n/k}(K_g) < \infty$ \\ \hline
Theorem~\ref{cor:spread}~(2) & $\beta = n \geq 2$ & $(j+1)^{-1}$ & $\sum_{j} \xi_j = \infty$ & $\mathcal{S}_{n,n}(g) = \infty$ \\ \hline
Lemma~\ref{ex:critical}~(1) & $\beta = n \geq 2$ & $(j+2)^{-1} (\log(j+2))^{-2}$ & $\sum_{j} \xi_j < \infty$, \newline $\sum_{j} \bigl( \sum_{i \geq j} \xi_i^{n} \bigr)^{1/n} = \infty$ & $\mathcal{S}_{n,n}(g) < \infty$, \newline $\mathcal{S}_{n,n}(\hat{g}) = \infty$ \\ \hline
Lemma~\ref{ex:line}~(2) & $\beta = n = 1$ & $(j+1)^{-2}$ & $\sum_{j} \sum_{i \geq j} \xi_i = \infty$ & $\mathcal{S}_{1,1}(\hat{g}) = \infty$
\end{tabular}
\caption{The sequences $\xi$ in Definition~\ref{def:family} for the examples in Section~\ref{sec:results} and in Lemma~\ref{ex:line}~(2), and the properties of $\xi$ which we use in addition to the convergence $\sum_{j \geq 0} 2^{j(1 - \beta/n)} \xi_j^{\beta} < \infty$.}
\label{tab:family}
\end{table}

In the following, we fix a gap-length sequence $g = (g_j)_{j \geq 0}$ unless otherwise stated.
The numbers $g_j$ and $\hat{g}_j$ and the intervals $I_w$ satisfy the following relations, which are used throughout this paper.

\begin{lemma}\label{lem:Kg}
The following statements hold for any $j \in \mathbb{Z}_{\geq 0}$ and any $w \in \{0,1\}^j$:
\begin{enumerate}
\item $\hat{g}_j = g_j + 2\hat{g}_{j+1}$, $g_j \leq \hat{g}_j$, and $\hat{g}_{j+m} \leq 2^{-m} \hat{g}_j$ for any $m \in \mathbb{Z}_{\geq 0}$.
\item $2^j \hat{g}_j = \sum_{i \geq j} 2^i g_i \leq 1/2$, and $\lim_{i \to \infty} 2^i \hat{g}_i = 0$.
\item The subset $I_w - (I_{w0} \sqcup I_{w1})$ is an open interval of length $g_j$, and we have
\[
g_j \leq \min_{t_0 \in K_g \cap I_{w0}}\, \min_{t_1 \in K_g \cap I_{w1}} \vert t_0 - t_1\vert \leq \max_{t_0 \in K_g \cap I_{w0}}\, \max_{t_1 \in K_g \cap I_{w1}} \vert t_0 - t_1\vert \leq \hat{g}_j .
\]
\item The subset $K_g$ has Lebesgue measure zero.
\end{enumerate}
\end{lemma}

\begin{proof}
For any $j \in \mathbb{Z}_{\geq 0}$, by the definition of $\hat{g}_j$, we have
\[
\hat{g}_j = g_j + \sum_{i \geq j+1} 2^{i-j} g_i = g_j + 2 \sum_{i \geq j+1} 2^{i-(j+1)} g_i = g_j + 2\hat{g}_{j+1}.
\]
Since $g_j > 0$ and $\hat{g}_{j+1} > 0$, we obtain that $g_j \leq \hat{g}_j$ and $\hat{g}_{j+1} \leq \hat{g}_j/2$ for any $j \in \mathbb{Z}_{\geq 0}$.
By induction on $m$, we obtain that $\hat{g}_{j+m} \leq 2^{-m} \hat{g}_j$ for any $j, m \in \mathbb{Z}_{\geq 0}$.
Therefore, the statement (1) holds.

Since $g$ is a gap-length sequence, we have $\sum_{i \geq 0} 2^i g_i \leq 1/2$.
For any $j \in \mathbb{Z}_{\geq 0}$, by the definition of $\hat{g}_j$, we have $2^j \hat{g}_j = \sum_{i \geq j} 2^i g_i \leq \sum_{i \geq 0} 2^i g_i \leq 1/2$.
Since the series $\sum_{l \geq 0} 2^l g_l$ converges, we have $\lim_{i \to \infty} 2^i \hat{g}_i = \lim_{i \to \infty} \sum_{l \geq i} 2^l g_l = 0$.
Therefore, the statement (2) holds.

Fix any $j \in \mathbb{Z}_{\geq 0}$ and any $w \in \{0,1\}^j$.
The intervals $I_{w0}$ and $I_{w1}$ are the closed subintervals of length $\hat{g}_{j+1}$ at the two ends of the interval $I_w$, whose length is $\hat{g}_j = g_j + 2\hat{g}_{j+1}$ by the statement (1).
Therefore, the subset $I_w - (I_{w0} \sqcup I_{w1})$ is an open interval of length $g_j$.
Fix any $t_0 \in K_g \cap I_{w0}$ and any $t_1 \in K_g \cap I_{w1}$.
Since $t_0, t_1 \in I_w$, we have $\vert t_0 - t_1\vert \leq \hat{g}_j$.
Since this open interval of length $g_j$ is between $t_0$ and $t_1$, we have $\vert t_0 - t_1\vert \geq g_j$.
Therefore, the statement (3) holds.

For any $i \in \mathbb{Z}_{\geq 0}$, since $K_g \subseteq \bigcup_{v \in \{0,1\}^i} I_v$ and $\Leb(I_v) = \hat{g}_i$ for any $v \in \{0,1\}^i$, we have $\Leb(K_g) \leq \sum_{v \in \{0,1\}^i} \Leb(I_v) = 2^i \hat{g}_i$. Since $\lim_{i \to \infty} 2^i \hat{g}_i = 0$ by the statement (2), we have $\Leb(K_g) = 0$.
Therefore, the statement (4) holds.
\end{proof}

By Lemma~\ref{lem:Kg}~(2), we have $\hat{g}_j \leq 2^{-j-1}$ for any $j \in \mathbb{Z}_{\geq 0}$, and so $\lim_{j \to \infty} \hat{g}_j = 0$.
By Lemma~\ref{lem:Kg}~(1), we obtain that $\lim_{j \to \infty} g_j = 0$.
By Lemma~\ref{lem:Kg}~(3), the subset $K_g$ is a compact subset of $\R$ without isolated points, and the bounded connected components of $\R - K_g$, which are called the \emph{gaps} of $K_g$, are $2^j$ open intervals of length $g_j$ for any $j \in \mathbb{Z}_{\geq 0}$.

\subsection{A necessary condition and the counterexamples}

The first result is a necessary condition in terms of the lengths $g_j$ of the gaps, which holds for any $n \in \mathbb{Z}_{\geq 1}$ and which gives the counterexamples in Theorem~\ref{cor:spread}.

\begin{theorem}\label{thm:cv}
For any $C^{k,\kappa}$ function $f \colon M \to \R$, if $K_g \subseteq f(\mathrm{Crit}(f))$, then the gap-length sequence $g$ is $(n,k+\kappa)$-summable.
\end{theorem}

Theorem~\ref{thm:cv} is proved in Section~\ref{sec:binary}, and it implies Theorem~\ref{cor:spread} as follows.

\begin{proof}[Proof of Theorem~\ref{cor:spread}]
Fix any $n \in \mathbb{Z}_{\geq 2}$.
For each of the two statements, we construct a gap-length sequence $g$ such that the subset $A := K_g$ is a subset as in the statement.
Put $\xi_j := (j+1)^{-1}$ for any $j \in \mathbb{Z}_{\geq 0}$ and $\xi := (\xi_j)_{j \geq 0}$.

\begin{claim}\label{claim:spread1}
The statement (1) holds.
\end{claim}

\begin{proof}[Proof of Claim~\ref{claim:spread1}]
Fix any integer $k > n$.
Then we have
\[
\sum_{j \geq 0} 2^{j(1 - \frac{k}{n})}\, \xi_j^{k} = \sum_{j \geq 0} 2^{-j(\frac{k}{n} - 1)} (j+1)^{-k} < \sum_{j \geq 0} 2^{-j(\frac{k}{n} - 1)} = \frac{1}{1 - 2^{-(\frac{k}{n} - 1)}} < \infty
\]
and so there is a number $a > 0$ with $a \sum_{j \geq 0} 2^{j(1 - k/n)} \xi_j^{k} \leq 1/2$.
Let $g$ be the gap-length sequence defined by $(k,a,\xi)$ (Definition~\ref{def:family}), where $g_j = a\, 2^{-jk/n} (j+1)^{-k}$ for any $j \in \mathbb{Z}_{\geq 0}$, and put $A := K_g$.
Since $A$ has Lebesgue measure zero by Lemma~\ref{lem:Kg}~(4) and the gaps of $A$ are $2^j$ open intervals of length $g_j$ for any $j \in \mathbb{Z}_{\geq 0}$, by Lemma~\ref{lem:family}~(2), we have
\[
V_{n/k}(A) = \sum_{j \geq 0} 2^j g_j^{\frac{n}{k}} = a^{\frac{n}{k}} \sum_{j \geq 0} (j+1)^{-n} < \infty
\]
because $n \geq 2$.
On the other hand, by Lemma~\ref{lem:family}~(1), the sum in Theorem~\ref{thm:cv} for $\kappa = 0$ is
\[
\mathcal{S}_{n,k}(g) = a^{\frac{1}{k}} \sum_{j \geq 0} (j+1)^{-1} = \infty.
\]
By Theorem~\ref{thm:cv} for $\kappa = 0$, the subset $A$ is not contained in the set of the critical values of any $C^k$ function on any $n$-dimensional $C^\infty$ manifold.
\end{proof}

\begin{claim}\label{claim:spread2}
The statement (2) holds.
\end{claim}

\begin{proof}[Proof of Claim~\ref{claim:spread2}]
Since $n \geq 2$, we have $\sum_{j \geq 0} \xi_j^{n} = \sum_{j \geq 0} (j+1)^{-n} < \infty$, and so there is a number $a > 0$ with $a \sum_{j \geq 0} \xi_j^{n} \leq 1/2$.
Let $g$ be the gap-length sequence defined by $(n,a,\xi)$ (Definition~\ref{def:family}), where $g_j = a\, 2^{-j} (j+1)^{-n}$ for any $j \in \mathbb{Z}_{\geq 0}$, and put $A := K_g$, which has Lebesgue measure zero by Lemma~\ref{lem:Kg}~(4).
By Lemma~\ref{lem:family}~(1), we have
\[
\mathcal{S}_{n,n}(g) = a^{\frac{1}{n}} \sum_{j \geq 0} (j+1)^{-1} = \infty.
\]
By Theorem~\ref{thm:cv} for $k = n$ and $\kappa = 0$, the subset $A$ is not contained in the set of the critical values of any $C^n$ function on any $n$-dimensional $C^\infty$ manifold.
\end{proof}

By Claims~\ref{claim:spread1} and \ref{claim:spread2}, we obtain the assertion.
\end{proof}

\subsection{The necessary and sufficient condition for \texorpdfstring{$n \geq 2$}{n >= 2}}

For $n \geq 2$ and $k + \kappa = n$, the condition in Theorem~\ref{thm:cv} is not sufficient (Lemma~\ref{ex:critical}).
To simplify the statements, we introduce the following term for the maps as in Theorem~\ref{thm:mapchar}~(1), where a map into a Euclidean space is \emph{bounded} if its image is bounded.

\begin{definition}[Inversely H\"older maps]\label{def:invholder}
Let $A \subseteq \R$ be a subset, and let $m \in \mathbb{Z}_{\geq 1}$ and $\beta > 0$.
For any $C > 0$, a map $e \colon A \to \R^m$ is \emph{inversely $\beta$-H\"older with constant $C$} if $\vert t - t'\vert \leq C\,\vert e(t) - e(t')\vert^{\beta}$ for any $t, t' \in A$.
A map $e \colon A \to \R^m$ is \emph{inversely $\beta$-H\"older} if there is a number $C > 0$ such that $e$ is inversely $\beta$-H\"older with constant $C$.
\end{definition}

A map $e \colon A \to \R^m$ is inversely $\beta$-H\"older with constant $C$ if and only if $e$ is an injection with $\vert e^{-1}(x) - e^{-1}(y)\vert \leq C\,\vert x - y\vert^{\beta}$ for any $x, y \in e(A)$.

For $n \geq 2$, the subsets $K_g$ which are contained in the sets of the critical values are characterized by the lengths $\hat{g}_j$ of the intervals $I_w$ as follows.

\begin{theorem}\label{thm:nec}
The following statements hold for any $n \in \mathbb{Z}_{\geq 2}$:
\begin{enumerate}
\item For any $\beta \geq 1$, the following two conditions are equivalent:
\begin{enumerate}
\item The gap-length sequence $g$ is strongly $(n,\beta)$-summable.
\item There is a bounded inversely $\beta$-H\"older map $e \colon K_g \to \R^n$.
\end{enumerate}
\item The following three conditions are equivalent:
\begin{enumerate}
\item The gap-length sequence $g$ is strongly $(n,k+\kappa)$-summable.
\item There is a $C^{k,\kappa}$ function $f \colon M \to \R$ with $K_g \subseteq f(\mathrm{Crit}(f))$.
\item There is a compactly supported $C^{k,\kappa}$ function $f \colon M \to \R$ such that $f(\mathrm{Crit}(f)) = K_g$.
\end{enumerate}
\end{enumerate}
\end{theorem}

For $\beta = n$, since $2^j \hat{g}_j = \Leb\bigl(\bigcup_{w \in \{0,1\}^j} I_w\bigr)$ for any $j \in \mathbb{Z}_{\geq 0}$, the condition (a) in Theorem~\ref{thm:nec}~(1) is
\[
\sum_{j \geq 0} \Leb\Bigl(\bigcup_{w \in \{0,1\}^j} I_w\Bigr)^{\frac{1}{n}} < \infty
\]
which is stronger than $\lim_{j \to \infty} \Leb\bigl(\bigcup_{w \in \{0,1\}^j} I_w\bigr) = 0$.

\subsection{The sufficient condition and the case \texorpdfstring{$k + \kappa \neq n$}{k + kappa not equal to n}}

The sufficiency in Theorem~\ref{thm:nec}~(2) holds for any $n \in \mathbb{Z}_{\geq 1}$ in the following form.

\begin{theorem}\label{thm:suff}
If the gap-length sequence $g$ is strongly $(n,k+\kappa)$-summable, then there is a compactly supported $C^{k,\kappa}$ function $f \colon M \to \R$ such that $f(\mathrm{Crit}(f)) = K_g$.
\end{theorem}

Theorem~\ref{thm:suff} is proved in Section~\ref{sec:suff}.
The sums $\mathcal{S}_{n,\beta}(g)$ and $\mathcal{S}_{n,\beta}(\hat{g})$ are related as follows.

\begin{lemma}\label{lem:series}
The following statements hold for any $\beta > 0$ and $\nu := 1/n - 1/\beta$:
\begin{enumerate}
\item $\mathcal{S}_{n,\beta}(g) \leq \mathcal{S}_{n,\beta}(\hat{g})$.
\item If $\beta < n$, then $g$ is strongly $(n,\beta)$-summable.
\item If $\beta \geq 1$, then
\[
\mathcal{S}_{n,\beta}(\hat{g}) \leq \sum_{i \geq 0} 2^{\frac{i}{n}} g_i^{\frac{1}{\beta}} \sum_{j=0}^{i} 2^{-\nu(i-j)}.
\]
\item If $\beta > n$ or $\sup_{j \geq 0} \hat{g}_j/g_j < \infty$, then $g$ is strongly $(n,\beta)$-summable if and only if $g$ is $(n,\beta)$-summable.
\end{enumerate}
\end{lemma}

\begin{proof}
The statement (1) follows from $g_j \leq \hat{g}_j$ for any $j \in \mathbb{Z}_{\geq 0}$ (Lemma~\ref{lem:Kg}~(1)).

Suppose that $\beta < n$.
Then we have $\nu < 0$.
Since $\hat{g}_j \leq 2^{-j-1}$ for any $j \in \mathbb{Z}_{\geq 0}$ by Lemma~\ref{lem:Kg}~(2), we have
\[
\mathcal{S}_{n,\beta}(\hat{g}) \leq \sum_{j \geq 0} 2^{\frac{j}{n}}\, 2^{-\frac{j}{\beta}} = \sum_{j \geq 0} 2^{\nu j} < \infty.
\]
Therefore, the statement (2) holds.

Suppose that $\beta \geq 1$.
Then we have $(a + b)^{1/\beta} \leq a^{1/\beta} + b^{1/\beta}$ for any $a, b \geq 0$, and so $\hat{g}_j^{1/\beta} \leq \sum_{i \geq j} 2^{(i-j)/\beta} g_i^{1/\beta}$ for any $j \in \mathbb{Z}_{\geq 0}$.
Since $2^{j/n}\, 2^{(i-j)/\beta} = 2^{i/\beta}\, 2^{\nu j} = 2^{i/n}\, 2^{-\nu(i-j)}$ for any integers $0 \leq j \leq i$, we obtain that
\[
\mathcal{S}_{n,\beta}(\hat{g}) \leq \sum_{j \geq 0} \sum_{i \geq j} 2^{\frac{j}{n}}\, 2^{\frac{i-j}{\beta}} g_i^{\frac{1}{\beta}} = \sum_{i \geq 0} 2^{\frac{i}{n}} g_i^{\frac{1}{\beta}} \sum_{j=0}^{i} 2^{-\nu(i-j)}.
\]
Therefore, the statement (3) holds.

Suppose that $\beta > n$ or $\sup_{j \geq 0} \hat{g}_j/g_j < \infty$.
By the statement (1), it suffices to show that $\mathcal{S}_{n,\beta}(\hat{g}) < \infty$ if $\mathcal{S}_{n,\beta}(g) < \infty$.
Suppose that $c := \sup_{j \geq 0} \hat{g}_j/g_j < \infty$.
Then we have $\mathcal{S}_{n,\beta}(\hat{g}) \leq c^{1/\beta} \mathcal{S}_{n,\beta}(g)$.
Suppose that $\beta > n$.
Then we have $\beta > 1$ and $\nu > 0$, and so $\sum_{j=0}^{i} 2^{-\nu(i-j)} \leq 1/(1 - 2^{-\nu})$ for any $i \in \mathbb{Z}_{\geq 0}$.
By the statement (3), we obtain that
\[
\mathcal{S}_{n,\beta}(\hat{g}) \leq \frac{1}{1 - 2^{-\nu}} \sum_{i \geq 0} 2^{\frac{i}{n}} g_i^{\frac{1}{\beta}} = \frac{1}{1 - 2^{-\nu}}\, \mathcal{S}_{n,\beta}(g).
\]
Therefore, the statement (4) holds.
\end{proof}

By Lemma~\ref{lem:series}~(3), for $\beta \geq 1$, the gaps of the $i$-th step contribute to the sum $\mathcal{S}_{n,\beta}(\hat{g})$ at any step $j \leq i$ with the weight $2^{-\nu(i-j)}$ for $\nu := 1/n - 1/\beta$, which decreases geometrically in $i - j$ for $\beta > n$ and which is $1$ for $\beta = n$.

For $k + \kappa \neq n$, the necessary condition in Theorem~\ref{thm:cv} and the sufficient condition in Theorem~\ref{thm:suff} give the following characterization for any $n \in \mathbb{Z}_{\geq 1}$.

\begin{corollary}\label{cor:char}
The following statements hold:
\begin{enumerate}
\item If $k + \kappa > n$, then the following three conditions are equivalent:
\begin{enumerate}
\item The gap-length sequence $g$ is $(n,k+\kappa)$-summable.
\item There is a $C^{k,\kappa}$ function $f \colon M \to \R$ with $K_g \subseteq f(\mathrm{Crit}(f))$.
\item There is a compactly supported $C^{k,\kappa}$ function $f \colon M \to \R$ such that $f(\mathrm{Crit}(f)) = K_g$.
\end{enumerate}
\item If $k + \kappa < n$, then there is a compactly supported $C^{k,\kappa}$ function $f \colon M \to \R$ such that $f(\mathrm{Crit}(f)) = K_g$.
\end{enumerate}
\end{corollary}

\begin{proof}
Put $\beta := k + \kappa$.

Suppose that $\beta > n$.
If there is a function $f$ as in the condition (b) or in the condition (c), then $\mathcal{S}_{n,\beta}(g) < \infty$ by Theorem~\ref{thm:cv}.
Conversely, if $\mathcal{S}_{n,\beta}(g) < \infty$, then $\mathcal{S}_{n,\beta}(\hat{g}) < \infty$ by Lemma~\ref{lem:series}~(4), and so the conditions (b) and (c) hold by Theorem~\ref{thm:suff}.
Therefore, the statement (1) holds.

Suppose that $\beta < n$.
Then we have $\mathcal{S}_{n,\beta}(\hat{g}) < \infty$ by Lemma~\ref{lem:series}~(2).
By Theorem~\ref{thm:suff}, there is a function $f$ as in the statement (2).
Therefore, the statement (2) holds.
\end{proof}

\subsection{The case \texorpdfstring{$k + \kappa = n$}{k + kappa = n}}

For $k + \kappa = n$, the necessary condition in Theorem~\ref{thm:cv} and the sufficient condition in Theorem~\ref{thm:suff} do not coincide, and the last two rows of Table~\ref{tab:trichotomy} show which of them characterizes the subsets $K_g$ contained in sets of critical values.
For $n \geq 2$, the sufficient condition is necessary (Theorem~\ref{thm:nec}), and the necessary condition is not sufficient by the following lemma.

\begin{lemma}\label{ex:critical}
The following statements hold for any $n \in \mathbb{Z}_{\geq 2}$:
\begin{enumerate}
\item There is a gap-length sequence which is $(n,n)$-summable and is not strongly $(n,n)$-summable.
\item For any gap-length sequence $g$ which is not strongly $(n,n)$-summable, the subset $K_g$ is not contained in $f(\mathrm{Crit}(f))$ for any $k \in \mathbb{Z}_{\geq 1}$, any $\kappa \in [0,1]$ with $k + \kappa = n$, and any $C^{k,\kappa}$ function $f$ on any $n$-dimensional $C^\infty$ manifold.
\item For any gap-length sequence $g$ which is not strongly $(n,n)$-summable, there is no bounded inversely $n$-H\"older map $e \colon K_g \to \R^n$.
\end{enumerate}
\end{lemma}

\begin{proof}
The statements (2) and (3) are the contrapositives of the implications from (b) to (a) in Theorem~\ref{thm:nec}~(2) and in Theorem~\ref{thm:nec}~(1) for $\beta = n$.

Put $\xi_j := (j+2)^{-1} (\log(j+2))^{-2}$ for any $j \in \mathbb{Z}_{\geq 0}$.
Since $\sum_{j \geq 0} \xi_j^{n} = \sum_{j \geq 0} (j+2)^{-n} (\log(j+2))^{-2n} \leq (\log 2)^{-2n} \sum_{j \geq 0} (j+2)^{-n} < \infty$, there is a number $a > 0$ with $a \sum_{j \geq 0} \xi_j^{n} \leq 1/2$.
Let $g$ be the gap-length sequence defined by $(n,a,\xi)$ (Definition~\ref{def:family}), where $g_j = a\, 2^{-j} (j+2)^{-n} (\log(j+2))^{-2n}$ for any $j \in \mathbb{Z}_{\geq 0}$.
To show the statement (1), it suffices to show the following two claims.

\begin{claim}\label{claim:critg}
$\mathcal{S}_{n,n}(g) < \infty$.
\end{claim}

\begin{proof}[Proof of Claim~\ref{claim:critg}]
By Lemma~\ref{lem:family}~(1), we have
\[
\mathcal{S}_{n,n}(g) = a^{\frac{1}{n}} \sum_{j \geq 0} \xi_j = a^{\frac{1}{n}} \sum_{j \geq 0} \frac{1}{(j+2) (\log(j+2))^{2}}.
\]
For any $i \in \mathbb{Z}_{\geq 1}$ and any integer $m \in [2^i, 2^{i+1})$, since $m \geq 2^i$ and $\log m \geq i \log 2$, we have $m^{-1} (\log m)^{-2} \leq 2^{-i} (i \log 2)^{-2}$.
Therefore, we obtain that
\[
\sum_{m = 2^i}^{2^{i+1} - 1} \frac{1}{m (\log m)^{2}} \leq \sum_{m = 2^i}^{2^{i+1} - 1} \frac{1}{2^{i} (i \log 2)^{2}} = 2^i \cdot \frac{1}{2^{i} (i \log 2)^{2}} = \frac{1}{(\log 2)^2\, i^2}
\]
for any $i \in \mathbb{Z}_{\geq 1}$.
Since $[2, \infty) = \bigsqcup_{i \in \mathbb{Z}_{\geq 1}} [2^i, 2^{i+1})$, we obtain that
\[
\mathcal{S}_{n,n}(g) = a^{\frac{1}{n}} \sum_{j \geq 0} \frac{1}{(j+2) (\log(j+2))^{2}} = a^{\frac{1}{n}} \sum_{i \geq 1} \sum_{m = 2^i}^{2^{i+1} - 1} \frac{1}{m (\log m)^{2}} \leq \frac{a^{\frac{1}{n}}}{(\log 2)^2} \sum_{i \geq 1} \frac{1}{i^2} < \infty.
\]
\end{proof}

\begin{claim}\label{claim:critL}
$\mathcal{S}_{n,n}(\hat{g}) = \infty$.
\end{claim}

\begin{proof}[Proof of Claim~\ref{claim:critL}]
For any $j \in \mathbb{Z}_{\geq 0}$ and any $i \in \{j, \ldots, 2j\}$, since $i + 2 \leq 2j + 2$, we have $\xi_i^{n} = (i+2)^{-n} (\log(i+2))^{-2n} \geq (2j+2)^{-n} (\log(2j+2))^{-2n}$.
Taking the sum over the $j + 1$ integers $i \in \{j, \ldots, 2j\}$, we obtain that
\[
\begin{split}
\sum_{i \geq j} \xi_i^{n} &\geq \sum_{i=j}^{2j} \xi_i^{n} \geq \sum_{i=j}^{2j} (2j+2)^{-n} (\log(2j+2))^{-2n}
\\
&= \frac{j+1}{(2j+2)^{n} (\log(2j+2))^{2n}} = \frac{1}{2^n (j+1)^{n-1} (\log(2j+2))^{2n}}
\end{split}
\]
and so
\[
\Bigl( \sum_{i \geq j} \xi_i^{n} \Bigr)^{\frac{1}{n}} \geq \Bigl( \frac{1}{2^n (j+1)^{n-1} (\log(2j+2))^{2n}} \Bigr)^{\frac{1}{n}} = \frac{1}{2\, (j+1)^{\frac{n-1}{n}} (\log(2j+2))^{2}}.
\]
Since $\lim_{j \to \infty} (\log(2j+2))^2 (j+1)^{-1/(2n)} = 0$, we have
\[
b := \sup_{j \geq 0} (\log(2j+2))^2 (j+1)^{-\frac{1}{2n}} < \infty
\]
and so $(\log(2j+2))^2 \leq b\, (j+1)^{1/(2n)}$ for any $j \in \mathbb{Z}_{\geq 0}$.
Therefore, for any $j \in \mathbb{Z}_{\geq 0}$, we have
\[
\frac{1}{(j+1)^{\frac{n-1}{n}} (\log(2j+2))^{2}} \geq \frac{1}{b\, (j+1)^{\frac{n-1}{n} + \frac{1}{2n}}} = \frac{1}{b\, (j+1)^{1 - \frac{1}{2n}}}.
\]
Since $1 - 1/(2n) < 1$, by Lemma~\ref{lem:family}~(3), we obtain that
\[
\begin{split}
\mathcal{S}_{n,n}(\hat{g}) = a^{\frac{1}{n}} \sum_{j \geq 0} \Bigl( \sum_{i \geq j} \xi_i^{n} \Bigr)^{\frac{1}{n}}
&\geq \frac{a^{\frac{1}{n}}}{2} \sum_{j \geq 0} \frac{1}{(j+1)^{\frac{n-1}{n}} (\log(2j+2))^{2}}
\\
&\geq \frac{a^{\frac{1}{n}}}{2b} \sum_{j \geq 0} \frac{1}{(j+1)^{1 - \frac{1}{2n}}} = \infty.
\end{split}
\]
\end{proof}
This completes the proof.
\end{proof}

By the statements (2) and (3) of Lemma~\ref{ex:line}, the equivalence in Theorem~\ref{thm:nec}~(1) does not hold for $n = 1$ and $\beta = 1$.
For $n = 1$ and any $\beta \geq 1$, there is a bounded inversely $\beta$-H\"older map $e \colon K_g \to \R$ if and only if $g$ is $(1,\beta)$-summable (Lemma~\ref{lem:line}).

\subsection{Functions whose derivatives are Zygmund}

For functions on $\R^n$, the equivalence of the first two conditions in Theorem~\ref{thm:nec}~(2) for $\kappa = 1$ holds also for the following class, which contains the class $C^{k,1}$.

\begin{definition}[Zygmund functions]
A function $F \colon \R^n \to \R$ is \emph{Zygmund} if it is continuous and, for any compact subset $Q \subsetneq \R^n$, there is a number $c > 0$ with $\vert F(x+h) + F(x-h) - 2F(x)\vert \leq c\,\vert h\vert$ for any $x, h \in \R^n$ with $x, x+h, x-h \in Q$.
\end{definition}

\begin{definition}[Functions of class $C^{k,Z}$]
A function $f \colon \R^n \to \R$ is \emph{of class $C^{k,Z}$} if it is $C^k$ and any of its $k$-th partial derivatives is Zygmund \cite{NortonZygmund}.
\end{definition}

Any function on $\R^n$ of class $C^{k,1}$ is of class $C^{k,Z}$.

\begin{proposition}\label{prop:zygmund}
For any $n \in \mathbb{Z}_{\geq 2}$, the following four conditions are equivalent:
\begin{enumerate}
\item The gap-length sequence $g$ is strongly $(n,k+1)$-summable.
\item There is a $C^{k+1}$ function $f \colon \R^n \to \R$ with $K_g \subseteq f(\mathrm{Crit}(f))$.
\item There is a $C^{k,1}$ function $f \colon \R^n \to \R$ with $K_g \subseteq f(\mathrm{Crit}(f))$.
\item There is a $C^{k,Z}$ function $f \colon \R^n \to \R$ with $K_g \subseteq f(\mathrm{Crit}(f))$.
\end{enumerate}
\end{proposition}

\subsection{The organization of the proofs}

\begin{figure}[t]
\centering
\begin{tikzpicture}[
  box/.style={draw, rounded corners=2pt, align=center, inner sep=5pt, font=\small},
  arr/.style={-{Stealth[length=2mm]}, shorten >=2pt, shorten <=2pt},
  lab/.style={font=\footnotesize, align=center}]
\node[box] (F) at (0,0) {\emph{functions}\\ there is a $C^{k,\kappa}$ function $f \colon M \to \R$ with $K_g \subseteq f(\mathrm{Crit}(f))$};
\node[box, minimum width=8.4cm] (M) at (0,-2.9) {\emph{maps}\\ there is a bounded inversely $\beta$-H\"older map $e \colon K_g \to \R^n$};
\node[box] (G) at (-3.0,-5.9) {\emph{lengths $g_j$}\\ $\mathcal{S}_{n,\beta}(g) < \infty$};
\node[box] (H) at (2.4,-5.9) {\emph{lengths $\hat{g}_j$}\\ $\mathcal{S}_{n,\beta}(\hat{g}) < \infty$};
\draw[arr] (F) -- node[lab, right] {theorem of Norton,\\ Baire category theorem\\ (Lemmas~\ref{lem:pieces}, \ref{lem:piecesZ}, \ref{lem:reduce})} (M);
\draw[arr] ($(M.south)+(-3.0,0)$) -- node[lab, left, xshift=-2pt] {Brunn--Minkowski\\ inequality\\ (Corollary~\ref{cor:bm}), $n \geq 1$} (G.north);
\draw[arr] ($(M.south)+(1.6,0)$) -- node[lab, left, xshift=-2pt] {Theorem~\ref{thm:mapchar},\\ Proposition~\ref{prop:TKg}\\ (Theorem~\ref{thm:nec}~(1)),\\ $n \geq 2$} ($(H.north)+(-0.8,0)$);
\draw[arr] ($(H.north)+(0.8,0)$) -- node[lab, right, xshift=2pt] {Lemma~\ref{lem:place},\\ Corollary~\ref{prop:embed}} ($(M.south)+(3.2,0)$);
\draw[arr] (H.east) to[out=0, in=0, looseness=1.5] node[lab, right, pos=0.5] {Proposition~\ref{prop:sum}\\ (Theorem~\ref{thm:suff})} (F.east);
\draw[arr] (H) -- node[lab, below] {$g_j \leq \hat{g}_j$} (G);
\end{tikzpicture}
\caption{The implications among the three kinds of conditions on a gap-length sequence $g$, where $\beta := k + \kappa$, with the statements in which they are proved. The implication from the maps to the lengths $\hat{g}_j$ holds for any $n \in \mathbb{Z}_{\geq 2}$ and any $\beta \geq 1$.}
\label{fig:mechanism}
\end{figure}
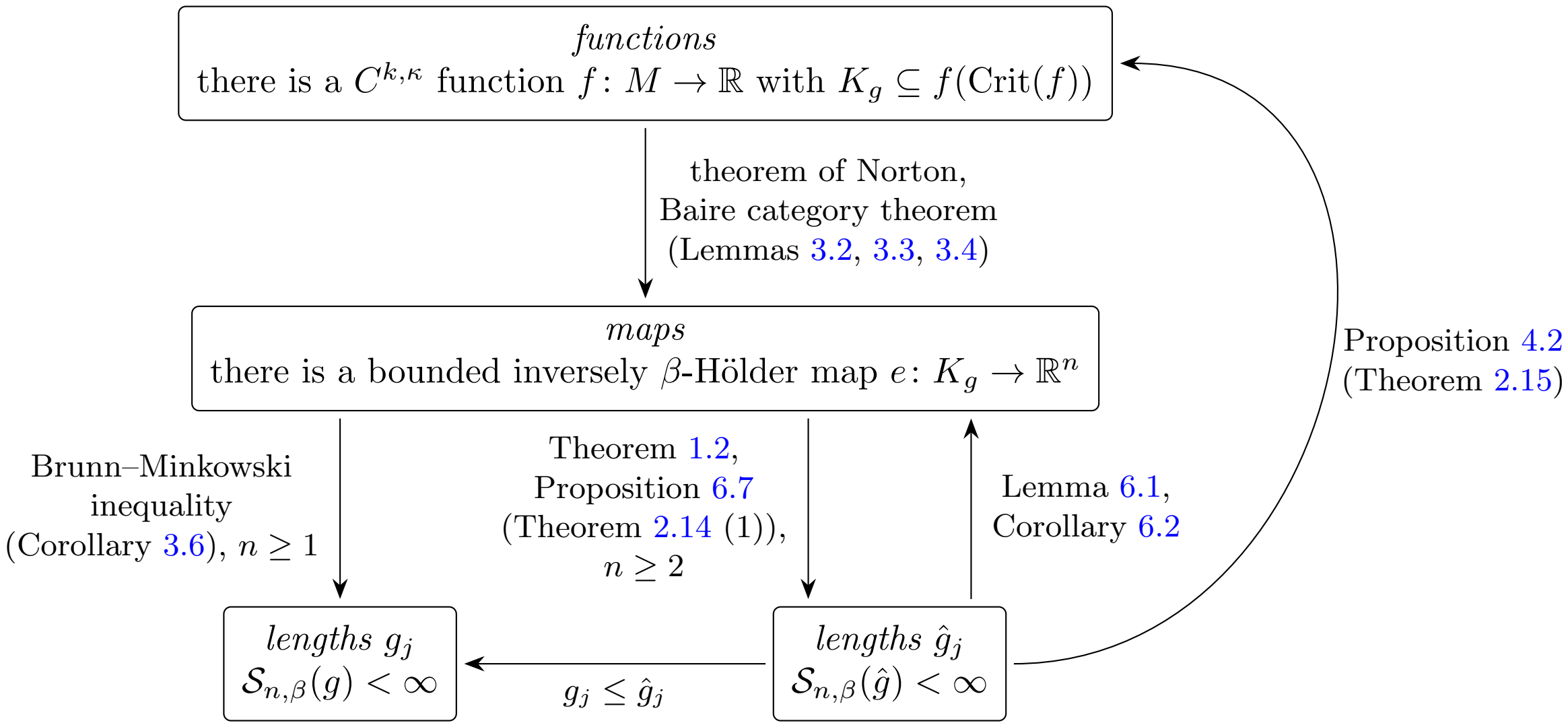

The proofs relate three kinds of conditions on a gap-length sequence $g$: the existence of the functions, the existence of the bounded inversely $\beta$-H\"older maps, and the finiteness of the sums $\mathcal{S}_{n,\beta}(g)$ and $\mathcal{S}_{n,\beta}(\hat{g})$, where $\beta := k + \kappa$.
The implications among them and the statements in which they are proved are shown in Figure~\ref{fig:mechanism} (see also Figure~\ref{fig:dependence}); for Proposition~\ref{prop:zygmund}, the functions are of class $C^{k,Z}$, $\beta = k + 1$, and the Zygmund Morse criticality lemma of Norton \cite{NortonZygmund} is used in place of the theorem of Norton \cite[Theorem~3]{Norton}.

\subsection{The numbers \texorpdfstring{$T_{n,\beta}$}{T}}

For arbitrary compact subsets of $\R$, we introduce the following numbers in order to state the condition in Theorem~\ref{thm:mapchar} without a choice of a decomposition of the subsets.

\begin{definition}[The numbers $T_{n,\beta}(B)$]\label{def:T}
Let $\beta > 0$.
For any finite subset $B \subsetneq \R$, define a number $T_{n,\beta}(B) \geq 0$ by induction on the number of the points of $B$ as follows: if $B$ has at most one point, then $T_{n,\beta}(B) := 0$, and if $B$ has at least two points, then
\[
T_{n,\beta}(B) := \mathrm{diam}(B)^{\frac{1}{\beta}} + \min \bigl( T_{n,\beta}(B^-)^n + T_{n,\beta}(B^+)^n \bigr)^{\frac{1}{n}}
\]
where the minimum is taken over the pairs of non-empty subsets $B^-$ and $B^+$ with $B = B^- \sqcup B^+$ and $\max B^- < \min B^+$.
\end{definition}

\section{The necessary condition in terms of the gaps}\label{sec:binary}

In this section, we prove Theorem~\ref{thm:cv} in two steps (Figure~\ref{fig:mechanism}): from the functions to the maps (Lemmas~\ref{lem:pieces} and \ref{lem:reduce}), and from the maps to the lengths of the gaps (Lemma~\ref{lem:bm} and Corollary~\ref{cor:bm}).
The first step uses the following lemma, which is a theorem of Norton and which bounds the differences of the critical values after a decomposition of the set of the critical points into countably many subsets.

\begin{lemma}[{\cite[Theorem~3~(ii) and (iii)]{Norton}}]\label{thm:norton}
For any subset $A \subseteq \R^n$, there are subsets $A_i \subseteq A$ for any $i \in \mathbb{Z}_{\geq 0}$ with $A = \bigcup_{i \in \mathbb{Z}_{\geq 0}} A_i$ such that $A_0$ is countable and that, for any $C^{k,\kappa}$ function $F \colon \R^n \to \R$ with $A \subseteq \mathrm{Crit}(F)$ and any $i \in \mathbb{Z}_{\geq 1}$, there is a number $H_i > 0$ with $\vert F(x) - F(y)\vert \leq H_i \vert x - y\vert^{k+\kappa}$ for any $x, y \in A_i$.
\end{lemma}

For the set of the critical points of one function, which is the case used in this paper, a decomposition of this form is given also in \cite[Theorem~3.1]{Kucera}.
We use Lemma~\ref{thm:norton} in the following form.

\begin{lemma}\label{lem:pieces}
For any $C^{k,\kappa}$ function $f \colon M \to \R$, there are a countable subset $Z \subsetneq \R$ and a countable family $\{ F_i \colon B_i \to \R \}_{i \in \Lambda}$ of functions on compact subsets $B_i \subsetneq \R^n$ with constants $H_i > 0$ such that $f(\mathrm{Crit}(f)) = Z \cup \bigcup_{i \in \Lambda} F_i(B_i)$ and that $\vert F_i(x) - F_i(y)\vert \leq H_i \vert x - y\vert^{k+\kappa}$ for any $i \in \Lambda$ and any $x, y \in B_i$.
\end{lemma}

\begin{proof}
By the definition of the $C^{k,\kappa}$ functions on $M$ and since $M$ is second countable, there are charts $\varphi_c \colon W_c \to \R^n$ of $M$, $C^{k,\kappa}$ functions $G_c \colon U_c \to \R$ on open subsets $U_c \subseteq \R^n$, and compact subsets $D_c \subseteq U_c \cap \varphi_c(W_c)$ for any $c \in \mathbb{Z}_{\geq 1}$ such that $G_c = f \circ \varphi_c^{-1}$ on $U_c \cap \varphi_c(W_c)$ for any $c \in \mathbb{Z}_{\geq 1}$ and that $M = \bigcup_{c \in \mathbb{Z}_{\geq 1}} \varphi_c^{-1}(D_c)$.

\begin{claim}\label{claim:pieces}
For any $c \in \mathbb{Z}_{\geq 1}$, there are a countable subset $Z_c \subsetneq \R$ and a countable family $\{ F_{c,i} \colon B_{c,i} \to \R \}_{i \in \mathbb{Z}_{\geq 1}}$ of functions on compact subsets $B_{c,i} \subsetneq \R^n$ with constants $H_{c,i} > 0$ such that $\vert F_{c,i}(x) - F_{c,i}(y)\vert \leq H_{c,i} \vert x - y\vert^{k+\kappa}$ for any $i \in \mathbb{Z}_{\geq 1}$ and any $x, y \in B_{c,i}$ and that
\[
f(\mathrm{Crit}(f) \cap \varphi_c^{-1}(D_c)) = Z_c \cup \bigcup_{i \in \mathbb{Z}_{\geq 1}} F_{c,i}(B_{c,i}) .
\]
\end{claim}

\begin{proof}[Proof of Claim~\ref{claim:pieces}]
Fix any $c \in \mathbb{Z}_{\geq 1}$.
Fix a $C^\infty$ function $\chi_c \colon \R^n \to [0,1]$ with compact support contained in $U_c$ which is $1$ on a neighborhood of $D_c$, and let $F_c \colon \R^n \to \R$ be the function defined by $F_c := \chi_c \cdot G_c$ on $U_c$ and $F_c := 0$ elsewhere.
Then $F_c$ is of class $C^{k,\kappa}$.
By the definition of the critical points of $f$, the subset $A_c := \varphi_c(\mathrm{Crit}(f) \cap W_c) \cap D_c \subseteq U_c$ is the set of the points of $D_c$ at which the differential of $G_c$ is zero.
Therefore, the subset $A_c$ is a compact subset of $\mathrm{Crit}(F_c)$ with
\[
\begin{split}
F_c(A_c) &= (\chi_c \cdot G_c)(A_c) = G_c(A_c) = (f \circ \varphi_c^{-1})(A_c)
\\
&= (f \circ \varphi_c^{-1})(\varphi_c(\mathrm{Crit}(f) \cap W_c) \cap D_c) = f(\mathrm{Crit}(f) \cap \varphi_c^{-1}(D_c)).
\end{split}
\]
By Lemma~\ref{thm:norton}, there are subsets $A_{c,i} \subseteq A_c$ for any $i \in \mathbb{Z}_{\geq 0}$ with $A_c = \bigcup_{i \in \mathbb{Z}_{\geq 0}} A_{c,i}$ such that $A_{c,0}$ is countable and that, for any $i \in \mathbb{Z}_{\geq 1}$, there is a number $H_{c,i} > 0$ with $\vert F_c(x) - F_c(y)\vert \leq H_{c,i} \vert x - y\vert^{k+\kappa}$ for any $x, y \in A_{c,i}$.
For any $i \in \mathbb{Z}_{\geq 1}$, the closure $B_{c,i} := \overline{A_{c,i}}$ of $A_{c,i}$ is a compact subset of $A_c$.
Since $F_c$ is continuous, we have $\vert F_c(x) - F_c(y)\vert \leq H_{c,i} \vert x - y\vert^{k+\kappa}$ for any $x, y \in B_{c,i}$.
Since $A_c = \bigcup_{i \in \mathbb{Z}_{\geq 0}} A_{c,i}$ and $A_{c,i} \subseteq B_{c,i} \subseteq A_c$ for any $i \in \mathbb{Z}_{\geq 1}$, we have
\[
f(\mathrm{Crit}(f) \cap \varphi_c^{-1}(D_c)) = F_c(A_c) = F_c(A_{c,0}) \cup \bigcup_{i \in \mathbb{Z}_{\geq 1}} F_c(B_{c,i})
\]
and so the assertion holds for $Z_c := F_c(A_{c,0})$ and the restrictions $F_{c,i} := F_c\vert_{B_{c,i}}$.
\end{proof}

Since $M = \bigcup_{c \in \mathbb{Z}_{\geq 1}} \varphi_c^{-1}(D_c)$, by Claim~\ref{claim:pieces}, we have
\[
f(\mathrm{Crit}(f)) = \bigcup_{c \in \mathbb{Z}_{\geq 1}} Z_c \cup \bigcup_{c \in \mathbb{Z}_{\geq 1}} \bigcup_{i \in \mathbb{Z}_{\geq 1}} F_{c,i}(B_{c,i})
\]
and the subset $Z := \bigcup_{c \in \mathbb{Z}_{\geq 1}} Z_c$ is countable.
Therefore, the assertion holds for $Z$ and the family $\{ F_{c,i} \colon B_{c,i} \to \R \}_{(c,i) \in \Lambda}$ with the constants $H_{c,i}$, where $\Lambda := \mathbb{Z}_{\geq 1} \times \mathbb{Z}_{\geq 1}$.
\end{proof}

For $C^{k,Z}$ functions on $\R^n$, the Zygmund Morse criticality lemma of Norton gives a decomposition of the same form with the exponent $k+1$.

\begin{lemma}\label{lem:piecesZ}
For any $C^{k,Z}$ function $f \colon \R^n \to \R$, there is a countable family $\{ B_i \}_{i \in \Lambda}$ of compact subsets $B_i \subsetneq \R^n$ with constants $H_i > 0$ such that $f(\mathrm{Crit}(f)) = \bigcup_{i \in \Lambda} f(B_i)$ and that $\vert f(x) - f(y)\vert \leq H_i \vert x - y\vert^{k+1}$ for any $i \in \Lambda$ and any $x, y \in B_i$.
\end{lemma}

\begin{proof}
By \cite[Zygmund Morse Criticality Lemma]{NortonZygmund} for the subset $\mathrm{Crit}(f) \subseteq \R^n$, there are bounded subsets $A_i \subseteq \mathrm{Crit}(f)$ and numbers $H_i > 0$ for any $i \in \mathbb{Z}_{\geq 1}$ with $\mathrm{Crit}(f) = \bigcup_{i \in \mathbb{Z}_{\geq 1}} A_i$ such that $\vert f(x) - f(y)\vert \leq H_i \vert x - y\vert^{k+1}$ for any $i \in \mathbb{Z}_{\geq 1}$ and any $x, y \in A_i$.
For any $i \in \mathbb{Z}_{\geq 1}$, the closure $B_i := \overline{A_i}$ of $A_i$ is a compact subset of the closed subset $\mathrm{Crit}(f)$.
Since $f$ is continuous, we have $\vert f(x) - f(y)\vert \leq H_i \vert x - y\vert^{k+1}$ for any $x, y \in B_i$.
Therefore, the assertion holds for the family $\{ B_i \}_{i \in \Lambda}$ with the constants $H_i$, where $\Lambda := \mathbb{Z}_{\geq 1}$.
\end{proof}

The following lemma is the common part of the proofs of the necessity in Theorem~\ref{thm:cv}, Theorem~\ref{thm:nec}~(2), and Proposition~\ref{prop:zygmund}, in which the class of the functions is used only through Lemmas~\ref{lem:pieces} and \ref{lem:piecesZ}.

\begin{lemma}\label{lem:reduce}
Let $\beta > 0$, let $Z \subsetneq \R$ be a countable subset, and let $\{ F_i \colon B_i \to \R \}_{i \in \Lambda}$ be a countable family of functions on compact subsets $B_i \subsetneq \R^n$ with constants $H_i > 0$ such that $\vert F_i(x) - F_i(y)\vert \leq H_i \vert x - y\vert^{\beta}$ for any $i \in \Lambda$ and any $x, y \in B_i$.
If $K_g \subseteq Z \cup \bigcup_{i \in \Lambda} F_i(B_i)$, then there is a bounded inversely $\beta$-H\"older map $e \colon K_g \to \R^n$.
\end{lemma}

\begin{proof}
Suppose that $K_g \subseteq Z \cup \bigcup_{i \in \Lambda} F_i(B_i)$.
Since $K_g$ is uncountable and $Z$ is countable, we have $\Lambda \neq \emptyset$.

\begin{claim}\label{claim:reduce:one}
There are an element $i \in \Lambda$, an integer $m \geq 0$, a word $w \in \{0,1\}^m$, and an inversely $\beta$-H\"older map $e_w \colon K_g \cap I_w \to B_i$ with constant $H_i$.
\end{claim}

\begin{proof}[Proof of Claim~\ref{claim:reduce:one}]
For any $i \in \Lambda$, by the assumption on $F_i$ and since $\beta > 0$, the function $F_i$ is continuous, and so $F_i(B_i)$ is compact.
By $K_g \subseteq Z \cup \bigcup_{i \in \Lambda} F_i(B_i)$, since $K_g \cap Z$ and $\Lambda$ are countable, the Cantor subset
\[
K_g = \bigcup_{z \in K_g \cap Z} \{z\} \cup \bigcup_{i \in \Lambda} (K_g \cap F_i(B_i))
\]
is a countable union of closed subsets of $K_g$.
Because $K_g$ has no isolated points, any one-point subset of $K_g$ has empty interior in $K_g$.
By the Baire category theorem for $K_g$, there is an element $i \in \Lambda$ such that $K_g \cap F_i(B_i)$ has non-empty interior in $K_g$.
Since $\hat{g}_j \leq 2^{-j-1}$ for any $j \in \mathbb{Z}_{\geq 0}$ by Lemma~\ref{lem:Kg}~(2), there are an integer $m \geq 0$ and a word $w \in \{0,1\}^m$ with $K_g \cap I_w \subseteq F_i(B_i)$.
For any $t \in K_g \cap I_w$, choose a point $e_w(t) \in F_i^{-1}(t) \subsetneq B_i$.
Then we have
\[
\vert t - t'\vert = \vert F_i(e_w(t)) - F_i(e_w(t'))\vert \leq H_i \vert e_w(t) - e_w(t')\vert^{\beta}
\]
for any $t, t' \in K_g \cap I_w$.
\end{proof}

Let $i$, $m$, $w$, and $e_w$ be as in Claim~\ref{claim:reduce:one}.

\begin{claim}\label{claim:reduce:copies}
There is an inversely $\beta$-H\"older map $e \colon K_g \to \R^n$ with constant $H_i$ whose image is contained in a union of $2^m$ translates of $B_i$.
\end{claim}

\begin{proof}[Proof of Claim~\ref{claim:reduce:copies}]
Put $N := \mathrm{diam}(B_i) + (\hat{g}_0/H_i)^{1/\beta}$ and $u := (1, 0, \ldots, 0) \in \R^n$, fix an injection $\iota \colon \{0,1\}^m \to \mathbb{Z}$, and put $t_v := \min I_v$ for any $v \in \{0,1\}^m$.
By $K_g = \bigsqcup_{v \in \{0,1\}^m} (K_g \cap I_v)$, since $K_g \cap I_v$ is the image of $K_g \cap I_w$ under the translation by $t_v - t_w$ for any $v \in \{0,1\}^m$, we can define a map $e \colon K_g \to \R^n$ by $e(t) := e_w(t - t_v + t_w) + \iota(v) N u$ for any $v \in \{0,1\}^m$ and any $t \in K_g \cap I_v$.
Then we have $e(K_g) \subseteq \bigcup_{v \in \{0,1\}^m} (B_i + \iota(v) N u)$.

Fix any $t, t' \in K_g$.
Then there are words $v, v' \in \{0,1\}^m$ with $t \in I_v$ and $t' \in I_{v'}$.
Suppose that $v = v'$.
Since $t, t' \in K_g \cap I_v$, the points $s := t - t_v + t_w$ and $s' := t' - t_v + t_w$ are contained in the domain $K_g \cap I_w$ of $e_w$, and we have $s - s' = t - t'$.
By Claim~\ref{claim:reduce:one}, we have
\[
\vert t - t'\vert = \vert s - s'\vert \leq H_i \vert e_w(s) - e_w(s')\vert^{\beta} = H_i \vert e(t) - e(t')\vert^{\beta} .
\]
Suppose that $v \neq v'$.
Put $x := e_w(t - t_v + t_w)$ and $x' := e_w(t' - t_{v'} + t_w)$.
Since $x, x' \in B_i$, we have $\vert x - x'\vert \leq \mathrm{diam}(B_i)$.
Since $e(t) - e(t') = (x - x') + (\iota(v) - \iota(v')) N u$ and $\iota$ is injective, we have
\[
\vert e(t) - e(t')\vert \geq \vert\iota(v) - \iota(v')\vert N - \vert x - x'\vert \geq N - \mathrm{diam}(B_i) = \Bigl( \frac{\hat{g}_0}{H_i} \Bigr)^{\frac{1}{\beta}} .
\]
Since $t, t' \in K_g \subseteq [0,\hat{g}_0]$, we have $\vert t - t'\vert \leq \hat{g}_0$.
Therefore, we obtain that
\[
\vert t - t'\vert \leq \hat{g}_0 \leq H_i \vert e(t) - e(t')\vert^{\beta} .
\]
\end{proof}

Since $B_i$ is bounded, the map $e$ in Claim~\ref{claim:reduce:copies} is bounded, and so the assertion holds.
\end{proof}

The assertion on maps which we use for Theorem~\ref{thm:cv} is obtained from the Brunn--Minkowski inequality: taking the neighborhood of radius $\rho$ of a subset of $\R^n$ increases the radius of the ball of the same volume at least by $\rho$, and taking the disjoint union of two subsets of the same volume multiplies this radius by $2^{1/n}$ (Lemma~\ref{lem:bm}), which is the reason why the $n$-th roots appear in Theorem~\ref{thm:cv}.

To apply the Brunn--Minkowski inequality to neighborhoods, note that $B_\rho(S) = S + B_\rho(0)$ for any subset $S \subseteq \R^n$ and any $\rho \geq 0$.

\begin{lemma}\label{lem:bm}
Let $e \colon K_g \to \R^n$ be a bounded map, and $(\rho_j)_{j \geq 0}$ a non-increasing sequence of positive numbers such that
\[
\min_{w \in \{0,1\}^j}\, \inf_{t_0 \in K_g \cap I_{w0}}\, \inf_{t_1 \in K_g \cap I_{w1}} \vert e(t_0) - e(t_1)\vert \geq 2\rho_j
\]
for any $j \in \mathbb{Z}_{\geq 0}$.
Then
\[
\rho_0 + (1 - 2^{-\frac{1}{n}}) \sum_{j \geq 1} 2^{\frac{j}{n}} \rho_j \leq \left( \frac{\Leb(B_{\rho_0}(e(K_g)))}{\omega_n} \right)^{\frac{1}{n}} < \infty .
\]
In particular, we have $\sum_{j \geq 0} 2^{j/n} \rho_j < \infty$.
\end{lemma}

\begin{proof}
Since $e(K_g)$ is bounded, the second inequality holds.
For any $j \in \mathbb{Z}_{\geq 0}$ and any $w \in \{0,1\}^{j+1}$, put $X_w := B_{\rho_j}(e(K_g \cap I_w))$, which is a non-empty bounded open subset of $\R^n$, and denote by $R(w) := (\Leb(X_w)/\omega_n)^{1/n}$ the radius of the balls whose Lebesgue measure is $\Leb(X_w)$.
Since $X_w$ contains an open ball of radius $\rho_j$, we have $R(w) \geq \rho_j$.

\begin{claim}\label{claim:bm}
For any $j \in \mathbb{Z}_{\geq 0}$ and any $w \in \{0,1\}^{j+1}$, we have
\[
R(w) \geq \bigl( R(w0)^n + R(w1)^n \bigr)^{\frac{1}{n}} + \rho_j - \rho_{j+1}.
\]
\end{claim}

\begin{proof}[Proof of Claim~\ref{claim:bm}]
Fix any $j \in \mathbb{Z}_{\geq 0}$ and any $w \in \{0,1\}^{j+1}$.
By the assumption for the integer $j+1$, we have
\[
\inf_{t_0 \in K_g \cap I_{w0}}\, \inf_{t_1 \in K_g \cap I_{w1}} \vert e(t_0) - e(t_1)\vert \geq 2\rho_{j+1}
\]
and so $X_{w0} \cap X_{w1} = \emptyset$.
Since $\rho_j \geq \rho_{j+1}$, we have $X_w = B_{\rho_j - \rho_{j+1}}(X_{w0} \sqcup X_{w1})$.
By the Brunn--Minkowski inequality \cite[Theorem~4.1]{Gardner}, we have
\[
\begin{split}
R(w) = \frac{\Leb(X_w)^{\frac{1}{n}}}{\omega_n^{\frac{1}{n}}} &= \frac{\Leb(B_{\rho_j - \rho_{j+1}}(X_{w0} \sqcup X_{w1}))^{\frac{1}{n}}}{\omega_n^{\frac{1}{n}}}
\\
&\geq \frac{\Leb(X_{w0} \sqcup X_{w1})^{\frac{1}{n}} + \Leb(B_{\rho_j - \rho_{j+1}}(0))^{\frac{1}{n}}}{\omega_n^{\frac{1}{n}}}
\\
&= \bigl( R(w0)^n + R(w1)^n \bigr)^{\frac{1}{n}} + \rho_j - \rho_{j+1}.
\end{split}
\]
\end{proof}

Put $R_j := \min_{w \in \{0,1\}^{j+1}} R(w)$ for any $j \in \mathbb{Z}_{\geq 0}$.
Since $X_w = B_{\rho_0}(e(K_g \cap I_w)) \subseteq B_{\rho_0}(e(K_g))$ for any $w \in \{0,1\}$, we have
\begin{equation}\label{eq:bm:upper}
R_0 = \min_{w \in \{0,1\}} R(w) = \min_{w \in \{0,1\}} \left( \frac{\Leb(X_w)}{\omega_n} \right)^{\frac{1}{n}} \leq \left( \frac{\Leb(B_{\rho_0}(e(K_g)))}{\omega_n} \right)^{\frac{1}{n}} .
\end{equation}
By Claim~\ref{claim:bm} and by the inequality $R(w) \geq \rho_j$ for any $w \in \{0,1\}^{j+1}$, we have
\begin{equation}\label{eq:bm:rec}
R_j \geq 2^{\frac{1}{n}} R_{j+1} + \rho_j - \rho_{j+1}
\end{equation}
and $R_j \geq \rho_j$ for any $j \in \mathbb{Z}_{\geq 0}$.

\begin{claim}\label{claim:bm:sum}
For any $m \in \mathbb{Z}_{\geq 0}$, we have
\[
R_0 \geq 2^{\frac{m+1}{n}} R_{m+1} + \sum_{j=0}^{m} 2^{\frac{j}{n}} (\rho_j - \rho_{j+1}).
\]
\end{claim}

\begin{proof}[Proof of Claim~\ref{claim:bm:sum}]
We show the assertion by induction on $m$.
If $m = 0$, then the assertion is the inequality~\eqref{eq:bm:rec} for $j = 0$.
Suppose that $m \geq 1$ and that the assertion holds for $m - 1$.
By the inductive hypothesis and the inequality~\eqref{eq:bm:rec} for $j = m$, we have
\[
\begin{split}
R_0 &\geq 2^{\frac{m}{n}} R_m + \sum_{j=0}^{m-1} 2^{\frac{j}{n}} (\rho_j - \rho_{j+1})
\\
&\geq 2^{\frac{m}{n}} \bigl( 2^{\frac{1}{n}} R_{m+1} + \rho_m - \rho_{m+1} \bigr) + \sum_{j=0}^{m-1} 2^{\frac{j}{n}} (\rho_j - \rho_{j+1})
\\
&= 2^{\frac{m+1}{n}} R_{m+1} + \sum_{j=0}^{m} 2^{\frac{j}{n}} (\rho_j - \rho_{j+1}).
\end{split}
\]
Therefore, the assertion holds for $m$.
\end{proof}

Fix any $m \in \mathbb{Z}_{\geq 0}$.
By Claim~\ref{claim:bm:sum} and the inequality $R_{m+1} \geq \rho_{m+1}$, we obtain that
\[
\begin{split}
R_0 &\geq 2^{\frac{m+1}{n}} \rho_{m+1} + \sum_{j=0}^{m} 2^{\frac{j}{n}} (\rho_j - \rho_{j+1}) = \sum_{j=0}^{m+1} 2^{\frac{j}{n}} \rho_j - \sum_{j=0}^{m} 2^{\frac{j}{n}} \rho_{j+1}
\\
&= \rho_0 + \sum_{j=1}^{m+1} 2^{\frac{j}{n}} \rho_j - \sum_{j=1}^{m+1} 2^{\frac{j-1}{n}} \rho_j = \rho_0 + (1 - 2^{-\frac{1}{n}}) \sum_{j=1}^{m+1} 2^{\frac{j}{n}} \rho_j.
\end{split}
\]
Since $m \in \mathbb{Z}_{\geq 0}$ is chosen arbitrarily, by the inequality~\eqref{eq:bm:upper}, we obtain the first inequality.
\end{proof}

For $n = 1$, the inequality in Claim~\ref{claim:bm} is elementary, and the proof does not use the Brunn--Minkowski inequality.
Lemma~\ref{lem:bm} implies the following necessary condition for the existence of bounded inversely $\beta$-H\"older maps from $K_g$ into $\R^n$.

\begin{corollary}\label{cor:bm}
For any $\beta > 0$, if there is a bounded inversely $\beta$-H\"older map $e \colon K_g \to \R^n$, then $g$ is $(n,\beta)$-summable.
\end{corollary}

\begin{proof}
Let $e \colon K_g \to \R^n$ be a bounded inversely $\beta$-H\"older map with constant $C > 0$.
Put $\rho_j := (g_j/C)^{1/\beta}/2$ for any $j \in \mathbb{Z}_{\geq 0}$.
Since $g$ is non-increasing, the sequence $(\rho_j)_{j \geq 0}$ is non-increasing.
Since $e$ is inversely $\beta$-H\"older with constant $C$, by Lemma~\ref{lem:Kg}~(3), we have
\[
\begin{split}
&\min_{w \in \{0,1\}^j}\, \inf_{t_0 \in K_g \cap I_{w0}}\, \inf_{t_1 \in K_g \cap I_{w1}} \vert e(t_0) - e(t_1)\vert\\
&\geq \min_{w \in \{0,1\}^j}\, \min_{t_0 \in K_g \cap I_{w0}}\, \min_{t_1 \in K_g \cap I_{w1}} \Bigl( \frac{\vert t_0 - t_1\vert}{C} \Bigr)^{\frac{1}{\beta}} \geq \Bigl( \frac{g_j}{C} \Bigr)^{\frac{1}{\beta}} = 2\rho_j
\end{split}
\]
for any $j \in \mathbb{Z}_{\geq 0}$.
Therefore, the map $e$ and the sequence $(\rho_j)_{j \geq 0}$ satisfy the assumption of Lemma~\ref{lem:bm}.
By Lemma~\ref{lem:bm}, we have
\[
\mathcal{S}_{n,\beta}(g) = \sum_{j \geq 0} 2^{\frac{j}{n}} g_j^{\frac{1}{\beta}} = 2 C^{\frac{1}{\beta}} \sum_{j \geq 0} 2^{\frac{j}{n}} \rho_j < \infty
\]
and so $g$ is $(n,\beta)$-summable.
\end{proof}

For $n \geq 2$, Corollary~\ref{cor:bm} follows also from \cite[Theorem~7]{AC}, whose proof uses the isoperimetric inequality and the coarea formula in place of the Brunn--Minkowski inequality.

We now prove Theorem~\ref{thm:cv}, which follows from Lemmas~\ref{lem:pieces} and \ref{lem:reduce} and Corollary~\ref{cor:bm}.

\begin{proof}[Proof of Theorem~\ref{thm:cv}]
Put $\beta := k + \kappa$, and let $f \colon M \to \R$ be a $C^{k,\kappa}$ function with $K_g \subseteq f(\mathrm{Crit}(f))$.
By Lemma~\ref{lem:pieces}, there are a countable subset $Z \subsetneq \R$ and a countable family $\{ F_i \colon B_i \to \R \}_{i \in \Lambda}$ of functions on compact subsets $B_i \subsetneq \R^n$ with constants $H_i > 0$ such that
\[
K_g \subseteq f(\mathrm{Crit}(f)) = Z \cup \bigcup_{i \in \Lambda} F_i(B_i)
\]
and that $\vert F_i(x) - F_i(y)\vert \leq H_i \vert x - y\vert^{\beta}$ for any $i \in \Lambda$ and any $x, y \in B_i$.
By Lemma~\ref{lem:reduce}, there is a bounded inversely $\beta$-H\"older map $e \colon K_g \to \R^n$.
By Corollary~\ref{cor:bm}, the gap-length sequence $g$ is $(n,k+\kappa)$-summable.
\end{proof}

The condition in Theorem~\ref{thm:cv} is compared with the finiteness of the spread and with the bounds of the covering numbers as follows.

\begin{lemma}\label{lem:compare}
The following statements hold for any integer $k > n$ and the numbers $\alpha_j := 2^{j/n} g_j^{1/k}$ for any $j \in \mathbb{Z}_{\geq 0}$:
\begin{enumerate}
\item We have $V_{n/k}(K_g) = \sum_{j \geq 0} \alpha_j^n$, and the condition in Theorem~\ref{thm:cv} for $\kappa = 0$ is $\sum_{j \geq 0} \alpha_j < \infty$.
\item If there is a number $C > 0$ such that $K_g$ is covered by at most $C \varepsilon^{-n/k}$ intervals of length $2\varepsilon$ for any sufficiently small $\varepsilon > 0$, then $\sup_{j \geq 0} \alpha_j < \infty$.
\item If $g_j = b \lambda^j$ for some $\lambda \in (0,1/2)$, some $b \in (0,(1 - 2\lambda)/2]$, and any $j \in \mathbb{Z}_{\geq 0}$, then the three conditions $\sum_{j \geq 0} \alpha_j^n < \infty$, $\sum_{j \geq 0} \alpha_j < \infty$, and $2 \lambda^{n/k} < 1$ are equivalent.
\item The condition $\sum_{j \geq 0} \alpha_j < \infty$ implies the condition $\sum_{j \geq 0} \alpha_j^n < \infty$, which implies the condition $\sup_{j \geq 0} \alpha_j < \infty$.
\item If $K_g \subseteq f(\mathrm{Crit}(f) \cap B)$ for a closed ball $B \subsetneq \R^n$ and a $C^k$ function $f$ on an open neighborhood of $B$, then $\sup_{j \geq 0} \alpha_j < \infty$.
\end{enumerate}
\end{lemma}

\begin{proof}
Since $K_g$ has Lebesgue measure zero by Lemma~\ref{lem:Kg}~(4) and the gaps of $K_g$ are $2^j$ open intervals of length $g_j$ for any $j \in \mathbb{Z}_{\geq 0}$, we have $V_{n/k}(K_g) = \sum_{j \geq 0} 2^j g_j^{n/k} = \sum_{j \geq 0} \alpha_j^n$.
The second assertion follows from the definition of $\alpha_j$.
Therefore, the statement (1) holds.

Suppose that there is a number $C > 0$ as in the statement (2).
Fix $\varepsilon_0 > 0$ such that $K_g$ is covered by at most $C \varepsilon^{-n/k}$ intervals of length $2\varepsilon$ for any $\varepsilon \in (0,\varepsilon_0)$.

\begin{claim}\label{claim:compare}
For any $j \in \mathbb{Z}_{\geq 0}$ with $g_j < 2\varepsilon_0$, we have $\alpha_j^n \leq C\, 2^{n/k - 1}$.
\end{claim}

\begin{proof}[Proof of Claim~\ref{claim:compare}]
Fix any $j \in \mathbb{Z}_{\geq 0}$ with $g_j < 2\varepsilon_0$ and any $\varepsilon \in (0, g_j/2)$.
Any of the $2^{j+1}$ intervals $I_w$ with $w \in \{0,1\}^{j+1}$ intersects $K_g$, and any two of them are separated by a gap of $K_g$ of length $g_i$ for some $i \in \{0, \ldots, j\}$, whose length is at least $g_j$.
Therefore, any interval of length $2\varepsilon$ intersects at most one of them, and so $2^{j+1} \leq C \varepsilon^{-n/k}$.
Since $\varepsilon \in (0, g_j/2)$ is chosen arbitrarily, we obtain that $2^{j+1} \leq C (g_j/2)^{-n/k}$, and so
\[
\alpha_j^n = 2^j g_j^{\frac{n}{k}} = \frac{1}{2} \cdot 2^{j+1} g_j^{\frac{n}{k}} \leq \frac{1}{2}\, C \Bigl( \frac{g_j}{2} \Bigr)^{-\frac{n}{k}} g_j^{\frac{n}{k}} = C\, 2^{\frac{n}{k} - 1} .
\]
\end{proof}

Since $\lim_{j \to \infty} g_j = 0$, the inequality in Claim~\ref{claim:compare} holds for all but finitely many integers $j \geq 0$.
Therefore, the statement (2) holds.

Suppose that $g_j = b \lambda^j$ for some $\lambda$, some $b$, and any $j \in \mathbb{Z}_{\geq 0}$ as in the statement (3).
Since $\alpha_j = b^{1/k} (2^{1/n} \lambda^{1/k})^j$ for any $j \in \mathbb{Z}_{\geq 0}$, any of the first two conditions holds if and only if $2^{1/n} \lambda^{1/k} < 1$, which is equivalent to $2 \lambda^{n/k} < 1$.
Therefore, the statement (3) holds.
If $\sum_{j \geq 0} \alpha_j < \infty$, then $\alpha_j \leq 1$ for any sufficiently large $j$, and so $\alpha_j^n \leq \alpha_j$ for any such $j$, which implies the statement (4).
Let $B$ and $f$ be as in the statement (5).
By the bound of the covering numbers of the sets of critical values in \cite[Theorem~1.1]{YomdinNear} (see also \cite[Theorem~9.2]{YomdinComte} and \cite[(3.4)]{GoldmanYomdin}), there is a number $C > 0$ such that $f(\mathrm{Crit}(f) \cap B)$ is covered by at most $C \varepsilon^{-n/k}$ intervals of length $2\varepsilon$ for any sufficiently small $\varepsilon > 0$, and so the statement (5) follows from the statement (2).
\end{proof}

For $n \geq 2$, the first two conditions in Lemma~\ref{lem:compare}~(4) are not equivalent (Theorem~\ref{cor:spread}~(1)).

The $n/(k+\kappa)$-dimensional Hausdorff measure of the set of the critical values of a $C^{k,\kappa}$ function on an open subset of $\R^n$ is zero \cite[Theorem~4.2]{Kucera}, \cite{Moreira} (see also \cite[Theorem~1]{BatesMoreira}, and \cite[Theorem~1]{Kaufman} for $n = 1$).
The condition in Theorem~\ref{thm:cv} is stronger than the vanishing of this measure, as follows (see also \cite[Lemma~2]{BesicovitchTaylor}, by which the measure of $K_g$ is zero if $\sum_{j \geq 0} 2^j g_j^{n/(k+\kappa)} < \infty$).

\begin{lemma}\label{lem:hausdorff}
The following statements hold:
\begin{enumerate}
\item If $k + \kappa > n$ and $\mathcal{S}_{n,k+\kappa}(g) < \infty$, then the $n/(k+\kappa)$-dimensional Hausdorff measure of $K_g$ is zero.
\item For any integers $k > n \geq 2$, the gap-length sequence $g$ defined by $(k,a,\xi)$ for $\xi := ((j+1)^{-1})_{j \geq 0}$ and any number $a$ as in Definition~\ref{def:family}, which is the sequence in the proof of Claim~\ref{claim:spread1}, satisfies that the $n/k$-dimensional Hausdorff measure of $K_g$ is zero and that $\mathcal{S}_{n,k}(g) = \infty$.
\end{enumerate}
\end{lemma}

\begin{proof}
Suppose that $k + \kappa > n$, and put $\beta := k + \kappa$.
If $\mathcal{S}_{n,\beta}(g) < \infty$, then $\mathcal{S}_{n,\beta}(\hat{g}) < \infty$ by Lemma~\ref{lem:series}~(4), and so $\lim_{j \to \infty} 2^{j/n} \hat{g}_j^{1/\beta} = 0$.
Since $K_g \subseteq \bigcup_{w \in \{0,1\}^j} I_w$ for any $j \in \mathbb{Z}_{\geq 0}$, $\lim_{j \to \infty} \hat{g}_j = 0$, and
\[
\sum_{w \in \{0,1\}^j} \Leb(I_w)^{\frac{n}{\beta}} = 2^j \hat{g}_j^{\frac{n}{\beta}} = \bigl( 2^{\frac{j}{n}} \hat{g}_j^{\frac{1}{\beta}} \bigr)^n \to 0 \quad \text{as } j \to \infty ,
\]
the $n/\beta$-dimensional Hausdorff measure of $K_g$ is zero.

Let $k > n \geq 2$ be integers, and let $g$ and $a$ be as in the statement (2).
Then $g$ satisfies $g_i \leq 2^{-(i-j)k/n} g_j$ for any integers $i \geq j \geq 0$, and so the numbers $\hat{g}_j$ for this sequence satisfy
\[
\hat{g}_j = \sum_{i \geq j} 2^{i-j} g_i \leq g_j \sum_{i \geq j} 2^{(i-j)(1 - \frac{k}{n})} = \frac{g_j}{1 - 2^{1 - \frac{k}{n}}}
\]
for any $j \in \mathbb{Z}_{\geq 0}$.
Therefore, we have
\[
2^j \hat{g}_j^{\frac{n}{k}} \leq (1 - 2^{1-\frac{k}{n}})^{-\frac{n}{k}}\, 2^j g_j^{\frac{n}{k}} = (1 - 2^{1-\frac{k}{n}})^{-\frac{n}{k}}\, a^{\frac{n}{k}} (j+1)^{-n}
\]
for any $j \in \mathbb{Z}_{\geq 0}$, and so the $n/k$-dimensional Hausdorff measure of $K_g$ is zero, whereas $\mathcal{S}_{n,k}(g) = a^{1/k} \sum_{j \geq 0} (j+1)^{-1} = \infty$.
\end{proof}

\section{Sums of functions of one variable}\label{sec:suff}

In this section, we prove Theorem~\ref{thm:suff}, and we state and prove a lemma on the case $n = 1$ (Lemma~\ref{ex:line}).
For the proof of Theorem~\ref{thm:suff}, we use the following construction of functions of one variable.

\begin{lemma}\label{lem:onevar}
For any non-empty compact subset $A \subsetneq \R$ of Lebesgue measure zero such that $\sum_U \vert U\vert^{1/(k+\kappa)} < \infty$, where $U$ runs over the bounded connected components of $\R - A$, there are a compact subset $Z \subsetneq \R$ and a $C^{k,\kappa}$ function $\tau \colon \R \to \R$ such that $\tau' \geq 0$, $(\tau')^{-1}(0) = Z$, $\tau(Z) = A$, and the derivatives of $\tau$ of orders from $1$ to $k$ vanish on $Z$.
\end{lemma}

\begin{proof}
Put $\beta := k + \kappa$ and $a_0 := \min A$.
Let $U_i$ ($i \in \mathcal{I}$) be the bounded connected components of $\R - A$, and denote by $u_i$ the length of $U_i$.
Since $\sum_{i \in \mathcal{I}} u_i^{1/\beta} < \infty$, there are numbers $\lambda_i \geq 1$ ($i \in \mathcal{I}$) with $\sum_{i \in \mathcal{I}} \lambda_i u_i^{1/\beta} < \infty$ such that the subset $\{ i \in \mathcal{I} \mid \lambda_i \leq N \}$ is finite for any $N \in \mathbb{Z}_{\geq 1}$.
Put $\ell_i := \lambda_i u_i^{1/\beta}$ for any $i \in \mathcal{I}$.
Then we have $u_i \ell_i^{-\beta} = \lambda_i^{-\beta} \leq 1$ for any $i \in \mathcal{I}$, and the subsets $\{ i \in \mathcal{I} \mid u_i \ell_i^{-\beta} \geq \varepsilon \}$ and $\{ i \in \mathcal{I} \mid \ell_i \geq \varepsilon \}$ are finite for any $\varepsilon > 0$.

Define a map $\theta \colon A \to \R$ by $\theta(t) := \sum_{i \in \mathcal{I},\, U_i \subseteq (-\infty,t)} \ell_i$.
Since $A$ is nowhere dense, for any $t < t'$ in $A$, we have $\theta(t') - \theta(t) = \sum_{i \in \mathcal{I},\, U_i \subseteq (t,t')} \ell_i > 0$, and $\lim_{t' - t \to 0} (\theta(t') - \theta(t)) = 0$.
Therefore, the map $\theta$ is continuous and strictly increasing, and the subset $Z := \theta(A)$ is compact.
Put $y_0 := \min Z = 0$ and $y_1 := \max Z = \sum_{i \in \mathcal{I}} \ell_i$.
For any $i \in \mathcal{I}$, put $Q_i := (\theta(\inf U_i), \theta(\sup U_i))$, which is an open interval of length $\ell_i$.
Then the intervals $Q_i$ are pairwise disjoint open subintervals of $[y_0,y_1]$ with $Q_i \cap Z = \emptyset$ for any $i \in \mathcal{I}$, and $\sum_{i \in \mathcal{I}} \vert Q_i\vert = \sum_{i \in \mathcal{I}} \ell_i = y_1 - y_0$.
Therefore, the Lebesgue measure of $Z$ is $0$, and the intervals $Q_i$ are the connected components of $[y_0,y_1] - Z$.

Fix a $C^\infty$ function $\eta \colon \R \to [0,\infty)$ with $\eta^{-1}(0) = \R - (0,1)$ and $\int_\R \eta(y)\,dy = 1$, and a $C^\infty$ function $\eta_0 \colon \R \to [0,1]$ with $\eta_0^{-1}(0) = (-\infty,0]$ and $\eta_0 = 1$ on $[1,\infty)$.
Define a function $h \colon \R \to [0,\infty)$ as follows: $h(y) := \eta_0(y_0 - y)$ for any $y < y_0$, $h(y) := \eta_0(y - y_1)$ for any $y > y_1$, $h := 0$ on $Z$, and $h(y) := u_i \ell_i^{-1}\, \eta((y - \inf Q_i)/\ell_i)$ for any $i \in \mathcal{I}$ and any $y \in Q_i$.
Then we have $h^{-1}(0) = Z$, and $h$ is $C^\infty$ on the open subset $\R - Z$.
For any integer $j \in \{0, \ldots, k\}$, denote by $h_j \colon \R \to \R$ the function which is the $j$-th derivative of $h$ on $\R - Z$ and which is $0$ on $Z$, and put $C_j := \sup_{y \in \R} \vert\eta^{(j)}(y)\vert$.
For any $i \in \mathcal{I}$, we have $\sup_{y \in Q_i} \vert h_j(y)\vert \leq C_j\, u_i \ell_i^{-1-j} = C_j\, (u_i \ell_i^{-\beta})\, \ell_i^{k - 1 + \kappa - j}$.

\begin{claim}\label{claim:onevar:der}
The function $h$ is $C^{k-1}$, and $h^{(j)} = h_j$ for any $j \in \{0, \ldots, k-1\}$.
Moreover, the functions $h_0, \ldots, h_{k-1}$ are bounded.
\end{claim}

\begin{proof}[Proof of Claim~\ref{claim:onevar:der}]
For any $j \in \{0, \ldots, k-1\}$, by the inequality above, the subset $\{ i \in \mathcal{I} \mid \sup_{y \in Q_i} \vert h_j(y)\vert \geq \varepsilon \}$ is finite for any $\varepsilon > 0$.
Since $h_j(y)$ converges to $0$ as $y$ converges to an end point of $Q_i$ in $Q_i$ for any $i \in \mathcal{I}$, to $y_0$ in $(-\infty,y_0)$, or to $y_1$ in $(y_1,\infty)$, the function $h_j$ is continuous and bounded for any $j \in \{0, \ldots, k-1\}$.

Fix any $j \in \{1, \ldots, k-1\}$ and any $y' < y$ in $\R$.
For any connected component $P$ of $(y',y) \setminus Z$, the integral of $h_j$ over $P$ is $h_{j-1}(\sup P) - h_{j-1}(\inf P)$, and $h_{j-1}$ vanishes at any end point of $P$ other than $y'$ and $y$, because such an end point belongs to $Z$.
Since the Lebesgue measure of $Z$ is zero and $h_{j-1} = 0$ on $Z$, by taking the sum over the connected components $P$, we obtain that $\int_{y'}^{y} h_j(s)\,ds = h_{j-1}(y) - h_{j-1}(y')$.
Since $y'$ and $y$ are chosen arbitrarily and $h_j$ is continuous, the function $h_{j-1}$ is $C^1$ and its derivative is $h_j$.
Since $j \in \{1, \ldots, k-1\}$ is chosen arbitrarily, the function $h = h_0$ is $C^{k-1}$, and $h^{(j)} = h_j$ for any $j \in \{0, \ldots, k-1\}$.
\end{proof}

\begin{claim}\label{claim:onevar:holder}
If $\kappa > 0$, then the function $h_{k-1}$ is $\kappa$-H\"older continuous.
\end{claim}

\begin{proof}[Proof of Claim~\ref{claim:onevar:holder}]
Suppose that $\kappa > 0$.
For any $i \in \mathcal{I}$ and any $y, y'$ in the closure of $Q_i$, since $\vert y - y'\vert \leq \ell_i$ and the derivative of $h_{k-1}$ on $Q_i$ is $h_k$, we have $\vert h_{k-1}(y) - h_{k-1}(y')\vert \leq C_k\, \ell_i^{\kappa - 1} \vert y - y'\vert \leq C_k\, \vert y - y'\vert^{\kappa}$.
Since $h_{k-1}$ is bounded and Lipschitz continuous on $(-\infty,y_0]$ and on $[y_1,\infty)$, there is a number $C > 0$ such that $\vert h_{k-1}(y) - h_{k-1}(y')\vert \leq C\,\vert y - y'\vert^{\kappa}$ for any connected component $P$ of $\R - Z$ and any $y, y'$ in the closure of $P$.
Fix any $y' < y$ in $\R$ which do not belong to the closure of the same connected component of $\R - Z$.
Then there are $q', q \in Z$ with $y' \leq q' \leq q \leq y$ such that either $y' = q'$ or $y'$ and $q'$ belong to the closure of the same connected component of $\R - Z$, and such that the same holds for $q$ and $y$.
Since $h_{k-1}(q') = h_{k-1}(q) = 0$, we have $\vert h_{k-1}(y) - h_{k-1}(y')\vert \leq C\,\vert y - q\vert^{\kappa} + C\,\vert q' - y'\vert^{\kappa} \leq 2C\,\vert y - y'\vert^{\kappa}$.
\end{proof}

Define a function $\tau \colon \R \to \R$ by $\tau(y) := a_0 + \int_{y_0}^y h(s)\,ds$.
By Claims~\ref{claim:onevar:der} and \ref{claim:onevar:holder}, the function $\tau$ is of class $C^{k,\kappa}$, we have $\tau' = h \geq 0$ and $(\tau')^{-1}(0) = Z$, and the derivatives $h_0, \ldots, h_{k-1}$ of $\tau$ of orders from $1$ to $k$ vanish on $Z$.
For any $t \in A$, since the Lebesgue measures of $Z$ and $A$ are zero and $\int_{Q_i} h(s)\,ds = u_i$ for any $i \in \mathcal{I}$, we have
\[
\tau(\theta(t)) = a_0 + \sum_{i \in \mathcal{I},\, U_i \subseteq (a_0,t)} u_i = t.
\]
Therefore, we have $\tau(Z) = A$.
\end{proof}

By Lemma~\ref{lem:onevar}, we obtain the following proposition on sums of subsets of $\R$ (for $n = 1$, $k + \kappa > 1$, and functions on compact intervals, see also \cite[Theorem~2]{Kaufman}).
A sum of two functions of one variable whose sets of critical values are Cantor subsets is used in \cite{Ferrera} to construct a function of two variables of class $C^{1,1/2}$ whose set of critical values is an interval.

\begin{proposition}\label{prop:sum}
Let $A_0, \ldots, A_{n-1} \subsetneq \R$ be non-empty compact subsets of Lebesgue measure zero such that $\sum_U \vert U\vert^{1/(k+\kappa)} < \infty$ for any $p \in \{0, \ldots, n-1\}$, where $U$ runs over the bounded connected components of $\R - A_p$.
Put
\[
A := \Bigl\{ \sum_{p=0}^{n-1} a_p \Bigm\vert a_p \in A_p \text{ for any } p \in \{0, \ldots, n-1\} \Bigr\} \qquad \text{and} \qquad \mu := \min A = \sum_{p=0}^{n-1} \min A_p .
\]
Then there is a $C^{k,\kappa}$ function $f \colon M \to \R$ such that the closure of $\{ x \in M \mid f(x) \neq \mu \}$ is compact and that $f(\mathrm{Crit}(f)) = A$.
\end{proposition}

\begin{proof}
\begin{claim}\label{claim:sum:phi}
For any $p \in \{0, \ldots, n-1\}$, there is a function $\phi_p \colon \R \to \R$ with the following properties:
\begin{enumerate}
\item The function $\phi_p$ is of class $C^{k,\kappa}$.
\item $\phi_p' \geq 0$ on $(-\infty,1/2]$ and $\phi_p' \leq 0$ on $[1/2,\infty)$.
\item $\phi_p \geq \min A_p$, any point $x \in \R$ with $\phi_p(x) = \min A_p$ is a critical point of $\phi_p$, and $\phi_p(\mathrm{Crit}(\phi_p)) = A_p$.
\item For any $a \in A_p$, there is $x \in [0,1/2]$ with $x \in \mathrm{Crit}(\phi_p)$ and $\phi_p(x) = a$.
\end{enumerate}
\end{claim}

\begin{proof}[Proof of Claim~\ref{claim:sum:phi}]
Fix any $p \in \{0, \ldots, n-1\}$.
By Lemma~\ref{lem:onevar}, there are a compact subset $Z_p \subsetneq \R$ and a $C^{k,\kappa}$ function $\tau_p \colon \R \to \R$ such that $\tau_p' \geq 0$, $(\tau_p')^{-1}(0) = Z_p$, $\tau_p(Z_p) = A_p$, and the derivatives of $\tau_p$ of orders from $1$ to $k$ vanish on $Z_p$.
Put $y_0 := \min Z_p$, $y_1 := \max Z_p$, and $\Lambda := y_1 - y_0$.
Since $\tau_p$ is non-decreasing and $\tau_p(Z_p) = A_p$, we have $\tau_p(y_0) = \min A_p$.
We define a function $\phi_p \colon \R \to \R$ as follows.
If $\Lambda = 0$, then let $\phi_p$ be the constant function with value $\min A_p$; in this case, $A_p = \{\min A_p\}$.
If $\Lambda > 0$, then put $\phi_p(x) := \tau_p(y_0 + 2\Lambda x)$ for any $x \in [0,1/2]$, $\phi_p(x) := \tau_p(y_0 + 2\Lambda(1 - x))$ for any $x \in [1/2,1]$, and $\phi_p(x) := \tau_p(y_0)$ for any $x \in \R - [0,1]$.
If $\Lambda = 0$, then the properties are obvious.
Suppose that $\Lambda > 0$.
Since $y_0, y_1 \in Z_p$, the derivatives of $\tau_p$ of orders from $1$ to $k$ vanish at $y_0$ and $y_1$, and so the function $\phi_p$ is $C^k$, and its derivatives of orders from $1$ to $k$ vanish at the points $0$, $1/2$, and $1$.
If $\kappa > 0$, then there is a number $C > 0$ such that $\vert\phi_p^{(k)}(x) - \phi_p^{(k)}(x')\vert \leq C\,\vert x - x'\vert^{\kappa}$ for any $x, x'$ which belong to the same one of the four intervals $(-\infty,0]$, $[0,1/2]$, $[1/2,1]$, and $[1,\infty)$, and so, for any $x' < x$ in $\R$ which do not belong to the same one of these intervals, by taking the minimal $q' \in \{0,1/2,1\}$ with $x' \leq q'$ and the maximal $q \in \{0,1/2,1\}$ with $q \leq x$, we have $\vert\phi_p^{(k)}(x) - \phi_p^{(k)}(x')\vert \leq C\,\vert x - q\vert^{\kappa} + C\,\vert q' - x'\vert^{\kappa} \leq 2C\,\vert x - x'\vert^{\kappa}$, because $\phi_p^{(k)}(q) = \phi_p^{(k)}(q') = 0$.
Therefore, the property (1) holds.
The property (2) follows from $\tau_p' \geq 0$.
Since $\tau_p$ is non-decreasing, we have $\phi_p \geq \tau_p(y_0) = \min A_p$, and any point at which $\phi_p$ takes its minimum is a critical point.
Since $\tau_p' > 0$ on $\R - Z_p$, we have
\[
\mathrm{Crit}(\phi_p) = (\R - (0,1)) \cup \{ x \in [0,1/2] \mid y_0 + 2\Lambda x \in Z_p \} \cup \{ x \in [1/2,1] \mid y_0 + 2\Lambda(1-x) \in Z_p \}
\]
and so $\phi_p(\mathrm{Crit}(\phi_p)) = \tau_p(Z_p) = A_p$.
Therefore, the property (3) holds.
For any $a \in A_p$, there is $z \in Z_p$ with $\tau_p(z) = a$, and the point $x := (z - y_0)/(2\Lambda) \in [0,1/2]$ satisfies (4).
\end{proof}

Let $\phi_0, \ldots, \phi_{n-1}$ be the functions in Claim~\ref{claim:sum:phi}, whose properties are denoted by (1), (2), (3), and (4) below, and let $\Phi \colon \R^n \to \R$ be the function defined by $\Phi(x_1, \ldots, x_n) := \sum_{p=0}^{n-1} \phi_p(x_{p+1})$.
Then $\Phi$ is of class $C^{k,\kappa}$, a point $(x_1, \ldots, x_n) \in \R^n$ is a critical point of $\Phi$ if and only if $x_{p+1}$ is a critical point of $\phi_p$ for any $p \in \{0, \ldots, n-1\}$, and so $\Phi(\mathrm{Crit}(\Phi)) = A$ by (3).
Moreover, by (3), we have $\Phi \geq \mu$, and any point $x \in \R^n$ with $\Phi(x) = \mu$ is a critical point of $\Phi$.
Put $o := (1/2, \ldots, 1/2) \in \R^n$.
By (2), for any $x = (x_1, \ldots, x_n) \in \R^n$, we have
\begin{equation}\label{eq:radial}
\sum_{p=0}^{n-1} \frac{\partial \Phi}{\partial x_{p+1}}(x)\, \Bigl( x_{p+1} - \frac{1}{2} \Bigr) = \sum_{p=0}^{n-1} \phi_p'(x_{p+1}) \Bigl( x_{p+1} - \frac{1}{2} \Bigr) \leq 0.
\end{equation}

Fix a $C^\infty$ function $c_0 \colon \R \to [0,1]$ such that $c_0 = 1$ on $(-\infty,n]$, $c_0 = 0$ on $[2n,\infty)$, and $c_0' < 0$ on $(n,2n)$, and let $c \colon \R^n \to [0,1]$ be the $C^\infty$ function defined by $c(x) := c_0(\vert x - o\vert)$.
Let $F \colon \R^n \to \R$ be the function defined by $F := \mu + c\,(\Phi - \mu)$, which is of class $C^{k,\kappa}$ and which is $\mu$ on $\{ x \in \R^n \mid \vert x - o\vert \geq 2n \}$.

\begin{claim}\label{claim:sum:F}
We have $F(\mathrm{Crit}(F)) = A$.
\end{claim}

\begin{proof}[Proof of Claim~\ref{claim:sum:F}]
Fix any critical point $x \in \R^n$ of $F$, and put $\rho := \vert x - o\vert$.
If $\rho \leq n$, then the first derivative of $c$ vanishes at $x$ and $c(x) = 1$, and so $x$ is a critical point of $\Phi$ and $F(x) = \Phi(x) \in A$.
If $\rho \geq 2n$, then $F(x) = \mu \in A$.
Suppose that $n < \rho < 2n$.
Since $\sum_{p=0}^{n-1} \frac{\partial c}{\partial x_{p+1}}(x)\,(x_{p+1} - 1/2) = c_0'(\rho)\,\rho$, by \eqref{eq:radial}, we have
\[
0 = \sum_{p=0}^{n-1} \frac{\partial F}{\partial x_{p+1}}(x)\, \Bigl( x_{p+1} - \frac{1}{2} \Bigr) \leq (\Phi(x) - \mu)\, c_0'(\rho)\, \rho \leq 0
\]
and so $\Phi(x) = \mu$, because $c_0'(\rho)\,\rho < 0$.
Therefore, we have $F(x) = \mu \in A$.
Conversely, fix any $a \in A$.
Then there are points $a_p \in A_p$ for any $p \in \{0, \ldots, n-1\}$ with $a = \sum_{p=0}^{n-1} a_p$.
By (4), there is a critical point $x = (x_1, \ldots, x_n) \in [0,1/2]^n$ of $\Phi$ with $\Phi(x) = \sum_{p=0}^{n-1} a_p = a$.
Since $\vert x - o\vert \leq \sqrt{n}/2 < n$, we have $F = \Phi$ on a neighborhood of $x$, and so $x$ is a critical point of $F$ with $F(x) = a$.
\end{proof}

Since the complement of the boundary of $M$ is a non-empty open subset of $M$, there is a chart $\varphi \colon W \to \R^n$ of $M$ whose image is an open subset of $\R^n$.
Replacing $F$ with its composition with a map of the form $x \mapsto \lambda x + b$ for some $\lambda > 0$ and $b \in \R^n$, we may assume that the inverse image $D$ of the closed ball of radius $2n$ around $o$ under this map is a compact subset of $\varphi(W)$; then $F = \mu$ on $\R^n - D$ and $F(\mathrm{Crit}(F)) = A$.
Let $f \colon M \to \R$ be the function defined by $f := F \circ \varphi$ on $W$ and $f := \mu$ on $M - W$.
Then $f$ is of class $C^{k,\kappa}$, the closure of $\{ x \in M \mid f(x) \neq \mu \}$ is contained in the compact subset $\varphi^{-1}(D)$, and $f(\mathrm{Crit}(f))$ is the union of $F(\mathrm{Crit}(F) \cap \varphi(W))$ and, if $M \neq W$, the subset $\{\mu\}$.
Since $\varphi(W)$ is an open subset of $\R^n$ containing the compact subset $D$ and $\R^n$ is connected, the open subset $\varphi(W) - D$ is non-empty, and any point of it is a critical point of $F$ with value $\mu$.
Since any critical point of $F$ outside $\varphi(W)$ has the value $\mu$, we obtain that $F(\mathrm{Crit}(F) \cap \varphi(W)) = F(\mathrm{Crit}(F)) = A$, which contains $\mu$.
Therefore, we have $f(\mathrm{Crit}(f)) = A$.
\end{proof}

By Proposition~\ref{prop:sum} for subsets $A_0, \ldots, A_{n-1}$ with $A = K_g$, we obtain Theorem~\ref{thm:suff} as follows.

\begin{proof}[Proof of Theorem~\ref{thm:suff}]
Put $\beta := k + \kappa$ and $d_j := \hat{g}_j - \hat{g}_{j+1} = g_j + \hat{g}_{j+1}$ for any $j \in \mathbb{Z}_{\geq 0}$.
By the definition of the intervals $I_w$, for any $j \in \mathbb{Z}_{\geq 0}$ and any $w = w_0 \cdots w_{j-1} \in \{0,1\}^j$, we have $\min I_w = \sum_{i=0}^{j-1} w_i d_i$.
Since $\lim_{j \to \infty} \hat{g}_j = 0$, the subset $K_g$ is the set of the sums $\sum_{j \geq 0} w_j d_j$ for the sequences $(w_j)_{j \geq 0}$ of elements of $\{0,1\}$.
For any $p \in \{0, \ldots, n-1\}$, let $A_p \subsetneq \R$ be the subset of the sums $\sum_{i \geq 0} c_i d_{ni+p}$ for the sequences $(c_i)_{i \geq 0}$ of elements of $\{0,1\}$.
For any sequence $(w_j)_{j \geq 0}$ of elements of $\{0,1\}$, we have
\[
\sum_{j \geq 0} w_j d_j = \sum_{p=0}^{n-1} \sum_{i \geq 0} w_{ni+p}\, d_{ni+p}
\]
and so
\[
K_g = \Bigl\{ \sum_{p=0}^{n-1} a_p \Bigm\vert a_p \in A_p \text{ for any } p \in \{0, \ldots, n-1\} \Bigr\} .
\]

\begin{claim}\label{claim:suff}
For any $p \in \{0, \ldots, n-1\}$, the subset $A_p$ is a compact subset of Lebesgue measure zero with $\min A_p = 0$ and $\sum_U \vert U\vert^{1/\beta} < \infty$, where $U$ runs over the bounded connected components of $\R - A_p$.
\end{claim}

\begin{proof}[Proof of Claim~\ref{claim:suff}]
Fix any $p \in \{0, \ldots, n-1\}$.
By the definition of $A_p$, we have $\min A_p = 0$.
For any $i \in \mathbb{Z}_{\geq 0}$, put $D_i := \sum_{i' \geq i} d_{ni'+p}$.
Then we have $D_i \leq \sum_{j \geq ni+p} d_j = \hat{g}_{ni+p}$.
For any $c = c_0 \cdots c_{i-1} \in \{0,1\}^i$, let $J_c \subsetneq \R$ be the closed interval of length $D_i$ with $\min J_c = \sum_{i'=0}^{i-1} c_{i'} d_{ni'+p}$.
Then $J_{c0}$ and $J_{c1}$ are the closed subintervals of $J_c$ of length $D_{i+1}$ with $\min J_c \in J_{c0}$ and $\max J_c \in J_{c1}$, and $A_p = \bigcap_{i \in \mathbb{Z}_{\geq 0}} \bigcup_{c \in \{0,1\}^i} J_c$.
Since $d_j > \hat{g}_{j+1} \geq \hat{g}_{j+n}$ for any $j \in \mathbb{Z}_{\geq 0}$, we have $D_i - 2D_{i+1} = d_{ni+p} - D_{i+1} \geq d_{ni+p} - \hat{g}_{ni+p+n} > 0$.
Therefore, the subset $A_p$ is compact, and the bounded connected components of $\R - A_p$ are $2^i$ open intervals of length $D_i - 2D_{i+1} \leq \hat{g}_{ni+p}$ for any $i \in \mathbb{Z}_{\geq 0}$.
Since $\lim_{j \to \infty} 2^j \hat{g}_j = 0$ by Lemma~\ref{lem:Kg}~(2), the Lebesgue measure of $A_p$ is at most $\lim_{i \to \infty} 2^i D_i \leq \lim_{i \to \infty} 2^{ni+p} \hat{g}_{ni+p} = 0$.
Since $2^i \leq 2^{(ni+p)/n}$ for any $i \in \mathbb{Z}_{\geq 0}$, we have
\[
\sum_U \vert U\vert^{\frac{1}{\beta}} \leq \sum_{i \geq 0} 2^i\, \hat{g}_{ni+p}^{\frac{1}{\beta}} \leq \sum_{i \geq 0} 2^{\frac{ni+p}{n}}\, \hat{g}_{ni+p}^{\frac{1}{\beta}} \leq \sum_{j \geq 0} 2^{\frac{j}{n}}\, \hat{g}_j^{\frac{1}{\beta}} = \mathcal{S}_{n,\beta}(\hat{g}) < \infty
\]
where $U$ runs over the bounded connected components of $\R - A_p$.
\end{proof}

By Claim~\ref{claim:suff}, the subsets $A_0, \ldots, A_{n-1}$ satisfy the assumptions of Proposition~\ref{prop:sum}, and we have $A = K_g$ and $\mu = \min K_g = 0$ for the subset $A$ and the number $\mu$ in Proposition~\ref{prop:sum}.
Therefore, the assertion follows from Proposition~\ref{prop:sum}.
\end{proof}

For $n = 1$ and $\beta = 1$, we have the following statements.

\begin{lemma}\label{ex:line}
The following statements hold for $n = 1$:
\begin{enumerate}
\item For any gap-length sequence $g$, the sequence $g$ is $(1,1)$-summable, and there is a compactly supported $C^1$ function $f \colon \R \to \R$ such that $f(\mathrm{Crit}(f)) = K_g$.
\item There is a gap-length sequence which is not strongly $(1,1)$-summable.
\item For any gap-length sequence $g$, the inclusion map $e \colon K_g \to \R$ satisfies $\vert t - t'\vert = \vert e(t) - e(t')\vert$ for any $t, t' \in K_g$.
\end{enumerate}
\end{lemma}

\begin{proof}
For any gap-length sequence $g$, we have $\mathcal{S}_{1,1}(g) = \sum_{j \geq 0} 2^j g_j \leq 1/2$, and, by Proposition~\ref{prop:sum} for $n = 1$, $k = 1$, $\kappa = 0$, and $A_0 = K_g$, there is a compactly supported $C^1$ function $f \colon \R \to \R$ such that $f(\mathrm{Crit}(f)) = K_g$, which implies the statement (1).

Put $\xi_j := (j+1)^{-2}$ for any $j \in \mathbb{Z}_{\geq 0}$.
Since $\sum_{j \geq 0} \xi_j = \sum_{j \geq 0} (j+1)^{-2} < \infty$, there is a number $a > 0$ with $a \sum_{j \geq 0} \xi_j \leq 1/2$.
For $n = 1$, let $g$ be the gap-length sequence defined by $(1,a,\xi)$ (Definition~\ref{def:family}), where $g_j = a\, 2^{-j} (j+1)^{-2}$ for any $j \in \mathbb{Z}_{\geq 0}$.
By Lemma~\ref{lem:family}~(3), we have
\[
\mathcal{S}_{1,1}(\hat{g}) = a \sum_{j \geq 0} \sum_{i \geq j} \xi_i = a \sum_{i \geq 0} \sum_{j = 0}^{i} \xi_i = a \sum_{i \geq 0} (i+1)\, \xi_i = a \sum_{i \geq 0} (i+1)^{-1} = \infty,
\]
which implies the statement (2).

The statement (3) holds because $e(t) = t$ for any $t \in K_g$.
\end{proof}

\section{Maps from compact subsets of \texorpdfstring{$\R$}{R} into Euclidean spaces}\label{sec:nec}

In this section, we prove Theorem~\ref{thm:mapchar}.

\subsection{Binary splittings and the construction of maps}\label{nec:sec:maps}

For a non-empty bounded subset $A \subseteq \R$, we construct bounded inversely $\beta$-H\"older maps $e \colon A \to \R^n$ for any $\beta > 0$ by cutting boxes in $\R^n$ along the following families of subsets of $A$, which play the role of the subsets $K_g \cap I_w$ for the subsets $K_g$.

\begin{definition}[Binary splittings]\label{def:split}
Let $A \subseteq \R$ be a non-empty bounded subset.
A \emph{binary splitting} of $A$ is a family $(A_w)_{w \in \{0,1\}^*}$ of subsets $A_w \subseteq A$ such that $A_w = A$ for the empty word $w$ and that $A_w = A_{w0} \sqcup A_{w1}$ for any $w \in \{0,1\}^*$, where the subsets $A_w$ are allowed to be empty.
For a binary splitting $(A_w)_{w \in \{0,1\}^*}$ of $A$, any $t \in A$, and any $j \in \mathbb{Z}_{\geq 0}$, denote by $w_j(t) \in \{0,1\}^j$ the word of length $j$ with $t \in A_{w_j(t)}$.
A word $w$ is \emph{branching} if $A_{w0} \neq \emptyset$ and $A_{w1} \neq \emptyset$.
The subset $\mathcal{A} := \{ w \in \{0,1\}^* \mid A_w \neq \emptyset \}$ is called the \emph{tree} of the binary splitting, and the subset $\mathcal{V} \subseteq \mathcal{A}$ of the branching words is called the \emph{branching subset} of the binary splitting.
\end{definition}

The sizes of the boxes are controlled by functions which satisfy the following recursive inequality, which we introduce in order to state the conditions on the binary splittings in the same form for different lower bounds of the distances.

\begin{definition}[Supersolutions]\label{def:supersol}
Let $(A_w)_{w \in \{0,1\}^*}$ be a binary splitting of a non-empty bounded subset $A \subseteq \R$, and let $\delta^*_w \geq 0$ be a number for any $w \in \{0,1\}^*$ such that $\delta^*_w = 0$ for any word $w$ which is not branching.
A function $\tau \colon \{0,1\}^* \to [0,\infty)$ is a \emph{supersolution} for the numbers $\delta^*_w$ if
\[
\tau(w) \geq \delta^*_w + \bigl( \tau(w0)^n + \tau(w1)^n \bigr)^{\frac{1}{n}}
\]
for any $w \in \{0,1\}^*$.
For any function $\tau \colon \{0,1\}^* \to [0,\infty)$, denote by $\tau_\emptyset$ the value of $\tau$ at the empty word.
\end{definition}

The numbers $\delta^*_w$ in Definition~\ref{def:supersol} are compared with the following powers of the diameters of the subsets $A_w$.

\begin{definition}[The numbers $\delta_B$ and $\delta_w$]\label{def:delta}
Let $\beta > 0$.
For any non-empty bounded subset $B \subseteq \R$, put $\delta_B := \mathrm{diam}(B)^{1/\beta}$.
For any binary splitting $(A_w)_{w \in \{0,1\}^*}$ of a non-empty bounded subset of $\R$ with the branching subset $\mathcal{V}$, put $\delta_w := \delta_{A_w}$ for any $w \in \mathcal{V}$ and $\delta_w := 0$ for any $w \in \{0,1\}^* - \mathcal{V}$.
\end{definition}

The number $\beta$ is omitted in the notation $\delta_B$ and $\delta_w$, because $\beta$ is fixed in each of the statements in which these numbers are used.

Supersolutions generalize the sums $\mathcal{S}_{n,\beta}(\hat{g})$ in the following sense: For any strongly $(n,\beta)$-summable gap-length sequence $g$, the sum $\mathcal{S}_{n,\beta}(\hat{g})$ is the value $\tau_\emptyset$ of a supersolution $\tau$ for a binary splitting of $K_g$ (Lemma~\ref{lem:supersolKg}).

We use the following boxes, which we introduce in order to use the boxes themselves, and not only the maps, in the proof of Theorem~\ref{thm:equal}.

\begin{definition}[Systems of boxes with gaps]\label{def:boxes}
Let $\Lambda \geq 0$, let $(A_w)_{w \in \{0,1\}^*}$ be a binary splitting of a non-empty bounded subset $A \subseteq \R$ with the tree $\mathcal{A}$ and the branching subset $\mathcal{V}$, and let $\delta^*_w > 0$ be a number for any $w \in \mathcal{V}$.
A pair $( (Q_w)_{w \in \mathcal{A}}, (p_w, a_w, b_w)_{w \in \mathcal{V}} )$ of families is a \emph{system of boxes in $[0,\Lambda]^n$ with the gaps $\delta^*_w$} if the following conditions hold:
\begin{enumerate}
\item For any $w \in \mathcal{A}$, the subset $Q_w \subseteq [0,\Lambda]^n$ is a box, which is a product of $n$ non-empty compact intervals.
\item For any $w \in \mathcal{V}$, we have $p_w \in \{1, \ldots, n\}$, and $a_w < b_w$ are numbers with $b_w - a_w = \delta^*_w$.
\item $Q_{w'} \subseteq Q_w$ for any $w \in \mathcal{A}$ and any $w' \in \{w0, w1\} \cap \mathcal{A}$.
\item For any $w \in \mathcal{V}$, the numbers $a_w$ and $b_w$ belong to the $p_w$-th factor of $Q_w$, the $p_w$-th coordinate of any point of $Q_{w0}$ is at most $a_w$, and the $p_w$-th coordinate of any point of $Q_{w1}$ is at least $b_w$.
\end{enumerate}
\end{definition}

The construction in the proof of the following lemma is a variant of the packings of cubes in \cite[Lemma~2.3, Theorem~2.5, Remark~2.10]{BS}, in which the volumes of the boxes are bounded from below by the values of a supersolution.

\begin{lemma}\label{lem:supergen}
For any binary splitting $(A_w)_{w \in \{0,1\}^*}$ of a non-empty bounded subset $A \subseteq \R$, and any supersolution $\tau$ for numbers $\delta^*_w$ with $\delta^*_w > 0$ for any branching word $w$, there is a system of boxes in $[0,\tau_\emptyset]^n$ with the gaps $\delta^*_w$.
\end{lemma}

\begin{proof}
Let $\mathcal{A}$ and $\mathcal{V}$ be the tree and the branching subset of the binary splitting.
We define boxes $Q_w$ for any $w \in \mathcal{A}$ by induction on the length of $w$ such that
\begin{equation}\label{eq:boxvol}
\Leb(Q_w) \geq \tau(w)^n .
\end{equation}
Put $Q_w := [0,\tau_\emptyset]^n$ for the empty word $w$.
Let $w \in \mathcal{A}$ be a word such that the box $Q_w = \prod_{p=1}^{n} [a_p,b_p]$ is defined and satisfies the inequality~\eqref{eq:boxvol}.

Suppose that $w$ is not branching.
Then put $Q_{w'} := Q_w$ for the word $w' \in \{w0, w1\} \cap \mathcal{A}$.
Since $\delta^*_w = 0$, we have $\tau(w') \leq \tau(w)$, and so the inequality~\eqref{eq:boxvol} holds for $w'$.

Suppose that $w$ is branching.
Let $s$ be the maximum of the lengths $b_p - a_p$ for $p \in \{1, \ldots, n\}$, let $p_w$ be the least index $p$ with $b_p - a_p = s$, and put $\sigma := ( \tau(w0)^n + \tau(w1)^n )^{1/n}$.
Since $s^n \geq \Leb(Q_w)$, by the inequality~\eqref{eq:boxvol} and the inequality in Definition~\ref{def:supersol}, we have
\begin{equation}\label{eq:boxside}
s \geq \tau(w) \geq \delta^*_w + \sigma .
\end{equation}
Put $q := \tau(w0)^n/\sigma^n$ if $\sigma > 0$, and $q := 1/2$ if $\sigma = 0$.
Put $a_w := a_{p_w} + q\,(s - \delta^*_w)$ and $b_w := a_w + \delta^*_w$, and let $Q_{w0}$ $($resp. $Q_{w1})$ be the box obtained from $Q_w$ by replacing the factor $[a_{p_w},b_{p_w}]$ by $[a_{p_w},a_w]$ $($resp. $[b_w,b_{p_w}])$.
Since $q \in [0,1]$ and $s \geq \delta^*_w > 0$ by the inequality~\eqref{eq:boxside}, we have $a_{p_w} \leq a_w < b_w \leq b_{p_w}$.
If $\sigma = 0$, then $\tau(w0) = \tau(w1) = 0$, and so the inequality~\eqref{eq:boxvol} holds for $w0$ and $w1$.
Suppose that $\sigma > 0$.
Then $\tau(w) > 0$, and, by the inequalities~\eqref{eq:boxvol} and \eqref{eq:boxside}, we have
\begin{align*}
\Leb(Q_{w0}) &= q\, \Bigl( 1 - \frac{\delta^*_w}{s} \Bigr)\, \Leb(Q_w) \geq \frac{\tau(w0)^n}{\sigma^n}\, \Bigl( 1 - \frac{\delta^*_w}{\tau(w)} \Bigr)\, \tau(w)^n \\
&= \tau(w0)^n\, \frac{(\tau(w) - \delta^*_w)\, \tau(w)^{n-1}}{\sigma^n} \geq \tau(w0)^n
\end{align*}
because $\tau(w) - \delta^*_w \geq \sigma$ and $\tau(w) \geq \sigma$.
Since $1 - q = \tau(w1)^n/\sigma^n$ and $\Leb(Q_{w1}) = (1 - q)(1 - \delta^*_w/s)\, \Leb(Q_w)$, by the same computation, the inequality~\eqref{eq:boxvol} holds for $w1$.

By the construction, the pair $( (Q_w)_{w \in \mathcal{A}}, (p_w, a_w, b_w)_{w \in \mathcal{V}} )$ satisfies the conditions in Definition~\ref{def:boxes}.
\end{proof}

The boxes give the following maps.

\begin{lemma}\label{lem:super}
Let $\beta > 0$, let $A \subseteq \R$ be a non-empty bounded subset, and let $(A_w)_{w \in \{0,1\}^*}$ be a binary splitting of $A$ such that, for any $t \neq t' \in A$, there is an integer $j \geq 0$ with $w_j(t) \neq w_j(t')$.
For any supersolution $\tau$ for numbers $\delta^*_w$ with $\delta^*_w \geq \delta_w$ for any $w \in \{0,1\}^*$ (Definition~\ref{def:delta}), there is an inversely $\beta$-H\"older map $e \colon A \to [0,\tau_\emptyset]^n$ with constant $1$.
\end{lemma}

\begin{proof}
For any branching word $w$, the subset $A_w$ has at least two points, and so $\delta^*_w \geq \delta_w > 0$.
By Lemma~\ref{lem:supergen}, there is a system $( (Q_w)_{w \in \mathcal{A}}, (p_w, a_w, b_w)_{w \in \mathcal{V}} )$ of boxes in $[0,\tau_\emptyset]^n$ with the gaps $\delta^*_w$, where $\mathcal{A}$ and $\mathcal{V}$ are the tree and the branching subset of the binary splitting.
For any $t \in A$, the boxes $Q_{w_j(t)}$ for any $j \in \mathbb{Z}_{\geq 0}$ are non-empty compact subsets with $Q_{w_{j+1}(t)} \subseteq Q_{w_j(t)}$, and so we can fix a point $e(t) \in \bigcap_{j \in \mathbb{Z}_{\geq 0}} Q_{w_j(t)}$.
Fix any $t \neq t' \in A$.
By the assumption on the binary splitting, there is an integer $j \geq 0$ with $w_j(t) = w_j(t')$ and $w_{j+1}(t) \neq w_{j+1}(t')$.
Then the word $w := w_j(t)$ is branching, and one of the points $e(t)$ and $e(t')$ belongs to $Q_{w0}$ and the other belongs to $Q_{w1}$, and so $\vert e(t) - e(t')\vert \geq b_w - a_w = \delta^*_w \geq \delta_w$.
Since $t, t' \in A_w$, we have $\vert t - t'\vert \leq \delta_w^{\beta} \leq \vert e(t) - e(t')\vert^{\beta}$.
\end{proof}

To state a sufficient condition for the existence of bounded inversely $\beta$-H\"older maps, we introduce the following numbers.

\begin{definition}[Covering numbers]\label{def:covering}
For a non-empty bounded subset $A \subseteq \R$ and $\varepsilon > 0$, the \emph{covering number} $N(A,\varepsilon) \in \mathbb{Z}_{\geq 1}$ is the minimal number of closed intervals of length $\varepsilon$ whose union contains $A$.
\end{definition}

By Lemma~\ref{lem:super}, we obtain the following sufficient condition (for compact metric spaces and maps from subsets of $\R$, see \cite[Theorem~3.4~(1)]{BK}).

\begin{corollary}\label{cor:integral}
Let $\beta > 0$, let $A \subseteq \R$ be a bounded subset with at least two points, and put $d := \mathrm{diam}\, A$.
If the integral
\[
\mathcal{N} := \int_0^{d} N(A,\varepsilon)^{\frac{1}{n}}\, \varepsilon^{\frac{1}{\beta} - 1}\, d\varepsilon
\]
is finite, then there is an inversely $\beta$-H\"older map $e \colon A \to \R^n$ with constant $1$ whose image is contained in a cube whose sides have length $2^{1/n}\, \mathcal{N}/(\beta (1 - 2^{-1/\beta}))$.
\end{corollary}

\begin{proof}
Suppose that $\mathcal{N} < \infty$, and put $a := \inf A$.
Define intervals $J_w$ of length $2^{-j} d$ for the words $w$ of length $j$ by induction on $j$ as follows: put $J_w := [a, a+d]$ for the empty word $w$, and, for a word $w$ and the middle point $c_w$ of $J_w$, put $J_{w0} := J_w \cap (-\infty, c_w)$ and $J_{w1} := J_w \cap [c_w, \infty)$.
Then the subsets $A_w := A \cap J_w$ form a binary splitting of $A$, the diameter of $A_w$ is at most $2^{-j} d$ for any word $w$ of length $j$, and any $t \neq t' \in A$ satisfy $w_j(t) \neq w_j(t')$ for any $j \in \mathbb{Z}_{\geq 0}$ with $2^{-j} d < \vert t - t'\vert$.
For any word $w$ of length $j$ and any integer $i \geq j$, denote by $M_i(w)$ the number of the words $v$ of length $i$ with $A_v \neq \emptyset$ of which $w$ is a prefix, and put $M_i := M_i(w)$ for the empty word $w$.
For any $i \in \mathbb{Z}_{\geq 0}$, since any closed interval of length $2^{-i} d$ intersects at most two of the intervals $J_v$ for the words $v$ of length $i$, we have $M_i \leq 2 N(A, 2^{-i} d)$.
Fix any $i \in \mathbb{Z}_{\geq 0}$, and put $r := 2^{-i} d$.
Since $N(A,\varepsilon) \geq N(A,r)$ for any $\varepsilon \in (0, r]$ and $N(A,r) \geq M_i/2$, we have
\[
\begin{split}
\int_{\frac{r}{2}}^{r} N(A,\varepsilon)^{\frac{1}{n}}\, \varepsilon^{\frac{1}{\beta} - 1}\, d\varepsilon &\geq N(A,r)^{\frac{1}{n}} \int_{\frac{r}{2}}^{r} \varepsilon^{\frac{1}{\beta} - 1}\, d\varepsilon = N(A,r)^{\frac{1}{n}}\, \beta \Bigl( r^{\frac{1}{\beta}} - \Bigl( \frac{r}{2} \Bigr)^{\frac{1}{\beta}} \Bigr)
\\
&= N(A,r)^{\frac{1}{n}}\, \beta\, (1 - 2^{-\frac{1}{\beta}})\, r^{\frac{1}{\beta}} \geq 2^{-\frac{1}{n}} M_i^{\frac{1}{n}}\, \beta\, (1 - 2^{-\frac{1}{\beta}})\, r^{\frac{1}{\beta}} .
\end{split}
\]
Since the integer $i \geq 0$ is chosen arbitrarily and the intervals $(2^{-i-1} d, 2^{-i} d]$ for any $i \in \mathbb{Z}_{\geq 0}$ are pairwise disjoint subsets of $(0,d]$, by taking the sum over $i$, we obtain that
\[
\sum_{i \geq 0} M_i^{\frac{1}{n}}\, (2^{-i} d)^{\frac{1}{\beta}} \leq \frac{2^{\frac{1}{n}}\, \mathcal{N}}{\beta\, (1 - 2^{-\frac{1}{\beta}})} < \infty .
\]
Since $M_i(w) \leq M_i$, we can define a function $\tau \colon \{0,1\}^* \to [0,\infty)$ by
\[
\tau(w) := d^{\frac{1}{\beta}} \sum_{i \geq j} M_i(w)^{\frac{1}{n}}\, 2^{-\frac{i}{\beta}}
\]
for any word $w$ of length $j$, and we have $\tau_\emptyset \leq 2^{1/n}\, \mathcal{N}/(\beta (1 - 2^{-1/\beta}))$.
For any word $w$ of length $j$ and any integer $i > j$, we have $M_i(w) = M_i(w0) + M_i(w1)$, and so, by the Minkowski inequality for the norm $(x,y) \mapsto (\vert x\vert^n + \vert y\vert^n)^{1/n}$ on $\R^2$, we have
\[
\bigl( \tau(w0)^n + \tau(w1)^n \bigr)^{\frac{1}{n}} \leq d^{\frac{1}{\beta}} \sum_{i > j} \bigl( M_i(w0) + M_i(w1) \bigr)^{\frac{1}{n}}\, 2^{-\frac{i}{\beta}} = \tau(w) - M_j(w)^{\frac{1}{n}}\, d^{\frac{1}{\beta}}\, 2^{-\frac{j}{\beta}} .
\]
For any branching word $w$ of length $j$, we have $M_j(w) = 1$, and $\delta_w = \mathrm{diam}(A_w)^{1/\beta} \leq d^{1/\beta}\, 2^{-j/\beta}$.
Therefore, the function $\tau$ is a supersolution for the numbers $\delta_w$.
By Lemma~\ref{lem:super}, we obtain the assertion.
\end{proof}

The numbers $T_{n,\beta}(B)$ in Definition~\ref{def:T} have the following properties.

\begin{lemma}\label{lem:Tprop}
For any $\beta > 0$ and any non-empty finite subset $B \subsetneq \R$, the following statements hold:
\begin{enumerate}
\item $T_{n,\beta}(B) \geq \delta_B$, and $T_{n,\beta}(B') \leq T_{n,\beta}(B)$ for any subset $B' \subseteq B$.
\item For any $m \in \mathbb{Z}_{\geq 1}$ and any pairwise disjoint intervals $I_1, \ldots, I_m \subseteq \R$ with $B \subseteq \bigsqcup_{i=1}^{m} I_i$, we have
\[
T_{n,\beta}(B) \leq (m-1)\, \delta_B + \Bigl( \sum_{i=1}^{m} T_{n,\beta}(B \cap I_i)^n \Bigr)^{\frac{1}{n}} .
\]
\item For any disjoint intervals $I_0, I_1 \subseteq \R$ with $B \subseteq I_0 \sqcup I_1$, we have
\[
T_{n,\beta}(B)^n \leq T_{n,\beta}(B \cap I_0)^n + T_{n,\beta}(B \cap I_1)^n + n\, \delta_B\, T_{n,\beta}(B)^{n-1} .
\]
\end{enumerate}
\end{lemma}

\begin{proof}
Write $T := T_{n,\beta}$.
We show the statement (1) by induction on the number of the points of $B$.
If $B$ has one point, then the assertion holds.
Suppose that $B$ has at least two points.
By the definition, we have $T(B) \geq \delta_B$.
Fix any subset $B' \subseteq B$ with at least two points, and let $B^-$ and $B^+$ be subsets which attain the minimum in the definition of $T(B)$.
If $B' \subseteq B^-$ or $B' \subseteq B^+$, then, by the inductive hypothesis, we have $T(B') \leq \max \{ T(B^-), T(B^+) \} \leq T(B)$.
Suppose that $B' \cap B^- \neq \emptyset$ and $B' \cap B^+ \neq \emptyset$.
By the definition of $T(B')$ and the inductive hypothesis, we have
\[
T(B') \leq \delta_{B'} + \bigl( T(B' \cap B^-)^n + T(B' \cap B^+)^n \bigr)^{\frac{1}{n}} \leq \delta_B + \bigl( T(B^-)^n + T(B^+)^n \bigr)^{\frac{1}{n}} = T(B) .
\]
Therefore, the statement (1) holds.

For any disjoint intervals $I_0, I_1 \subseteq \R$ with $B \subseteq I_0 \sqcup I_1$, we have
\begin{equation}\label{eq:Tcut}
T(B) \leq \delta_B + \bigl( T(B \cap I_0)^n + T(B \cap I_1)^n \bigr)^{\frac{1}{n}}
\end{equation}
by the definition of $T(B)$ if $B \cap I_0 \neq \emptyset$ and $B \cap I_1 \neq \emptyset$, and because the right-hand side is at least $T(B)$ if one of these subsets is empty.
We show the statement (2) by induction on $m$.
If $m = 1$, then the assertion holds.
Suppose that $m \geq 2$ and that the assertion holds for $m - 1$ and any non-empty finite subset of $\R$.
We may assume that any point of $I_i$ is less than any point of $I_{i+1}$ for any $i \in \{1, \ldots, m-1\}$.
Put $B' := B \setminus I_1$ and $y := (\sum_{i=2}^{m} T(B \cap I_i)^n)^{1/n}$.
Since $\delta_{B'} \leq \delta_B$ if $B' \neq \emptyset$ and $T(\emptyset) = 0$, by the inductive hypothesis, we have $T(B') \leq (m-2)\, \delta_B + y$.
By the inequality \eqref{eq:Tcut} for the interval $I_1$ and an interval which is disjoint from $I_1$ and contains $\bigcup_{i=2}^{m} I_i$, and by the triangle inequality for the norm $(a,b) \mapsto (\vert a\vert^n + \vert b\vert^n)^{1/n}$ on $\R^2$, we obtain that
\[
T(B) \leq \delta_B + \bigl( T(B \cap I_1)^n + ((m-2)\, \delta_B + y)^n \bigr)^{\frac{1}{n}} \leq (m-1)\, \delta_B + \bigl( T(B \cap I_1)^n + y^n \bigr)^{\frac{1}{n}} .
\]
Therefore, the statement (2) holds.

Let $I_0$ and $I_1$ be as in the statement (3), and put $x := (T(B \cap I_0)^n + T(B \cap I_1)^n)^{1/n}$.
If $x > T(B)$, then the assertion holds.
Suppose that $x \leq T(B)$.
Since the derivative of the function $u \mapsto u^n$ on $[x, T(B)]$ is at most $n\, T(B)^{n-1}$, by the inequality \eqref{eq:Tcut}, we obtain that
\[
T(B)^n - x^n \leq n\, T(B)^{n-1}\, (T(B) - x) \leq n\, \delta_B\, T(B)^{n-1}
\]
which implies the statement (3).
\end{proof}

\subsection{The minimal perimeter}\label{nec:sec:perimeter}

In this subsection, let $n \geq 2$ be an integer.
Put $\gamma_n := n\, \omega_n^{1/n}$.

For a bounded subset $S \subseteq \R^n$, denote by $\mathcal{T}(S)$ the family of the bounded measurable subsets $T \subseteq \R^n$ with $S \subseteq T$, and put
\[
P(S) := \inf \left\{ \frac{\Leb(B_\rho(T) - T)}{\rho} \ \middle\vert\ T \in \mathcal{T}(S), \ \rho > 0 \right\} \in [0,\infty).
\]

\begin{lemma}\label{nec:fact:perimeter}
The following statements hold for any $n \in \mathbb{Z}_{\geq 2}$:
\begin{enumerate}
\item For any bounded measurable subset $S$ of $\R^n$, we have $P(S) \geq \gamma_n\, \Leb(S)^{(n-1)/n}$.
\item For any bounded measurable subset $S$ of $\R^n$ and any $r > 0$, we have $\Leb(B_r(S) - S) \geq r P(S)$.
\item Let $\Theta > 0$ and $\alpha > 0$, let $F_\theta \subseteq \R^n$ be a bounded measurable subset for any $\theta \in [0,\Theta]$ such that $B_{\alpha(\theta' - \theta)}(F_\theta) \subseteq F_{\theta'}$ for any $0 \leq \theta < \theta' \leq \Theta$, let $S_1, \ldots, S_m$ be bounded measurable subsets of $\R^n$ with $m \geq 0$, and let $\lambda_1, \ldots, \lambda_m \geq 0$ be numbers such that $\theta' - \theta \leq \lambda_i$ for any $i \in \{1, \ldots, m\}$ and any $0 \leq \theta \leq \theta' \leq \Theta$ with $S_i \cap F_\theta \neq \emptyset$ and $S_i \not\subseteq F_{\theta'}$.
Then
\[
\Leb\Bigl( F_\Theta \setminus \Bigl( F_0 \cup \bigcup_{i=1}^m S_i \Bigr) \Bigr) \geq \alpha\, \Theta\, P(F_0) - \alpha \sum_{i=1}^m \lambda_i P(S_i).
\]
\end{enumerate}
\end{lemma}

The number $P(S)$ is a variant of the minimal perimeter in \cite[Section~4.2]{AC}, and the statements (1), (2), and (3) correspond to \cite[(18), (20), and (21)]{AC}.
Since \cite{AC} is an unpublished preprint, we include a proof of Lemma~\ref{nec:fact:perimeter} in Appendix~\ref{nec:app:perimeter}.

\subsection{The subsets \texorpdfstring{$C_B(I)$}{C\_B(I)}}\label{nec:sec:C}

Throughout this subsection, let $n \geq 2$ be an integer, $\beta \geq 1$, $A \subseteq \R$ a non-empty subset, and $e \colon A \to \R^n$ a bounded inversely $\beta$-H\"older map with constant $1$.
Put $c := 3^{1/\beta - 1}/2 \in (0,1/2]$.
For a bounded open interval $I \subsetneq \R$ and $s \geq 0$, denote by $I^s$ the open interval which is the $s$-neighborhood of $I$ in $\R$, where $I^0 := I$, and, for any subset $B \subseteq A$, put
\[
C_B(I) := \bigcup_{t \in B \cap I} B_{c\, \mathrm{dist}(t, \R - I)^{1/\beta}}(e(t)) \subseteq \R^n
\]
which is a bounded open subset.
The radii of the balls tend to zero at the end points of $I$, and so the subsets $C_B(I)$ and $C_B(I')$ are disjoint for any disjoint intervals $I$ and $I'$, even if $I$ and $I'$ have a common end point.

\begin{lemma}\label{nec:lem:C}
The following statements hold for any subset $B \subseteq A$ and any bounded open intervals $I, I' \subsetneq \R$:
\begin{enumerate}
\item If $I \subseteq I'$, then $C_B(I) \subseteq C_B(I')$.
\item If $I \cap I' = \emptyset$, then $B_{cD^{1/\beta}}(C_B(I)) \cap B_{cD^{1/\beta}}(C_B(I')) = \emptyset$, where $D \geq 0$ is the distance between $I$ and $I'$.
In particular, we have $C_B(I) \cap C_B(I') = \emptyset$.
\item Let $s, r, \delta_0 > 0$ be numbers such that $\mathrm{dist}(t, \R - I) \leq \delta_0$ for any $t \in B \cap I$ and $(\delta_0 + s)^{1/\beta} - \delta_0^{1/\beta} \geq r$.
Then we have $B_{cr}(C_B(I)) \subseteq C_B(I^s)$.
\end{enumerate}
\end{lemma}

\begin{proof}
Suppose that $I \subseteq I'$.
Then we have $\mathrm{dist}(t, \R - I) \leq \mathrm{dist}(t, \R - I')$ for any $t \in I$, which implies the statement (1).

Suppose that $I \cap I' = \emptyset$, and denote by $D \geq 0$ the distance between $I$ and $I'$.
Fix any $t \in B \cap I$ and any $t' \in B \cap I'$, and put $\delta := \mathrm{dist}(t, \R - I)$ and $\delta' := \mathrm{dist}(t', \R - I')$.
Then we have $\vert t - t'\vert \geq \delta + \delta' + D$.
Since the function $x \mapsto x^{1/\beta}$ on $[0,\infty)$ is concave, we have $(\delta + \delta' + D)^{1/\beta} \geq 3^{1/\beta - 1} (\delta^{1/\beta} + \delta'^{1/\beta} + D^{1/\beta})$, and so
\[
\vert e(t) - e(t')\vert \geq \vert t - t'\vert^{\frac{1}{\beta}} \geq 2c\,(\delta^{\frac{1}{\beta}} + \delta'^{\frac{1}{\beta}} + D^{\frac{1}{\beta}}) \geq c\,\delta^{\frac{1}{\beta}} + c\,\delta'^{\frac{1}{\beta}} + 2c D^{\frac{1}{\beta}}.
\]
Therefore, the $cD^{1/\beta}$-neighborhoods of the balls $B_{c\delta^{1/\beta}}(e(t))$ and $B_{c\delta'^{1/\beta}}(e(t'))$ are disjoint, which implies the statement (2).

Let $s, r, \delta_0 > 0$ be numbers as in the statement (3).
Fix any $t \in B \cap I$, and put $\delta := \mathrm{dist}(t, \R - I) \leq \delta_0$.
Then we have $\mathrm{dist}(t, \R - I^s) = \delta + s$.
Since the function $x \mapsto (x + s)^{1/\beta} - x^{1/\beta}$ on $[0,\infty)$ is non-increasing, we have $(\delta + s)^{1/\beta} \geq \delta^{1/\beta} + r$, and so the $cr$-neighborhood of $B_{c\delta^{1/\beta}}(e(t))$ is contained in $B_{c(\delta + s)^{1/\beta}}(e(t)) \subseteq C_B(I^s)$.
Therefore, the statement (3) holds.
\end{proof}

\subsection{An upper bound of the numbers \texorpdfstring{$T_{n,\beta}$}{T}}\label{nec:sec:quant}

The necessity in Theorem~\ref{thm:mapchar} is obtained from the following estimate.
The proof is an adaptation of the proof of \cite[Theorem~2]{AC} in \cite[Section~4]{AC}.
The differences are that we take the average over translations of the families of intervals, and that we use the numbers $T_{n,\beta}$ in place of the assumption of bounded growth in \cite[Theorem~7]{AC}.

\begin{proposition}\label{prop:Tnec}
For any $n \in \mathbb{Z}_{\geq 2}$ and any $\beta > 1$, there is a number $\lambda_0 > 0$ depending only on $n$ and $\beta$ such that, for any non-empty finite subset $A \subsetneq \R$, any inversely $\beta$-H\"older map $e \colon A \to \R^n$ with constant $1$, any subset $B \subseteq A$, any $d > 0$, and any bounded open interval $J \subsetneq \R$ of length $d$, we have
\[
\Leb(C_B(J^{d/2}))^{\frac{1}{n}} \geq \lambda_0\, T_{n,\beta}(B \cap J) .
\]
\end{proposition}

\begin{proof}
We outline the proof, which is by induction on the length of $J$.
If an interval $I$ is enlarged, then the volume of $C_B(I)$ grows at a speed bounded below by the minimal perimeter of $C_B(I)$, except for the part which grows into the subsets for shorter intervals (Claim~\ref{claim:Tnec:growth}).
By this estimate and the assumption $\beta > 1$, a weighted sum of the minimal perimeters for the intervals of the lengths $2^{-N}$ is bounded by a constant multiple of the volume of $C_B(J^{d/2})$ (Claims~\ref{claim:Tnec:scales} and \ref{claim:Tnec:sum}).
By Lemma~\ref{lem:Tprop}~(3) and the inductive hypothesis, the number $T_{n,\beta}(B \cap J)$ is bounded in terms of this sum (Claim~\ref{claim:Tnec:T}), which implies the assertion.

Fix any $n \in \mathbb{Z}_{\geq 2}$ and any $\beta > 1$, and write $T := T_{n,\beta}$.
Put $c := 3^{1/\beta - 1}/2$.
In this proof, a number is called a \emph{constant} if it is positive and depends only on $n$ and $\beta$.
Let $A$ and $e$ be as in the statement.
By the definition of $P$, we have $P(S) \leq P(S')$ for any bounded subsets $S \subseteq S'$ of $\R^n$.

If $A$ has one point, then the assertion holds for any $\lambda_0$.
Thus, we may assume that $A$ has at least two points.
Let $s_0 > 0$ be the minimal distance between two distinct points of $A$.
We show the assertion for a constant $\lambda_0$ chosen at the end of the proof and any interval $J$ of length at most $8^k s_0$ by induction on $k \in \mathbb{Z}_{\geq 0}$.
If $k = 0$, then $B \cap J$ has at most one point, and so $T(B \cap J) = 0$.
Suppose that $k \geq 1$ and that the assertion holds for $k - 1$, any subset of $A$, and the constant $\lambda_0$, and let $B$ and $J$ be as in the statement, where the length $d$ of $J$ is at most $8^k s_0$.
Since $C_{B \cap J}(J^{d/2}) \subseteq C_B(J^{d/2})$, we may assume that $B \subseteq J$ and $B \neq \emptyset$.
Replacing any $t \in A$ by $t/d$ and $e$ by $d^{-1/\beta} e$, we may assume that $d = 1$, because the map after this replacement is also inversely $\beta$-H\"older with constant $1$ and both sides of the inequality in the statement are multiplied by $d^{-1/\beta}$; after this replacement, the inductive hypothesis is the assertion for the intervals of length at most $1/8$.
Write $C(I) := C_B(I)$ for any bounded open interval $I$, and put $V := \Leb(C(J^{1/2}))$.
Put $d_N := 2^{-N}$ and $a_N := d_N^{1/\beta}$ for any $N \in \mathbb{Z}_{\geq 0}$.

We define families of intervals as follows.
Fix an integer $M \geq 4$, which is chosen at the end of the proof and on which the constants below do not depend, and fix $x_0 \in \R$ such that $B \cap (x_0 + 2^{-M} \mathbb{Z}) = \emptyset$.
Put $\mathcal{L} := \{0, 1, \ldots, 2^M - 1\}$.
For any $l \in \mathcal{L}$ and any $N \in \{0, \ldots, M\}$, denote by $\mathcal{G}^l_N$ the family of the open intervals $(x_0 + l\, 2^{-M} + u\, d_N,\ x_0 + l\, 2^{-M} + (u+1)\, d_N)$ for the integers $u$.
Any point of $B$ belongs to exactly one element of $\mathcal{G}^l_N$, and any element of $\mathcal{G}^l_Q$ is contained in exactly one element of $\mathcal{G}^l_N$ if $N \leq Q$.
For any $l \in \mathcal{L}$ and any $N \in \{1, \ldots, M\}$, put
\[
v^l_N := \sum_{I \in \mathcal{G}^l_N} \Leb(C(I)), \qquad \pi^l_N := a_N \sum_{I} P\bigl( C(I^{d_N/2}) \bigr)
\]
where $I$ in the second sum runs over the elements of $\mathcal{G}^l_N$ with $B \cap I \neq \emptyset$, and denote by $v_N$ and $\pi_N$ the averages of the numbers $v^l_N$ and $\pi^l_N$ over $l \in \mathcal{L}$.
By Lemma~\ref{nec:lem:C}~(1) and (2), since any $I \in \mathcal{G}^l_N$ with $B \cap I \neq \emptyset$ is contained in $J^{1/2}$ for any $l \in \mathcal{L}$ and any $N \in \{1, \ldots, M\}$, we have $0 \leq v_N \leq V$ for any $N \in \{1, \ldots, M\}$.

\begin{claim}\label{claim:Tnec:growth}
Let $l \in \mathcal{L}$, $N \in \{1, \ldots, M\}$, and $I \in \mathcal{G}^l_N$ with $B \cap I \neq \emptyset$, and put $\vartheta_N := ((3/2)^{1/\beta} - 1)\, a_N$.
Then
\begin{equation}\label{eq:growth0}
\Leb(C(I^{d_N})) \geq c\, \vartheta_N\, P\bigl( C(I^{d_N/2}) \bigr) .
\end{equation}
Moreover, for any integer $Q \in \{N+1, \ldots, M\}$, the family $\mathcal{W}_I$ of the elements $I' \in \mathcal{G}^l_Q$ with $I' \cap I^{d_N} \neq \emptyset$ and $I' \not\subseteq I$ and the subset
\[
G_I := C(I^{d_N}) \setminus \Bigl( C(I^{d_N/2}) \cup \bigcup_{I' \in \mathcal{W}_I} C(I') \Bigr)
\]
satisfy
\begin{equation}\label{eq:growth}
\Leb(G_I) \geq c\, \vartheta_N\, P\bigl( C(I^{d_N/2}) \bigr) - \frac{c\, d_Q\, a_N}{\beta\, d_N} \sum_{I' \in \mathcal{W}_I} P(C(I')) ,
\end{equation}
and $C(I') \cap G_I = \emptyset$ for any $I' \in \mathcal{G}^l_Q$.
\end{claim}

\begin{proof}[Proof of Claim~\ref{claim:Tnec:growth}]
For any $\theta \in [0,\vartheta_N]$, put $\Delta(\theta) := (a_N + \theta)^{\beta} - d_N/2$ and $F_\theta := C(I^{\Delta(\theta)})$.
Then $\Delta(0) = d_N/2$ and $\Delta(\vartheta_N) = d_N$, and so $F_0 = C(I^{d_N/2})$ and $F_{\vartheta_N} = C(I^{d_N})$.
For any $0 \leq \theta < \theta' \leq \vartheta_N$, the distance between any point of $I^{\Delta(\theta)}$ and $\R - I^{\Delta(\theta)}$ is at most $d_N/2 + \Delta(\theta) = (a_N + \theta)^{\beta}$, and so, by Lemma~\ref{nec:lem:C}~(3) for $\delta_0 := (a_N + \theta)^{\beta}$, $s := \Delta(\theta') - \Delta(\theta)$, and $r := \theta' - \theta$, we have $B_{c(\theta' - \theta)}(F_\theta) \subseteq F_{\theta'}$.
Therefore, the inequality \eqref{eq:growth0} follows from Lemma~\ref{nec:fact:perimeter}~(3) for $m = 0$.

Fix any integer $Q \in \{N+1, \ldots, M\}$.
Fix any $I' \in \mathcal{W}_I$ and any $0 \leq \theta \leq \theta' \leq \vartheta_N$ with $C(I') \cap F_\theta \neq \emptyset$ and $C(I') \not\subseteq F_{\theta'}$.
By Lemma~\ref{nec:lem:C}~(1) and (2), we have $I' \cap I^{\Delta(\theta)} \neq \emptyset$ and $I' \not\subseteq I^{\Delta(\theta')}$.
Since $I' \cap I = \emptyset$ and the length of $I'$ is $d_Q$, we have $\Delta(\theta') - \Delta(\theta) \leq d_Q$.
Since $\beta > 1$, the derivative of $\Delta$ is at least $\beta\, a_N^{\beta - 1} = \beta\, d_N/a_N$, and so
\[
\frac{\beta\, d_N}{a_N}\, (\theta' - \theta) \leq \Delta(\theta') - \Delta(\theta) \leq d_Q
\]
which implies that $\theta' - \theta \leq d_Q a_N/(\beta\, d_N)$.
Since $I'$, $\theta$, and $\theta'$ are chosen arbitrarily, the inequality \eqref{eq:growth} follows from Lemma~\ref{nec:fact:perimeter}~(3) for the subsets $C(I')$ with $I' \in \mathcal{W}_I$.
For any $I' \in \mathcal{G}^l_Q$, we have $C(I') \cap G_I = \emptyset$, because one of the following three conditions holds: $I' \in \mathcal{W}_I$; $I' \subseteq I$ and $C(I') \subseteq C(I^{d_N/2})$; $I' \cap I^{d_N} = \emptyset$ and $C(I') \cap C(I^{d_N}) = \emptyset$.
\end{proof}

For any $y \in \R^n$, any $l \in \mathcal{L}$, and any $N \in \{1, \ldots, M\}$, the intervals $I^{d_N}$ for the elements $I \in \mathcal{G}^l_N$ with $y \in C(I^{d_N})$ intersect each other by Lemma~\ref{nec:lem:C}~(2), and so there are at most three such elements $I$.

\begin{claim}\label{claim:Tnec:shift}
For any integers $3 \leq N < Q \leq M$ and any $l \in \mathcal{L}$, the family $\mathcal{E}^l_N$ of the elements $I \in \mathcal{G}^l_N$ with $B \cap I \neq \emptyset$ such that $I^{d_N}$ is contained in an element of $\mathcal{G}^l_{N-2}$ satisfies
\begin{equation}\label{eq:shift}
3\, (v^l_{N-2} - v^l_Q) \geq c\, \vartheta_N \sum_{I \in \mathcal{E}^l_N} P\bigl( C(I^{d_N/2}) \bigr) - \frac{2c}{\beta}\, 2^{-(1 - \frac{1}{\beta})(Q-N)}\, \pi^l_Q .
\end{equation}
\end{claim}

\begin{proof}[Proof of Claim~\ref{claim:Tnec:shift}]
Fix any integers $3 \leq N < Q \leq M$ and any $l \in \mathcal{L}$.
For any $I \in \mathcal{E}^l_N$, by Lemma~\ref{nec:lem:C}~(1) and (2), the subset $G_I$ in Claim~\ref{claim:Tnec:growth} satisfies
\[
G_I \sqcup \bigsqcup_{I' \in \mathcal{G}^l_Q} C(I') \subseteq \bigsqcup_{I'' \in \mathcal{G}^l_{N-2}} C(I'') .
\]
Any point of $\R^n$ belongs to at most three of the subsets $G_I$ with $I \in \mathcal{E}^l_N$, and any $I' \in \mathcal{G}^l_Q$ belongs to $\mathcal{W}_I$ for at most two elements $I \in \mathcal{G}^l_N$.
Therefore, by Claim~\ref{claim:Tnec:growth}, since $P(C(I')) \leq P(C(I'^{d_Q/2}))$ and $P(\emptyset) = 0$, we obtain that
\[
\begin{split}
3\, (v^l_{N-2} - v^l_Q) &\geq \sum_{I \in \mathcal{E}^l_N} \Leb(G_I) \geq c\, \vartheta_N \sum_{I \in \mathcal{E}^l_N} P\bigl( C(I^{d_N/2}) \bigr) - \frac{c\, d_Q\, a_N}{\beta\, d_N} \sum_{I \in \mathcal{E}^l_N} \sum_{I' \in \mathcal{W}_I} P(C(I'))
\\
&\geq c\, \vartheta_N \sum_{I \in \mathcal{E}^l_N} P\bigl( C(I^{d_N/2}) \bigr) - \frac{2 c\, d_Q\, a_N}{\beta\, d_N\, a_Q}\, \pi^l_Q .
\end{split}
\]
Since $a_N = d_N^{1/\beta}$, $a_Q = d_Q^{1/\beta}$, and $d_Q/d_N = 2^{-(Q-N)}$, we have
\[
\frac{d_Q\, a_N}{d_N\, a_Q} = \Bigl( \frac{d_Q}{d_N} \Bigr)^{1 - \frac{1}{\beta}} = 2^{-(1 - \frac{1}{\beta})(Q-N)}
\]
and so the inequality \eqref{eq:shift} holds.
\end{proof}

\begin{claim}\label{claim:Tnec:scales}
The constants $C_1 := 6/(c\, ((3/2)^{1/\beta} - 1))$ and $C_2 := 4/(\beta\, ((3/2)^{1/\beta} - 1))$ satisfy
\begin{equation}\label{eq:piN}
\pi_N \leq C_1 (v_{N-2} - v_Q) + C_2\, 2^{-(1 - \frac{1}{\beta})(Q-N)}\, \pi_Q
\end{equation}
for any integers $3 \leq N < Q \leq M$, and
\begin{equation}\label{eq:piapriori}
\pi_N \leq C_1 V
\end{equation}
for any $N \in \{2, \ldots, M\}$.
\end{claim}

\begin{proof}[Proof of Claim~\ref{claim:Tnec:scales}]
Since $I^{d_N} \subseteq J^{1/2}$ for any $l \in \mathcal{L}$, any $N \in \{2, \ldots, M\}$, and any $I \in \mathcal{G}^l_N$ with $B \cap I \neq \emptyset$, by the inequality \eqref{eq:growth0}, we have $3V \geq c\, ((3/2)^{1/\beta} - 1)\, \pi^l_N$ for any $l \in \mathcal{L}$ and any $N \in \{2, \ldots, M\}$, which implies the inequality \eqref{eq:piapriori}.

Fix any integers $3 \leq N < Q \leq M$.
For any interval $I$ which belongs to $\mathcal{G}^l_N$ for some $l \in \mathcal{L}$, the set of the elements $l \in \mathcal{L}$ with $I \in \mathcal{G}^l_N$ is a residue class modulo $2^{M-N}$ in $\mathcal{L}$; for such an element $l$, the position of $I$ among the four elements of $\mathcal{G}^l_N$ which are contained in one element of $\mathcal{G}^l_{N-2}$ is determined by $l$ modulo $2^{M-N+2}$, and any of the four positions is attained for the same number of such elements $l$.
Since $I^{d_N}$ is contained in an element of $\mathcal{G}^l_{N-2}$ for exactly two of the four positions, the average over $l \in \mathcal{L}$ of the numbers $a_N \sum_{I \in \mathcal{E}^l_N} P(C(I^{d_N/2}))$ is $\pi_N/2$.
Since $\vartheta_N/a_N = (3/2)^{1/\beta} - 1$, taking the averages over $l \in \mathcal{L}$ of the inequality \eqref{eq:shift}, we obtain that
\[
3\, (v_{N-2} - v_Q) \geq \frac{c}{2} \Bigl( \Bigl( \frac{3}{2} \Bigr)^{\frac{1}{\beta}} - 1 \Bigr)\, \pi_N - \frac{2c}{\beta}\, 2^{-(1 - \frac{1}{\beta})(Q-N)}\, \pi_Q .
\]
Multiplying both sides by $2/(c\, ((3/2)^{1/\beta} - 1))$, we obtain the inequality \eqref{eq:piN}.
\end{proof}

Since $\beta > 1$, there is an integer $H \geq 1$ depending only on $\beta$ with $C_2\, 2^{-(1 - 1/\beta)H} \leq 1/2$.

\begin{claim}\label{claim:Tnec:sum}
If $M \geq H + 3$, then the constant $C_3 := C_1 (3H + 4)$ satisfies
\begin{equation}\label{eq:pisum}
\sum_{N=3}^{M-H} \pi_N \leq C_3 V .
\end{equation}
\end{claim}

\begin{proof}[Proof of Claim~\ref{claim:Tnec:sum}]
Since $0 \leq v_N \leq V$ for any $N \in \{1, \ldots, M\}$, we have
\[
\sum_{N=3}^{M-H} (v_{N-2} - v_{N+H}) = \sum_{N=1}^{M-H-2} v_N - \sum_{N=H+3}^{M} v_N \leq \sum_{N=1}^{H+2} v_N \leq (H+2)\, V .
\]
By the inequality \eqref{eq:piN} for $Q := N + H$ and the choice of $H$, we obtain that
\[
\begin{split}
\sum_{N=3}^{M-H} \pi_N &\leq C_1 \sum_{N=3}^{M-H} (v_{N-2} - v_{N+H}) + \frac{1}{2} \sum_{N=3}^{M-H} \pi_{N+H} \leq C_1 (H+2)\, V + \frac{1}{2} \sum_{N=H+3}^{M} \pi_N
\\
&\leq C_1 (H+2)\, V + \frac{1}{2} \sum_{N=3}^{M-H} \pi_N + \frac{1}{2} \sum_{N=M-H+1}^{M} \pi_N .
\end{split}
\]
By the inequality \eqref{eq:piapriori} for $N \in \{M-H+1, \ldots, M\}$, we obtain that
\[
\sum_{N=3}^{M-H} \pi_N \leq 2\, C_1 (H+2)\, V + \sum_{N=M-H+1}^{M} \pi_N \leq 2\, C_1 (H+2)\, V + H C_1 V = C_3 V .
\]
\end{proof}

\begin{claim}\label{claim:Tnec:T}
Under the inductive hypothesis on $k$ for the constant $\lambda_0$, if $M \geq H + 3$ and any interval of length $d_{M-H}$ contains at most one point of $B$, then, for any $l \in \mathcal{L}$, we have
\[
T(B)^n \leq 2^{n-1}\, 8^n + 2^{n-1}\, n\, \gamma_n^{-1}\, \lambda_0^{1-n} \sum_{N=3}^{M-H} \pi^l_N .
\]
\end{claim}

\begin{proof}[Proof of Claim~\ref{claim:Tnec:T}]
Fix any $l \in \mathcal{L}$.
For any $N \in \{3, \ldots, M-H-1\}$ and any $I \in \mathcal{G}^l_N$, the interval $I$ contains the two elements $I_0$ and $I_1$ of $\mathcal{G}^l_{N+1}$ which are contained in $I$, we have $B \cap I \subseteq I_0 \cup I_1$, and the diameter of $B \cap I$ is at most $d_N$.
Therefore, by Lemma~\ref{lem:Tprop}~(3), we have $T(B \cap I)^n \leq T(B \cap I_0)^n + T(B \cap I_1)^n + n\, a_N\, T(B \cap I)^{n-1}$, and, by taking the sum over $I \in \mathcal{G}^l_N$, we obtain that
\[
\sum_{I \in \mathcal{G}^l_N} T(B \cap I)^n \leq \sum_{I \in \mathcal{G}^l_{N+1}} T(B \cap I)^n + n\, a_N \sum_{I \in \mathcal{G}^l_N} T(B \cap I)^{n-1}
\]
for any $N \in \{3, \ldots, M-H-1\}$.
Since $T(B \cap I) = 0$ for any $I \in \mathcal{G}^l_{M-H}$, by using this inequality for $N = 3, \ldots, M-H-1$, we have
\[
\sum_{I \in \mathcal{G}^l_3} T(B \cap I)^n \leq n \sum_{N=3}^{M-H} a_N \sum_{I \in \mathcal{G}^l_N} T(B \cap I)^{n-1} .
\]
For any $N \in \{3, \ldots, M-H\}$ and any $I \in \mathcal{G}^l_N$ with $B \cap I \neq \emptyset$, since the length of $I$ is at most $1/8$, by the inductive hypothesis on $k$ and Lemma~\ref{nec:fact:perimeter}~(1), we have
\[
T(B \cap I)^{n-1} \leq \lambda_0^{1-n}\, \Leb(C(I^{d_N/2}))^{\frac{n-1}{n}} \leq \lambda_0^{1-n}\, \gamma_n^{-1}\, P\bigl( C(I^{d_N/2}) \bigr) .
\]
Since $T(\emptyset) = 0$ and $n \geq 2$, by the definition of $\pi^l_N$, we obtain that
\[
\sum_{I \in \mathcal{G}^l_3} T(B \cap I)^n \leq n\, \gamma_n^{-1}\, \lambda_0^{1-n} \sum_{N=3}^{M-H} \pi^l_N .
\]
Since $J$ intersects at most nine elements of $\mathcal{G}^l_3$ and $\delta_B \leq 1$, by Lemma~\ref{lem:Tprop}~(2), we have
\[
T(B)^n \leq \Bigl( 8 + \Bigl( \sum_{I \in \mathcal{G}^l_3} T(B \cap I)^n \Bigr)^{\frac{1}{n}} \Bigr)^n \leq 2^{n-1}\, 8^n + 2^{n-1} \sum_{I \in \mathcal{G}^l_3} T(B \cap I)^n ,
\]
and so the assertion holds.
\end{proof}

We choose $M$, depending on $B$, so large that $M \geq H + 3$ and that any interval of length $d_{M-H}$ contains at most one point of $B$.
Taking the average over $l \in \mathcal{L}$ of the inequality in Claim~\ref{claim:Tnec:T}, by Claim~\ref{claim:Tnec:sum}, we obtain that
\[
T(B)^n \leq 2^{n-1}\, 8^n + 2^{n-1}\, n\, \gamma_n^{-1}\, C_3\, \lambda_0^{1-n}\, V .
\]
Since $B$ has a point $t \in J$, for which $\mathrm{dist}(t, \R - J^{1/2}) \geq 1/2$, we have $V \geq v_0 := \omega_n c^n\, 2^{-n/\beta}$, and so
\[
\lambda_0^n\, T(B)^n \leq \bigl( 2^{n-1}\, 8^n\, v_0^{-1}\, \lambda_0^n + 2^{n-1}\, n\, \gamma_n^{-1}\, C_3\, \lambda_0 \bigr)\, V .
\]
Since $v_0$, $\gamma_n$, and $C_3$ depend only on $n$ and $\beta$, we can choose the constant $\lambda_0$ so that the coefficient of $V$ in the right-hand side is at most $1$, and so the assertion holds for $k$.
\end{proof}

\begin{corollary}\label{cor:Tnec}
For any $n \in \mathbb{Z}_{\geq 2}$ and any $\beta > 1$, there is a number $\lambda > 0$ depending only on $n$ and $\beta$ such that, for any non-empty finite subset $A \subsetneq \R$, any $R > 0$, and any inversely $\beta$-H\"older map $e \colon A \to \R^n$ with constant $1$ whose image is contained in a closed ball of radius $R$, we have $T_{n,\beta}(A) \leq \lambda^{-1} R$.
\end{corollary}

\begin{proof}
Let $\lambda_0$ be the number in Proposition~\ref{prop:Tnec}, put $c := 3^{1/\beta - 1}/2$, and let $A$, $R$, and $e$ be as in the statement.
If $A$ has one point, then $T_{n,\beta}(A) = 0$, and the assertion holds.
Suppose that $A$ has at least two points, and fix a bounded open interval $J \supsetneq A$ of length $d \leq 2\, \mathrm{diam}(A)$.
Since $\mathrm{diam}(A)^{1/\beta} \leq 2R$ and $2^{1/\beta} \cdot 2c = 6^{1/\beta}/3 \leq 2$, we have
\[
c\, d^{\frac{1}{\beta}} \leq c\, 2^{\frac{1}{\beta}}\, \mathrm{diam}(A)^{\frac{1}{\beta}} \leq 2^{\frac{1}{\beta}} \cdot 2c\, R \leq 2R .
\]
Since the distance between any point of $J^{d/2}$ and $\R - J^{d/2}$ is at most $d$, the subset $C_A(J^{d/2})$ is contained in a ball of radius $R + c\, d^{1/\beta} \leq 3R$.
By Proposition~\ref{prop:Tnec} for $B := A$, we obtain that
\[
\lambda_0\, T_{n,\beta}(A) \leq \Leb(C_A(J^{d/2}))^{\frac{1}{n}} \leq \omega_n^{\frac{1}{n}}\, 3R
\]
and so the assertion holds for $\lambda := \lambda_0/(3\, \omega_n^{1/n})$.
\end{proof}

\subsection{Proof of Theorem~\ref{thm:mapchar}}\label{nec:sec:proof}

The condition (2) in Theorem~\ref{thm:mapchar} gives a binary splitting of the subset itself, as follows.
The compactness argument in the proof of Lemma~\ref{lem:split} is of the same type as \cite[Lemma~3.1]{BK}.

\begin{definition}[The numbers $\overline{T}_{n,\beta}(B)$]\label{def:Tbar}
For any $\beta > 0$ and any subset $B \subseteq \R$, denote by $\overline{T}_{n,\beta}(B) \in [0,\infty]$ the supremum of the numbers $T_{n,\beta}(F)$ for the finite subsets $F \subseteq B$.
\end{definition}

By Lemma~\ref{lem:Tprop}~(1), we have $\overline{T}_{n,\beta}(B') \leq \overline{T}_{n,\beta}(B)$ for any subsets $B' \subseteq B \subseteq \R$, and $\overline{T}_{n,\beta}(B) = T_{n,\beta}(B)$ for any finite subset $B \subsetneq \R$.

\begin{lemma}\label{lem:split}
For any $\beta > 0$ and any non-empty subset $A \subseteq \R$ with $\overline{T}_{n,\beta}(A) < \infty$, the subset $A$ is bounded, and there is a binary splitting $(A_w)_{w \in \{0,1\}^*}$ of $A$ with the following properties:
\begin{enumerate}
\item A word $w$ is branching if and only if $A_w$ has at least two points, and, for any branching word $w$, any point of $A_{w0}$ is less than any point of $A_{w1}$.
\item The function $w \mapsto \overline{T}_{n,\beta}(A_w)$ is a supersolution for the numbers $\delta_w$ in Definition~\ref{def:delta}.
\item For any $t \neq t' \in A$, there is an integer $j \geq 0$ with $w_j(t) \neq w_j(t')$.
\end{enumerate}
\end{lemma}

\begin{proof}
Write $T := T_{n,\beta}$ and $\overline{T} := \overline{T}_{n,\beta}$.
Since $T(F) \geq \delta_F$ for any non-empty finite subset $F \subseteq A$ by Lemma~\ref{lem:Tprop}~(1), the subset $A$ is bounded.

\begin{claim}\label{claim:split:cut}
For any subset $B \subseteq A$ with at least two points, there are non-empty subsets $B^-$ and $B^+$ with $B = B^- \sqcup B^+$ such that any point of $B^-$ is less than any point of $B^+$ and that
\[
\overline{T}(B) \geq \delta_B + \bigl( \overline{T}(B^-)^n + \overline{T}(B^+)^n \bigr)^{\frac{1}{n}} .
\]
\end{claim}

\begin{proof}[Proof of Claim~\ref{claim:split:cut}]
We identify the subsets of $B$ with the points of the product space $\{0,1\}^B$, which is compact by the theorem of Tychonoff.
A subset $S \subseteq B$ is called \emph{initial} if any point of $S$ is less than any point of $B - S$.
The family of the initial subsets is closed in $\{0,1\}^B$, because it is the intersection of the families $\{ S \mid t \in S \text{ or } t' \notin S \}$ for the pairs of points $t < t'$ of $B$.
For any finite subset $F \subseteq B$ with at least two points, denote by $\mathcal{K}_F$ the family of the initial subsets $S \subseteq B$ with
\[
\delta_F + \bigl( T(F \cap S)^n + T(F \setminus S)^n \bigr)^{\frac{1}{n}} \leq \overline{T}(B) .
\]
For any such subset $F$, the family $\mathcal{K}_F$ is closed, because the inequality depends only on the subset $F \cap S$ of the finite subset $F$.
For any such subset $F$, the family $\mathcal{K}_F$ is non-empty: for subsets $F^-$ and $F^+$ which attain the minimum in the definition of $T(F)$, the subset $S := \{ t \in B \mid t \leq \max F^- \}$ is initial with $F \cap S = F^-$ and $F \setminus S = F^+$, and the left-hand side of the inequality for $S$ is $T(F) \leq \overline{T}(B)$.
For any finite subsets $F_1, F_2 \subseteq B$ with at least two points, by Lemma~\ref{lem:Tprop}~(1), we have $\mathcal{K}_{F_1 \cup F_2} \subseteq \mathcal{K}_{F_1} \cap \mathcal{K}_{F_2}$.
Therefore, by the compactness, there is an initial subset $S \subseteq B$ which belongs to $\mathcal{K}_F$ for any finite subset $F \subseteq B$ with at least two points.
Put $B^- := S$ and $B^+ := B - S$.

Fix any $x \neq y \in B$ and any finite subsets $G^- \subseteq B^-$ and $G^+ \subseteq B^+$, and put $F := \{x,y\} \cup G^- \cup G^+$.
Since $S \in \mathcal{K}_F$, $G^- \subseteq F \cap S$, and $G^+ \subseteq F \setminus S$, by Lemma~\ref{lem:Tprop}~(1), we have
\[
\overline{T}(B) \geq \delta_F + \bigl( T(F \cap S)^n + T(F \setminus S)^n \bigr)^{\frac{1}{n}} \geq \vert x - y\vert^{\frac{1}{\beta}} + \bigl( T(G^-)^n + T(G^+)^n \bigr)^{\frac{1}{n}} .
\]
Since the points $x$ and $y$ and the subsets $G^-$ and $G^+$ are chosen arbitrarily, the inequality in the assertion holds.
Assume that $B^+ = \emptyset$.
Then $B^- = B$, and so $\overline{T}(B) \geq \delta_B + \overline{T}(B)$, which contradicts that $\delta_B > 0$ and $\overline{T}(B) \leq \overline{T}(A) < \infty$.
Thus, we have $B^+ \neq \emptyset$, and, by the same argument, we have $B^- \neq \emptyset$.
\end{proof}

Define a binary splitting $(A_w)_{w \in \{0,1\}^*}$ of $A$ by induction on the length of the words as follows.
Put $A_w := A$ for the empty word $w$.
Let $w$ be a word such that $A_w$ is defined.
If $A_w$ has at least two points, then let $A_{w0}$ and $A_{w1}$ be the subsets $B^-$ and $B^+$ in Claim~\ref{claim:split:cut} for $B := A_w$.
If $A_w$ has at most one point, then put $A_{w0} := A_w$ and $A_{w1} := \emptyset$.
Then the statement (1) holds.
For any branching word $w$, the inequality in Definition~\ref{def:supersol} for the function $w \mapsto \overline{T}(A_w)$ and the numbers $\delta_w$ is the inequality in Claim~\ref{claim:split:cut}, and, for any other word $w$, both sides are zero, because $\overline{T}(B) = 0$ for any subset $B \subseteq \R$ with at most one point.
Therefore, the statement (2) holds.
Assume that there are $t \neq t' \in A$ with $w_j(t) = w_j(t')$ for any $j \in \mathbb{Z}_{\geq 0}$.
Then, for any $j \in \mathbb{Z}_{\geq 0}$, the word $w_j(t)$ is branching with $\delta_{w_j(t)} \geq \vert t - t'\vert^{1/\beta}$, and so, by the statement (2), we have $\overline{T}(A_{w_j(t)}) \geq \vert t - t'\vert^{1/\beta} + \overline{T}(A_{w_{j+1}(t)})$, which contradicts that $\overline{T}(A) < \infty$.
Therefore, the statement (3) holds.
\end{proof}

We now prove Theorem~\ref{thm:mapchar}, where the implication from (1) to (2) follows from Corollary~\ref{cor:Tnec}, and the converse follows from Lemmas~\ref{lem:super} and \ref{lem:split}.

\begin{proof}[Proof of Theorem~\ref{thm:mapchar}]
Suppose that the condition (1) holds.
Replacing $e$ by $C^{1/\beta} e$, we may assume that $C = 1$.
Let $R > 0$ be the radius of a closed ball which contains $e(A)$.
By Corollary~\ref{cor:Tnec} for the restrictions of $e$ to the non-empty finite subsets $F \subseteq A$, we have $T_{n,\beta}(F) \leq \lambda^{-1} R$ for any such subset $F$, and so the condition (2) holds.

Suppose that the condition (2) holds.
Then $\overline{T}_{n,\beta}(A) < \infty$.
Let $(A_w)_{w \in \{0,1\}^*}$ be the binary splitting of $A$ in Lemma~\ref{lem:split}.
By Lemma~\ref{lem:split}~(2) and (3) and by Lemma~\ref{lem:super} for the function $w \mapsto \overline{T}_{n,\beta}(A_w)$, there is an inversely $\beta$-H\"older map $e \colon A \to [0,\overline{T}_{n,\beta}(A)]^n$ with constant $1$, and so the condition (1) holds.
\end{proof}

\subsection{The cases \texorpdfstring{$\beta < n$}{beta < n} and \texorpdfstring{$n = 1$}{n = 1}}\label{nec:sec:cases}

For $\beta < n$, the integral in Corollary~\ref{cor:integral} is finite for any bounded subset, and we have the following lemma.

\begin{lemma}\label{lem:allbounded}
For any $\beta \in (0,n)$ and any non-empty bounded subset $A \subseteq \R$, there is a bounded inversely $\beta$-H\"older map $e \colon A \to \R^n$ with constant $1$.
\end{lemma}

\begin{proof}
If $A$ is a one-point subset, then any map $e \colon A \to \R^n$ satisfies the assertion.
Suppose that $A$ has at least two points, and put $d := \mathrm{diam}\, A$.
For any $\varepsilon \in (0,d]$, we have $N(A,\varepsilon) \leq d/\varepsilon + 1 \leq 2d/\varepsilon$.
Since $1/\beta - 1/n > 0$, we obtain that
\[
\int_0^{d} N(A,\varepsilon)^{\frac{1}{n}}\, \varepsilon^{\frac{1}{\beta} - 1}\, d\varepsilon \leq (2d)^{\frac{1}{n}} \int_0^{d} \varepsilon^{\frac{1}{\beta} - \frac{1}{n} - 1}\, d\varepsilon < \infty .
\]
Therefore, the assertion follows from Corollary~\ref{cor:integral}.
\end{proof}

For $n = 1$, the condition corresponding to the condition (2) in Theorem~\ref{thm:mapchar} is the condition of the case $n = 1$ of the conjecture of Yomdin, as follows (see \cite[Theorem~1.12, Remark~3.5]{BK} for compact metric spaces in place of $A$).

\begin{proposition}\label{prop:one}
For any $\beta > 1$ and any non-empty compact subset $A \subsetneq \R$, the following conditions are equivalent:
\begin{enumerate}
\item There is a bounded inversely $\beta$-H\"older map $e \colon A \to \R$.
\item The subset $A$ has Lebesgue measure zero and $\sum_U \vert U\vert^{1/\beta} < \infty$, where $U$ runs over the bounded connected components of $\R - A$.
\end{enumerate}
\end{proposition}

\begin{proof}
Put $s := 1/\beta \in (0,1)$.
Suppose that the condition (2) holds, and let $e \colon A \to \R$ be the map defined by $e(t) := \sum_U \vert U\vert^{s}$, where $U$ runs over the bounded connected components of $\R - A$ contained in $(-\infty,t)$.
Fix any $t < t'$ in $A$.
Since $A$ has Lebesgue measure zero, we have $t' - t = \sum_U \vert U\vert$ and $e(t') - e(t) = \sum_U \vert U\vert^{s}$, where $U$ runs over the connected components of $\R - A$ contained in $(t,t')$.
Since $s \in (0,1)$, we have $\sum_U \vert U\vert \leq ( \sum_U \vert U\vert^{s} )^{1/s}$, and so $t' - t \leq (e(t') - e(t))^{\beta}$.
Therefore, the condition (1) holds.

Suppose that the condition (1) holds, and let $e \colon A \to \R$ be a bounded inversely $\beta$-H\"older map, where we may assume that the constant is $1$ by replacing $e$ with its product with a positive number.
Since $e(A)$ is bounded, there is a number $R > 0$ such that $e(A)$ is contained in an interval of length $R$.

\begin{claim}\label{claim:one}
For any $m \in \mathbb{Z}_{\geq 1}$ and any points $x_1 < \cdots < x_m$ of $A$, we have $\sum_{i=1}^{m-1} (x_{i+1} - x_i)^{s} \leq \sum_{i=1}^{m-1} \vert x_{\sigma(i+1)} - x_{\sigma(i)}\vert^{s} \leq R$, where $\sigma$ is a permutation of $\{1, \ldots, m\}$ with $e(x_{\sigma(1)}) \leq \cdots \leq e(x_{\sigma(m)})$.
\end{claim}

\begin{proof}[Proof of Claim~\ref{claim:one}]
Since $\vert x_{\sigma(i+1)} - x_{\sigma(i)}\vert^{s} \leq e(x_{\sigma(i+1)}) - e(x_{\sigma(i)})$ for any $i$, the second inequality holds.
We show the first inequality by induction on $m$.
If $m = 1$, then both sides are zero.
Suppose that $m \geq 2$ and that the inequality holds for $m - 1$.
Put $p := \sigma(m)$ and $q := \sigma(m-1)$.
By the inductive hypothesis for the points $x_i$ with $i \neq p$, it suffices to show that the sum on the left-hand side decreases at most by $\vert x_p - x_q\vert^{s}$ under removing the point $x_p$.
If $p \in \{1, m\}$, then the decrease is $a^{s}$ for the distance $a$ between $x_p$ and the nearest point among the other points, and $a \leq \vert x_p - x_q\vert$.
If $1 < p < m$, then, for $a := x_p - x_{p-1}$ and $b := x_{p+1} - x_p$, the decrease is $a^{s} + b^{s} - (a+b)^{s} \leq \min\{a,b\}^{s}$, and $\min\{a,b\} \leq \vert x_p - x_q\vert$.
\end{proof}

By Claim~\ref{claim:one} for the end points of finitely many bounded connected components of $\R - A$, we have $\sum_U \vert U\vert^{s} \leq R$.
Assume that the Lebesgue measure $\mu$ of $A$ is positive.
For any $\delta > 0$, a maximal subset of $A$ in which any two distinct points have distance at least $\delta$ has at least $\mu/(2\delta)$ points, and so, by Claim~\ref{claim:one}, we have $(\mu/(2\delta) - 1)\, \delta^{s} \leq R$, which is a contradiction for small $\delta$ because $s < 1$.
Therefore, the condition (2) holds.
\end{proof}

\section{The characterization for the subsets \texorpdfstring{$K_g$}{K\_g}}\label{nec:sec:Kg}

In this section, we prove Theorem~\ref{thm:nec}, Proposition~\ref{prop:zygmund}, and Corollary~\ref{cor:dictionary}.

For the subsets $K_g$, bounded inversely $\beta$-H\"older maps are given explicitly, and the condition (2) in Theorem~\ref{thm:mapchar} is expressed by the lengths $\hat{g}_j$.
The following lemma constructs a map with the separation in the assumption of Lemma~\ref{lem:bm}.

\begin{lemma}\label{lem:place}
For any sequence $(\delta_j)_{j \geq 0}$ of positive numbers with $\sum_{j \geq 0} 2^{j/n} \delta_j < \infty$, there is a continuous injection $e \colon K_g \to \R^n$ such that
\[
\min_{w \in \{0,1\}^j}\, \inf_{t_0 \in K_g \cap I_{w0}}\, \inf_{t_1 \in K_g \cap I_{w1}} \vert e(t_0) - e(t_1)\vert \geq \delta_j
\]
for any $j \in \mathbb{Z}_{\geq 0}$, and that $e(K_g)$ is contained in a closed ball of radius $\sum_{j \geq 0} 2^{j/n} \delta_j$.
\end{lemma}

\begin{proof}
Put $s_j := \delta_j + \sum_{i \geq 1} 2^{i-1} \delta_{j+ni}$ for any $j \in \mathbb{Z}_{\geq 0}$.
Since $2^i \delta_{j+ni} \leq 2^{(j+ni)/n} \delta_{j+ni}$ for any integers $i, j \geq 0$, we have $s_j \leq \sum_{i \geq 0} 2^{(j+ni)/n} \delta_{j+ni} < \infty$.
For any $j \in \mathbb{Z}_{\geq 0}$, since $1 + \sum_{l=1}^{m-1} 2^{l-1} = 2^{m-1}$ for any $m \in \mathbb{Z}_{\geq 1}$, we have
\[
\sum_{i \geq 1} s_{j+ni} = \sum_{m \geq 1} \Bigl( 1 + \sum_{l=1}^{m-1} 2^{l-1} \Bigr) \delta_{j+nm} = \sum_{m \geq 1} 2^{m-1} \delta_{j+nm} = s_j - \delta_j.
\]

For any $t \in K_g$, let $(\varepsilon_j(t))_{j \geq 0}$ be the sequence of elements of $\{0,1\}$ with $t \in I_{\varepsilon_0(t) \cdots \varepsilon_{j-1}(t)}$ for any $j \in \mathbb{Z}_{\geq 0}$.
Since the intervals $I_w$ with $w \in \{0,1\}^j$ are pairwise disjoint closed subsets for any $j \in \mathbb{Z}_{\geq 0}$, the functions $\varepsilon_j \colon K_g \to \{0,1\}$ are continuous.
Define a map $e = (e_0, \ldots, e_{n-1}) \colon K_g \to \R^n$ by
\[
e_p(t) := \sum_{i \geq 0} \varepsilon_{ni+p}(t)\, s_{ni+p}
\]
for any $p \in \{0, \ldots, n-1\}$ and any $t \in K_g$.
Since $\sum_{i \geq 0} s_{ni+p} = 2s_p - \delta_p < \infty$, the map $e$ is continuous, and we have $e(K_g) \subseteq \prod_{p=0}^{n-1} [0, 2s_p]$.
This product is contained in the closed ball of radius $(\sum_{p=0}^{n-1} s_p^2)^{1/2}$ around the point $(s_0, \ldots, s_{n-1})$, and $(\sum_{p=0}^{n-1} s_p^2)^{1/2} \leq \sum_{p=0}^{n-1} s_p \leq \sum_{j \geq 0} 2^{j/n} \delta_j$.

\begin{claim}\label{claim:place}
For any $j \in \mathbb{Z}_{\geq 0}$, any $w \in \{0,1\}^j$, any $t_0 \in K_g \cap I_{w0}$, and any $t_1 \in K_g \cap I_{w1}$, we have $\vert e(t_0) - e(t_1)\vert \geq \delta_j$.
\end{claim}

\begin{proof}[Proof of Claim~\ref{claim:place}]
Fix any $j \in \mathbb{Z}_{\geq 0}$, any $w \in \{0,1\}^j$, any $t_0 \in K_g \cap I_{w0}$, and any $t_1 \in K_g \cap I_{w1}$.
Then there is an integer $p \in \{0, \ldots, n-1\}$ such that $j - p$ is a multiple of $n$.
We have $\varepsilon_l(t_0) = \varepsilon_l(t_1)$ for any integer $l \in \{0, \ldots, j-1\}$, $\varepsilon_j(t_0) = 0$, and $\varepsilon_j(t_1) = 1$, and so
\[
e_p(t_1) - e_p(t_0) = s_j + \sum_{i \geq 1} \bigl( \varepsilon_{j+ni}(t_1) - \varepsilon_{j+ni}(t_0) \bigr)\, s_{j+ni} \geq s_j - \sum_{i \geq 1} s_{j+ni} = \delta_j.
\]
Therefore, we have $\vert e(t_0) - e(t_1)\vert \geq \delta_j$.
\end{proof}

By Claim~\ref{claim:place}, the inequality in the assertion holds.
Since, for any $t \neq t' \in K_g$, there are an integer $j \geq 0$ and a word $w \in \{0,1\}^j$ such that one of the points belongs to $I_{w0}$ and the other belongs to $I_{w1}$, by Claim~\ref{claim:place}, the map $e$ is injective.
\end{proof}

Lemma~\ref{lem:place} for the lower bounds $\hat{g}_j^{1/\beta}$ gives the following maps.

\begin{corollary}\label{prop:embed}
For any $\beta > 0$, if the gap-length sequence $g$ is strongly $(n,\beta)$-summable, then there is a continuous inversely $\beta$-H\"older map $e \colon K_g \to \R^n$ with constant $1$.
\end{corollary}

\begin{proof}
Put $\delta_j := \hat{g}_j^{1/\beta}$ for any $j \in \mathbb{Z}_{\geq 0}$, and let $e \colon K_g \to \R^n$ be a map as in Lemma~\ref{lem:place}.
Fix any $t \neq t' \in K_g$.
Then there are an integer $j \geq 0$ and a word $w \in \{0,1\}^j$ such that one of the points $t$ and $t'$ belongs to $I_{w0}$ and the other belongs to $I_{w1}$.
By Lemma~\ref{lem:Kg}~(3), we obtain that $\vert t - t'\vert \leq \hat{g}_j = \delta_j^{\beta} \leq \vert e(t) - e(t')\vert^{\beta}$.
\end{proof}

By Corollary~\ref{prop:embed}, the implication from (a) to (b) in Theorem~\ref{thm:nec}~(1) holds, which follows also from \cite[Theorem~2.5, Remark~2.10]{BS}.

For $n = 1$ and $\beta \geq 1$, the existence of a bounded inversely $\beta$-H\"older map is characterized by the lengths $g_j$ of the gaps as follows.

\begin{lemma}\label{lem:line}
For any $\beta \geq 1$, the following two conditions are equivalent:
\begin{enumerate}
\item The gap-length sequence $g$ is $(1,\beta)$-summable.
\item There is a bounded inversely $\beta$-H\"older map $e \colon K_g \to \R$.
\end{enumerate}
Moreover, if $\beta > 1$, then these conditions hold if and only if $g$ is strongly $(1,\beta)$-summable.
\end{lemma}

\begin{proof}
By Corollary~\ref{cor:bm} for $n = 1$, the condition (2) implies the condition (1).
If $\beta > 1$, then the condition (1) is equivalent to the condition $\mathcal{S}_{1,\beta}(\hat{g}) < \infty$ by Lemma~\ref{lem:series}~(4) for $n = 1$.

We show that the condition (1) implies the condition (2).
Suppose that $\mathcal{S}_{1,\beta}(g) < \infty$.
Let $e \colon K_g \to \R$ be the map defined by $e(t) := \sum_U \vert U\vert^{1/\beta}$, where $U$ runs over the gaps of $K_g$ contained in $(-\infty, t)$.
Since $\sum_U \vert U\vert^{1/\beta} = \sum_{j \geq 0} 2^j g_j^{1/\beta} = \mathcal{S}_{1,\beta}(g)$, where $U$ runs over the gaps of $K_g$, the image of $e$ is bounded.
Fix any $t, t' \in K_g$ with $t < t'$.
Since $t, t' \in K_g$, any gap of $K_g$ which intersects $(t,t')$ is contained in $(t,t')$, and so $e(t') - e(t) = \sum_U \vert U\vert^{1/\beta}$, where $U$ runs over the gaps of $K_g$ contained in $(t,t')$.
Since $K_g$ has Lebesgue measure zero by Lemma~\ref{lem:Kg}~(4), we have $t' - t = \sum_U \vert U\vert$ for the same gaps $U$.
For any countable family of numbers $b_i \geq 0$ with $s := \sum_i b_i \in (0,\infty)$, since $b_i/s \in [0,1]$ and $\beta \geq 1$, we have $\sum_i b_i^{\beta} = s^{\beta} \sum_i (b_i/s)^{\beta} \leq s^{\beta} \sum_i b_i/s = s^{\beta}$.
Therefore, we obtain that $t' - t \leq (e(t') - e(t))^{\beta}$, and so $e$ is inversely $\beta$-H\"older with constant $1$ and the condition (2) holds.
\end{proof}

For the subsets $K_g$, the condition in Theorem~\ref{thm:nec} is expressed in terms of the covering numbers in Definition~\ref{def:covering} as follows.

\begin{proposition}\label{prop:covering}
For any $\beta > 0$, we have
\[
\beta\, (1 - 2^{-\frac{1}{\beta}})\, \mathcal{S}_{n,\beta}(\hat{g}) \leq \int_0^{\hat{g}_0} N(K_g,\varepsilon)^{\frac{1}{n}}\, \varepsilon^{\frac{1}{\beta} - 1}\, d\varepsilon \leq 2^{\frac{1}{n}} \beta\, \mathcal{S}_{n,\beta}(\hat{g}).
\]
In particular, the gap-length sequence $g$ is strongly $(n,\beta)$-summable if and only if this integral is finite.
\end{proposition}

\begin{proof}
Fix any $\beta > 0$.
Since $N(K_g,\varepsilon)$ is non-increasing in $\varepsilon$, the integral is defined as an element of $[0,\infty]$.

\begin{claim}\label{claim:covering}
For any $j \in \mathbb{Z}_{\geq 0}$ and any $\varepsilon \in [\hat{g}_{j+1}, \hat{g}_j)$, we have $2^j \leq N(K_g,\varepsilon) \leq 2^{j+1}$.
\end{claim}

\begin{proof}[Proof of Claim~\ref{claim:covering}]
Fix any $j \in \mathbb{Z}_{\geq 0}$ and any $\varepsilon \in [\hat{g}_{j+1}, \hat{g}_j)$.
We have $K_g \subseteq \bigcup_{v \in \{0,1\}^{j+1}} I_v$, and any of these $2^{j+1}$ intervals $I_v$ is contained in a closed interval of length $\varepsilon$, because its length is $\hat{g}_{j+1} \leq \varepsilon$.
Therefore, we have $N(K_g,\varepsilon) \leq 2^{j+1}$.

For any $w \in \{0,1\}^j$, denote by $a_w < b_w$ the end points of $I_w$, which belong to $K_g$ by the definition of the intervals $I_w$.
Since the intervals $I_w$ with $w \in \{0,1\}^j$ are pairwise disjoint, the points $a_w$ and $b_w$ with $w \in \{0,1\}^j$ are $2^{j+1}$ distinct points of $K_g$, and, for any three consecutive points among them in the order of $\R$, two of the three points are $a_w$ and $b_w$ for some $w \in \{0,1\}^j$.
Since $b_w - a_w = \hat{g}_j > \varepsilon$ for any $w \in \{0,1\}^j$, any closed interval of length $\varepsilon$ contains at most two of these $2^{j+1}$ points.
Therefore, any family of closed intervals of length $\varepsilon$ whose union contains $K_g$ has at least $2^{j+1}/2 = 2^j$ elements, and so $N(K_g,\varepsilon) \geq 2^j$.
\end{proof}

By Lemma~\ref{lem:Kg}~(1), we have $0 < \hat{g}_{j+1} \leq \hat{g}_j/2$ for any $j \in \mathbb{Z}_{\geq 0}$, and so $(0,\hat{g}_0) = \bigsqcup_{j \in \mathbb{Z}_{\geq 0}} [\hat{g}_{j+1}, \hat{g}_j)$ and
\[
(1 - 2^{-\frac{1}{\beta}})\, \hat{g}_j^{\frac{1}{\beta}} \leq \hat{g}_j^{\frac{1}{\beta}} - \hat{g}_{j+1}^{\frac{1}{\beta}} \leq \hat{g}_j^{\frac{1}{\beta}}
\]
for any $j \in \mathbb{Z}_{\geq 0}$.
Since $\int_{\hat{g}_{j+1}}^{\hat{g}_j} \varepsilon^{1/\beta - 1}\, d\varepsilon = \beta\, (\hat{g}_j^{1/\beta} - \hat{g}_{j+1}^{1/\beta})$, by Claim~\ref{claim:covering}, we obtain that
\[
\beta\, (1 - 2^{-\frac{1}{\beta}})\, 2^{\frac{j}{n}} \hat{g}_j^{\frac{1}{\beta}} \leq \int_{\hat{g}_{j+1}}^{\hat{g}_j} N(K_g,\varepsilon)^{\frac{1}{n}}\, \varepsilon^{\frac{1}{\beta} - 1}\, d\varepsilon \leq 2^{\frac{1}{n}} \beta\, 2^{\frac{j}{n}} \hat{g}_j^{\frac{1}{\beta}}
\]
for any $j \in \mathbb{Z}_{\geq 0}$.
Taking the sum over $j \in \mathbb{Z}_{\geq 0}$, we obtain the inequalities in the statement, which imply the equivalence.
\end{proof}

By Proposition~\ref{prop:covering}, Corollary~\ref{cor:integral} for $A = K_g$ gives another proof of the implication from (a) to (b) in Theorem~\ref{thm:nec}~(1).

We compare the number $\overline{T}_{n,\beta}(K_g)$ with the sum $\mathcal{S}_{n,\beta}(\hat{g})$.
The following lemma gives a lower bound.

\begin{lemma}\label{lem:Tlower}
For any $J \in \mathbb{Z}_{\geq 1}$, any $\beta > 0$, and any finite subset $F \subsetneq \R$ with non-empty subsets $F_w \subseteq F$ for the words $w \in \{0,1\}^*$ of length at most $J$ such that $F_w = F$ for the empty word $w$, that $F_w = F_{w0} \sqcup F_{w1}$ and $\max F_{w0} < \min F_{w1}$ for any word $w$ of length less than $J$, and that $F_{w'}$ is the image of $F_w$ under a translation of $\R$ for any words $w$ and $w'$ of the same length, we have
\[
T_{n,\beta}(F) \geq \frac{1}{2} \sum_{j=0}^{J-1} 2^{\frac{j}{n}}\, \delta_j
\]
where $\delta_j := \delta_{F_w}$ for any $j \in \{0, \ldots, J\}$ and any word $w$ of length $j$.
\end{lemma}

\begin{proof}
Write $T := T_{n,\beta}$.

\begin{claim}\label{claim:Tsuper}
For any finite subset $B \subsetneq \R$ and any subsets $B_1$ and $B_2$ with $B = B_1 \sqcup B_2$ such that any point of $B_1$ is less than any point of $B_2$, we have $T(B)^n \geq T(B_1)^n + T(B_2)^n$.
\end{claim}

\begin{proof}[Proof of Claim~\ref{claim:Tsuper}]
We show the assertion by induction on the number of the points of $B$.
If $B_1$ or $B_2$ is empty, then the assertion holds.
Suppose that $B_1$ and $B_2$ are non-empty, and let $B^-$ and $B^+$ be subsets which attain the minimum in the definition of $T(B)$.
If $B^- = B_1$, then the assertion holds by the definition of $T(B)$.
Since $T(B') = T(-B')$ for any finite subset $B' \subsetneq \R$, by the symmetry under the map $t \mapsto -t$, we may assume that $B^- \subsetneq B_1$.
Put $u := T(B^-)$, $v := T(B_1 - B^-)$, $w := T(B_2)$, and $p := (u^n + v^n)^{1/n}$.
Since $B^+ = (B_1 - B^-) \sqcup B_2$, by the inductive hypothesis, we have $T(B^+)^n \geq v^n + w^n$, and so
\[
T(B) = \delta_B + \bigl( u^n + T(B^+)^n \bigr)^{\frac{1}{n}} \geq \delta_B + (p^n + w^n)^{\frac{1}{n}} .
\]
Since $B^-$ and $B_1 - B^-$ are non-empty, by the definition of $T(B_1)$, we have $T(B_1) \leq \delta_{B_1} + p \leq \delta_B + p$.
The function $x \mapsto (x + (p^n + w^n)^{1/n})^n - (x + p)^n$ on $[0,\infty)$ is non-decreasing, because its derivative is $n (x + (p^n + w^n)^{1/n})^{n-1} - n (x + p)^{n-1} \geq 0$, and its value at $x = 0$ is $w^n$.
Therefore, we obtain that
\[
T(B)^n \geq \bigl( \delta_B + (p^n + w^n)^{\frac{1}{n}} \bigr)^n \geq (\delta_B + p)^n + w^n \geq T(B_1)^n + T(B_2)^n .
\]
\end{proof}

Since $T$ is invariant under the translations of $\R$, there are numbers $t_j \geq 0$ with $T(F_w) = t_j$ for any $j \in \{0, \ldots, J\}$ and any word $w$ of length $j$.
By Claim~\ref{claim:Tsuper}, we have $t_j^n \geq 2\, t_{j+1}^n$ for any $j \in \{0, \ldots, J-1\}$, and so $\sum_{i=j+2}^{J} t_i^n \leq t_{j+1}^n$.

\begin{claim}\label{claim:Tpath}
For any $j \in \{0, \ldots, J\}$, any word $w$ of length $j$, and any non-empty subsets $P^-$ and $P^+$ with $F_w = P^- \sqcup P^+$ and $\max P^- < \min P^+$, we have $T(P^-)^n + T(P^+)^n \geq \sum_{i=j+1}^{J} t_i^n$.
\end{claim}

\begin{proof}[Proof of Claim~\ref{claim:Tpath}]
We show the assertion by induction on $J - j$.
If $j = J$, then the right-hand side is zero.
Suppose that $j < J$ and that the assertion holds for $j + 1$.
If $P^- = F_{w0}$, then $T(P^-)^n + T(P^+)^n = 2\, t_{j+1}^n \geq \sum_{i=j+1}^{J} t_i^n$.
Suppose that $P^- \subsetneq F_{w0}$.
Then $P^+ = (P^+ \cap F_{w0}) \sqcup F_{w1}$, and so, by Claim~\ref{claim:Tsuper}, we have $T(P^+)^n \geq T(P^+ \cap F_{w0})^n + t_{j+1}^n$.
By the inductive hypothesis for the subsets $P^-$ and $P^+ \cap F_{w0}$ of $F_{w0}$, we obtain the assertion.
If $F_{w0} \subsetneq P^-$, then the assertion follows in the same way for the subsets $P^- \cap F_{w1}$ and $P^+$ of $F_{w1}$.
\end{proof}

Put $y_j := (\sum_{i=j+1}^{J} t_i^n)^{1/n}$ for any $j \in \{0, \ldots, J\}$.
For any $j \in \{0, \ldots, J-1\}$ and any word $w$ of length $j$, the subset $F_w$ has at least two points, and so, by the definition of $T(F_w)$ and Claim~\ref{claim:Tpath}, we have $t_j \geq \delta_j + y_j$.
Since $a + b \leq 2^{(n-1)/n} (a^n + b^n)^{1/n}$ for any $a, b \geq 0$, for any $j \in \{0, \ldots, J-2\}$, we have
\begin{equation}\label{eq:Tlower:rec}
\begin{split}
y_j &= \bigl( t_{j+1}^n + y_{j+1}^n \bigr)^{\frac{1}{n}} \geq \bigl( (\delta_{j+1} + y_{j+1})^n + y_{j+1}^n \bigr)^{\frac{1}{n}}
\\
&\geq 2^{-\frac{n-1}{n}} (\delta_{j+1} + 2 y_{j+1}) = 2^{\frac{1}{n}}\, y_{j+1} + \frac{1}{2} \cdot 2^{\frac{1}{n}}\, \delta_{j+1} .
\end{split}
\end{equation}

\begin{claim}\label{claim:Tlower:sum}
For any $m \in \{0, \ldots, J-1\}$, we have
\[
y_0 \geq 2^{\frac{m}{n}}\, y_m + \frac{1}{2} \sum_{j=1}^{m} 2^{\frac{j}{n}}\, \delta_j .
\]
\end{claim}

\begin{proof}[Proof of Claim~\ref{claim:Tlower:sum}]
We show the assertion by induction on $m$.
If $m = 0$, then both sides are $y_0$.
Suppose that $1 \leq m \leq J - 1$ and that the assertion holds for $m - 1$.
By the inductive hypothesis and the inequality~\eqref{eq:Tlower:rec} for $j = m - 1$, we have
\[
\begin{split}
y_0 &\geq 2^{\frac{m-1}{n}}\, y_{m-1} + \frac{1}{2} \sum_{j=1}^{m-1} 2^{\frac{j}{n}}\, \delta_j
\\
&\geq 2^{\frac{m-1}{n}} \Bigl( 2^{\frac{1}{n}}\, y_m + \frac{1}{2} \cdot 2^{\frac{1}{n}}\, \delta_m \Bigr) + \frac{1}{2} \sum_{j=1}^{m-1} 2^{\frac{j}{n}}\, \delta_j = 2^{\frac{m}{n}}\, y_m + \frac{1}{2} \sum_{j=1}^{m} 2^{\frac{j}{n}}\, \delta_j .
\end{split}
\]
Therefore, the assertion holds for $m$.
\end{proof}

By Claim~\ref{claim:Tlower:sum} for $m = J - 1$ and by $y_{J-1} \geq 0$, we obtain that
\[
T(F) = t_0 \geq \delta_0 + y_0 \geq \delta_0 + \frac{1}{2} \sum_{j=1}^{J-1} 2^{\frac{j}{n}}\, \delta_j \geq \frac{1}{2} \sum_{j=0}^{J-1} 2^{\frac{j}{n}}\, \delta_j .
\]
\end{proof}

For the upper bound, we use the following supersolution, which satisfies the inequality in Definition~\ref{def:supersol} with equality.

\begin{lemma}\label{lem:supersolKg}
For any $\beta > 0$, if the gap-length sequence $g$ is strongly $(n,\beta)$-summable, then the following statements hold for the binary splitting $(A_w)_{w \in \{0,1\}^*}$ of $K_g$ defined by $A_w := K_g \cap I_w$, where $\tau(w) := \sum_{i \geq j} 2^{(i-j)/n}\, \hat{g}_i^{1/\beta}$ for any $j \in \mathbb{Z}_{\geq 0}$ and any $w \in \{0,1\}^j$:
\begin{enumerate}
\item $\delta_w = \hat{g}_j^{1/\beta}$ for any $j \in \mathbb{Z}_{\geq 0}$ and any $w \in \{0,1\}^j$.
\item The function $\tau$ is a supersolution for the numbers $\delta_w$, and we have $\tau(w) = \delta_w + ( \tau(w0)^n + \tau(w1)^n )^{1/n}$ for any $w \in \{0,1\}^*$.
\item $\tau_\emptyset = \mathcal{S}_{n,\beta}(\hat{g})$.
\end{enumerate}
\end{lemma}

\begin{proof}
Fix any $j \in \mathbb{Z}_{\geq 0}$ and any $w \in \{0,1\}^j$.
By the definition of $K_g$, we have $\min I_w, \max I_w \in K_g$.
Therefore, we have $\mathrm{diam}(A_w) = \max I_w - \min I_w = \hat{g}_j$.
Since $A_{w0} \neq \emptyset$ and $A_{w1} \neq \emptyset$, the word $w$ is branching, and so the statement (1) holds.

By the definition of $\tau$, we have $\tau(w) = 2^{-j/n} \sum_{i \geq j} 2^{i/n}\, \hat{g}_i^{1/\beta} \leq 2^{-j/n}\, \mathcal{S}_{n,\beta}(\hat{g}) < \infty$, and $\tau_\emptyset = \sum_{i \geq 0} 2^{i/n}\, \hat{g}_i^{1/\beta} = \mathcal{S}_{n,\beta}(\hat{g})$.
Therefore, the statement (3) holds.
Since $\tau(w0) = \tau(w1)$, we have
\[
\bigl( \tau(w0)^n + \tau(w1)^n \bigr)^{\frac{1}{n}} = 2^{\frac{1}{n}}\, \tau(w0) = 2^{\frac{1}{n}} \sum_{i \geq j+1} 2^{\frac{i-j-1}{n}}\, \hat{g}_i^{\frac{1}{\beta}} = \sum_{i \geq j+1} 2^{\frac{i-j}{n}}\, \hat{g}_i^{\frac{1}{\beta}} = \tau(w) - \delta_w .
\]
Therefore, the statement (2) holds.
\end{proof}

By Lemmas~\ref{lem:Tlower} and \ref{lem:supersolKg}, we obtain the following estimate.

\begin{proposition}\label{prop:TKg}
For any $\beta > 0$, we have
\[
\frac{1}{2}\, \mathcal{S}_{n,\beta}(\hat{g}) \leq \overline{T}_{n,\beta}(K_g) \leq \mathcal{S}_{n,\beta}(\hat{g}) .
\]
\end{proposition}

\begin{proof}
Write $T := T_{n,\beta}$ and $\overline{T} := \overline{T}_{n,\beta}$.
Fix any integers $J \geq J' \geq 1$, put $F := \{ \min I_w \mid w \in \{0,1\}^J \}$, which is a finite subset of $K_g$, and put $F_w := F \cap I_w$ for any word $w$ of length at most $J$.
Since $K_g \cap I_{w'}$ is the image of $K_g \cap I_w$ under a translation for any words $w$ and $w'$ of the same length, the subsets $F_w$ satisfy the assumptions in Lemma~\ref{lem:Tlower}.
For any $j \in \{0, \ldots, J-1\}$ and any $w \in \{0,1\}^j$, we have $\min F_w = \min I_w$ and $\max F_w = \max I_w - \hat{g}_J$, and so $\mathrm{diam}(F_w) = \hat{g}_j - \hat{g}_J$.
By Lemma~\ref{lem:Tlower}, we obtain that
\[
\overline{T}(K_g) \geq T(F) \geq \frac{1}{2} \sum_{j=0}^{J-1} 2^{\frac{j}{n}} (\hat{g}_j - \hat{g}_J)^{\frac{1}{\beta}} \geq \frac{1}{2} \sum_{j=0}^{J'-1} 2^{\frac{j}{n}} (\hat{g}_j - \hat{g}_J)^{\frac{1}{\beta}} .
\]
Since $J \geq J'$ is chosen arbitrarily and $\lim_{J \to \infty} \hat{g}_J = 0$, we have $\overline{T}(K_g) \geq \frac{1}{2} \sum_{j=0}^{J'-1} 2^{j/n}\, \hat{g}_j^{1/\beta}$.
Since $J' \geq 1$ is chosen arbitrarily, the first inequality holds.

If $\mathcal{S}_{n,\beta}(\hat{g}) = \infty$, then the second inequality holds.
Suppose that $\mathcal{S}_{n,\beta}(\hat{g}) < \infty$, and let $\tau$ be the supersolution in Lemma~\ref{lem:supersolKg}.

\begin{claim}\label{claim:TKg}
For any finite subset $B \subsetneq K_g$ and any $w \in \{0,1\}^*$ with $B \subseteq I_w$, we have $T(B) \leq \tau(w)$.
\end{claim}

\begin{proof}[Proof of Claim~\ref{claim:TKg}]
We show the assertion by induction on the number of the points of $B$.
If $B$ has at most one point, then $T(B) = 0$, and the assertion holds.
Suppose that $B$ has at least two points.
Since $\mathrm{diam}(B) > 0$ and $\lim_{j \to \infty} \hat{g}_j = 0$, there is a word $v$ of maximal length such that $w$ is a prefix of $v$ and $B \subseteq I_v$.
Then the subsets $B^- := B \cap I_{v0}$ and $B^+ := B \cap I_{v1}$ are non-empty with $B = B^- \sqcup B^+$ and $\max B^- < \min B^+$.
Since $\mathrm{diam}(B)^{1/\beta} \leq \hat{g}_{\vert v\vert}^{1/\beta} = \delta_v$ by Lemma~\ref{lem:supersolKg}~(1), by the definition of $T(B)$ and the inductive hypothesis, we have
\[
T(B) \leq \mathrm{diam}(B)^{\frac{1}{\beta}} + \bigl( T(B^-)^n + T(B^+)^n \bigr)^{\frac{1}{n}} \leq \delta_v + \bigl( \tau(v0)^n + \tau(v1)^n \bigr)^{\frac{1}{n}} = \tau(v) .
\]
Since $\tau$ is a supersolution, we have $\tau(u0) \leq \tau(u)$ and $\tau(u1) \leq \tau(u)$ for any word $u$, and so $\tau(v) \leq \tau(w)$.
\end{proof}

By Claim~\ref{claim:TKg} for the empty word $w$ and Lemma~\ref{lem:supersolKg}~(3), we have $T(F) \leq \tau_\emptyset = \mathcal{S}_{n,\beta}(\hat{g})$ for any finite subset $F \subsetneq K_g$, and so the second inequality holds.
\end{proof}

By Proposition~\ref{prop:TKg}, the condition (2) in Theorem~\ref{thm:mapchar} for $A = K_g$ holds if and only if $g$ is strongly $(n,\beta)$-summable.

We now prove Theorem~\ref{thm:nec}, where the statement (1) follows from Theorem~\ref{thm:mapchar}, Corollary~\ref{prop:embed}, and Proposition~\ref{prop:TKg}, and the statement (2) follows from the statement (1), Theorem~\ref{thm:suff}, and Lemmas~\ref{lem:pieces} and \ref{lem:reduce}.

\begin{proof}[Proof of Theorem~\ref{thm:nec}]
Fix any $\beta \geq 1$.
If $\mathcal{S}_{n,\beta}(\hat{g}) < \infty$, then the condition (b) of the statement (1) holds by Corollary~\ref{prop:embed}, because any continuous map on the compact subset $K_g$ is bounded.
Conversely, suppose that there is a bounded inversely $\beta$-H\"older map $e \colon K_g \to \R^n$.
If $\beta < n$, then $\mathcal{S}_{n,\beta}(\hat{g}) < \infty$ by Lemma~\ref{lem:series}~(2).
Suppose that $\beta \geq n$, and so $\beta > 1$.
By Theorem~\ref{thm:mapchar} for $A = K_g$, we have $\overline{T}_{n,\beta}(K_g) < \infty$, and so $\mathcal{S}_{n,\beta}(\hat{g}) \leq 2\, \overline{T}_{n,\beta}(K_g) < \infty$ by Proposition~\ref{prop:TKg}.
Therefore, the statement (1) holds.

If $\mathcal{S}_{n,k+\kappa}(\hat{g}) < \infty$, then the condition (c) in the statement (2) holds by Theorem~\ref{thm:suff}, and the condition (c) implies the condition (b).
Therefore, it suffices to show that the condition (b) implies the condition (a).
Let $f \colon M \to \R$ be a $C^{k,\kappa}$ function with $K_g \subseteq f(\mathrm{Crit}(f))$.
By Lemmas~\ref{lem:pieces} and \ref{lem:reduce}, there is a bounded inversely $(k+\kappa)$-H\"older map $e \colon K_g \to \R^n$.
Since $k + \kappa \geq 1$, by the statement (1) for the number $k + \kappa$, we have $\mathcal{S}_{n,k+\kappa}(\hat{g}) < \infty$.
Therefore, the statement (2) holds.
\end{proof}

We now prove Proposition~\ref{prop:zygmund}, where the implication from (1) to (2) follows from Theorem~\ref{thm:suff}, and the implication from (4) to (1) follows from Lemmas~\ref{lem:piecesZ} and \ref{lem:reduce} and Theorem~\ref{thm:nec}~(1).

\begin{proof}[Proof of Proposition~\ref{prop:zygmund}]
By Theorem~\ref{thm:suff} for the integer $k+1$, the number $\kappa = 0$, and $M = \R^n$, the condition (1) implies the condition (2).
Since any $C^{k+1}$ function is of class $C^{k,1}$ and any function on $\R^n$ of class $C^{k,1}$ is of class $C^{k,Z}$, the condition (2) implies the condition (3), and the condition (3) implies the condition (4).

Suppose that there is a $C^{k,Z}$ function $f \colon \R^n \to \R$ with $K_g \subseteq f(\mathrm{Crit}(f))$.
Put $\beta := k+1$.
By Lemma~\ref{lem:piecesZ} and by Lemma~\ref{lem:reduce} for the empty subset as the countable subset of $\R$ and for the restrictions $F_i := f\vert_{B_i}$, there is a bounded inversely $\beta$-H\"older map $e \colon K_g \to \R^n$.
By Theorem~\ref{thm:nec}~(1), the condition (1) holds.
\end{proof}

For any $n \in \mathbb{Z}_{\geq 1}$, the existence of the functions is equivalent to the existence of the bounded inversely $(k+\kappa)$-H\"older maps as follows; for $n \geq 2$, this equivalence is contained in Theorem~\ref{thm:nec}.

\begin{corollary}\label{cor:dictionary}
The following three conditions are equivalent:
\begin{enumerate}
\item There is a $C^{k,\kappa}$ function $f \colon M \to \R$ with $K_g \subseteq f(\mathrm{Crit}(f))$.
\item There is a compactly supported $C^{k,\kappa}$ function $f \colon M \to \R$ such that $f(\mathrm{Crit}(f)) = K_g$.
\item There is a bounded inversely $(k+\kappa)$-H\"older map $e \colon K_g \to \R^n$.
\end{enumerate}
\end{corollary}

\begin{proof}
Put $\beta := k + \kappa$.
The condition (2) implies the condition (1), and, by Lemmas~\ref{lem:pieces} and \ref{lem:reduce}, the condition (1) implies the condition (3).

Suppose that the condition (3) holds.
If $n \geq 2$, then, by Theorem~\ref{thm:nec}~(1), we have $\mathcal{S}_{n,\beta}(\hat{g}) < \infty$, and so the condition (2) holds by Theorem~\ref{thm:suff}.
Suppose that $n = 1$.
By Corollary~\ref{cor:bm}, we have $\mathcal{S}_{1,\beta}(g) < \infty$.
Since the bounded connected components of $\R - K_g$ are $2^j$ open intervals of length $g_j$ for any $j \in \mathbb{Z}_{\geq 0}$, we have $\sum_U \vert U\vert^{1/\beta} = \sum_{j \geq 0} 2^j g_j^{1/\beta} = \mathcal{S}_{1,\beta}(g) < \infty$, where $U$ runs over the bounded connected components of $\R - K_g$.
Since $K_g$ is a non-empty compact subset of Lebesgue measure zero (Lemma~\ref{lem:Kg}~(4)) with $\min K_g = 0$, by Proposition~\ref{prop:sum} for $A_0 = K_g$, there is a $C^{k,\kappa}$ function $f \colon M \to \R$ such that the closure of $\{ x \in M \mid f(x) \neq 0 \}$ is compact and that $f(\mathrm{Crit}(f)) = K_g$.
Therefore, the condition (2) holds.
\end{proof}

\section{Sets of critical values on manifolds}\label{sec:tree}

In this section, we prove the results in Table~\ref{tab:critical}.

\subsection{Finite subsets of Euclidean spaces}\label{nec:sec:chain}

In this subsection, we estimate the radii of the balls which contain finite subsets of $\R^n$ with separated points; the estimate is used for countable compact subsets of $\R$ in Section~\ref{sec:tree:compact}.
For $\beta = n$, the numbers $T_{n,n}$ of the subsets whose points are separated have the following lower bound, in which the equality holds for the subsets of two points with distance $\varepsilon$.

\begin{lemma}\label{lem:Tlog}
For any $\varepsilon > 0$, any $N \in \mathbb{Z}_{\geq 1}$, and any subset $B \subsetneq \R$ of $N$ points with $\vert t - t'\vert \geq \varepsilon$ for any $t \neq t' \in B$, we have
\[
T_{n,n}(B)^n \geq \frac{\varepsilon}{2}\, N\, (\log_2 N)^n .
\]
\end{lemma}

\begin{proof}
Write $T := T_{n,n}$, and put $\phi(x) := x (\log_2 x)^n$ for any $x \in [1,\infty)$.
Since the derivative $\phi'(x) = (\log_2 x)^n + n (\log_2 x)^{n-1}/\log 2$ is non-decreasing on $[1,\infty)$, the function $\phi$ is convex.
We show the assertion by induction on $N$.
If $N = 1$, then both sides are zero.
Suppose that $N \geq 2$ and that the assertion holds for the subsets of less than $N$ points.
There are subsets $B^-$ and $B^+$ which attain the minimum in the definition of $T(B)$.
Denote by $a \geq 1$ and $b \geq 1$ the numbers of the points of $B^-$ and $B^+$.
Then we have $a + b = N$.
Put $L := \log_2 N \geq 1$.
By the inductive hypothesis and the convexity of $\phi$, we have
\[
T(B^-)^n + T(B^+)^n \geq \frac{\varepsilon}{2} \bigl( \phi(a) + \phi(b) \bigr) \geq \varepsilon\, \phi\Bigl( \frac{N}{2} \Bigr) = \frac{\varepsilon N}{2}\, (L - 1)^n .
\]
Since $\mathrm{diam}(B) \geq (N-1)\, \varepsilon \geq \varepsilon N/2$, we obtain that
\[
T(B) = \mathrm{diam}(B)^{\frac{1}{n}} + \bigl( T(B^-)^n + T(B^+)^n \bigr)^{\frac{1}{n}} \geq \Bigl( \frac{\varepsilon N}{2} \Bigr)^{\frac{1}{n}} + \Bigl( \frac{\varepsilon N}{2} \Bigr)^{\frac{1}{n}} (L - 1) = \Bigl( \frac{\varepsilon N}{2} \Bigr)^{\frac{1}{n}} L ,
\]
and so the assertion holds for $B$.
\end{proof}

For $\beta = n$, Proposition~\ref{prop:Tnec} gives the following statement on finite subsets of $\R^n$.

\begin{corollary}\label{cor:chain}
For any $n \in \mathbb{Z}_{\geq 2}$, there are numbers $\zeta_1, \zeta_2 > 0$ depending only on $n$ such that the following statements hold for $c := 3^{1/n - 1}/2$:
\begin{enumerate}
\item For any $J \in \mathbb{Z}_{\geq 1}$, any integer $N \geq 2^J$, and any points $y_1, \ldots, y_N \in \R^n$ with $\vert y_a - y_b\vert \geq \vert a - b\vert^{1/n}$ for any $a, b \in \{1, \ldots, N\}$, we have
\[
\Leb\Bigl( \bigcup_{a=1}^{N} B_{c \min\{a - 1, N - a\}^{1/n}}(y_a) \Bigr) \geq \zeta_1\, 2^J (J-1)^n.
\]
\item For any $N \in \mathbb{Z}_{\geq 2}$, the infimum $R(N)$ of the radii of the closed balls in $\R^n$ which contain $N$ points $y_1, \ldots, y_N$ with $\vert y_a - y_b\vert \geq \vert a - b\vert^{1/n}$ for any $a, b \in \{1, \ldots, N\}$ satisfies
\[
\zeta_1\, N^{\frac{1}{n}} \log N \leq R(N) \leq \zeta_2\, N^{\frac{1}{n}} \log N.
\]
\end{enumerate}
\end{corollary}

\begin{proof}
Let $\lambda_0 > 0$ be the number in Proposition~\ref{prop:Tnec} for $\beta = n$, and put
\[
\zeta_0 := \min \Bigl\{ \frac{1}{8} \Bigl( \frac{\lambda_0}{3} \Bigr)^n,\ \frac{\omega_n c^n}{2^{n+3}} \Bigr\} .
\]
We show the statement (1) for the number $\zeta_0$ in place of $\zeta_1$.
Fix any $J$, $N$, and $y_1, \ldots, y_N$ as in the statement (1), and denote by $\mathcal{B}$ the union in the statement (1).
If $J = 1$, then the assertion holds.
If $J \in \{2,3\}$, then $N \geq 4$ and $\mathcal{B}$ contains the ball $B_c(y_2)$, and so $\Leb(\mathcal{B}) \geq \omega_n c^n \geq \zeta_0\, 2^J (J-1)^n$.
Suppose that $J \geq 4$.
Put $A := \{1, \ldots, N\}$, and let $e \colon A \to \R^n$ be the map defined by $e(a) := y_a$, which satisfies $\vert a - b\vert \leq \vert e(a) - e(b)\vert^n$ for any $a, b \in A$.
Since $\mathrm{dist}(a, \R - (1,N)) = \min\{a - 1, N - a\}$ for any $a \in A$, we have $\mathcal{B} = C_A((1,N)) \cup \{y_1, y_N\}$ for $\beta = n$ and the subset $C_A((1,N))$ in Section~\ref{nec:sec:C}, and so $\Leb(\mathcal{B}) = \Leb(C_A((1,N)))$.
Put $d := (N-1)/2$ and $J' := (1 + d/2,\ N - d/2)$, which is an open interval of length $d$ with $J'^{d/2} = (1,N)$.
Since $N \geq 2^J$ and $J \geq 4$, the interval $J'$ contains at least $d - 1 \geq 2^{J-2}$ integers, and so the subset $A \cap J'$ has at least $2^{J-2}$ points, any two distinct points of which have distance at least $1$.
By Proposition~\ref{prop:Tnec} for $B := A$ and the interval $J'$ and by Lemma~\ref{lem:Tlog} for $\varepsilon := 1$, since the function $x \mapsto x (\log_2 x)^n$ on $[1,\infty)$ is non-decreasing, we obtain that
\[
\Leb(\mathcal{B})^{\frac{1}{n}} \geq \lambda_0\, T_{n,n}(A \cap J') \geq \lambda_0\, \bigl( 2^{J-3} \bigr)^{\frac{1}{n}} (J-2) \geq \frac{\lambda_0}{2}\, (J-2)\, 2^{\frac{J-3}{n}} .
\]
Since $J - 2 \geq \frac{2}{3} (J-1)$, we have $\Leb(\mathcal{B}) \geq (\lambda_0/3)^n\, 2^{J-3} (J-1)^n \geq \zeta_0\, 2^J (J-1)^n$.

\begin{claim}\label{claim:chain:lower}
There is a number $\zeta_1 \in (0,\zeta_0]$ depending only on $n$ with $R(N) \geq \zeta_1 N^{1/n} \log N$ for any $N \in \mathbb{Z}_{\geq 2}$.
\end{claim}

\begin{proof}[Proof of Claim~\ref{claim:chain:lower}]
Put $\theta := (\zeta_0/(2 \omega_n))^{1/n}$.
There is an integer $N_0 \geq 2$ depending only on $n$ with $(\theta/2) \log_2 N_0 \geq 2 \theta + c$.
Put
\[
\zeta_1 := \min \Bigl\{ \zeta_0,\ \frac{\theta}{2},\ \frac{1}{4 \log N_0} \Bigr\}
\]
which depends only on $n$.
Fix any $N \in \mathbb{Z}_{\geq 2}$.
Then there is an integer $J \geq 1$ with $2^J \leq N < 2^{J+1}$.
Let $y_1, \ldots, y_N$ be points as in the statement (2) which are contained in a closed ball of radius $R$.
Then the union in the statement (1) is contained in a ball of radius $R + c N^{1/n}$, and so, since $2^J > N/2$, we have
\[
\omega_n \bigl( R + c N^{\frac{1}{n}} \bigr)^n \geq \zeta_0\, 2^J (J-1)^n \geq \frac{\zeta_0}{2}\, N (J-1)^n .
\]
Since $J - 1 \geq \log_2 N - 2$, we obtain that
\[
R \geq \bigl( \theta\, (J - 1) - c \bigr) N^{\frac{1}{n}} \geq \bigl( \theta \log_2 N - 2 \theta - c \bigr) N^{\frac{1}{n}} .
\]
If $N \geq N_0$, then $R \geq (\theta/2) N^{1/n} \log_2 N \geq \zeta_1 N^{1/n} \log N$.
If $N < N_0$, then, since $2R \geq \vert y_1 - y_N\vert \geq (N-1)^{1/n} \geq (N/2)^{1/n} \geq N^{1/n}/2$, we have $R \geq N^{1/n}/4 \geq \zeta_1 N^{1/n} \log N$.
Since the points $y_1, \ldots, y_N$ and the closed ball are chosen arbitrarily, the assertion holds.
\end{proof}

Since $\zeta_1 \leq \zeta_0$, the statement (1) holds for the number $\zeta_1$.

\begin{claim}\label{claim:chain:upper}
The number $\zeta_2 := 8/\log 2$ satisfies $R(N) \leq \zeta_2 N^{1/n} \log N$ for any $N \in \mathbb{Z}_{\geq 2}$.
\end{claim}

\begin{proof}[Proof of Claim~\ref{claim:chain:upper}]
Fix any $N \in \mathbb{Z}_{\geq 2}$.
Then there is an integer $J \geq 1$ with $2^{J-1} < N \leq 2^J$.
Fix any gap-length sequence $g$, and put $\delta_j := 2^{(J-j)/n}$ for any $j \in \{0, \ldots, J-1\}$ and $\delta_j := 2^{-j}$ for any integer $j \geq J$.
Since $n \geq 2$, we have $\sum_{j \geq 0} 2^{j/n} \delta_j \leq J\, 2^{J/n} + \sum_{j \geq 0} 2^{-j/2} \leq J\, 2^{J/n} + 4$.
Let $e \colon K_g \to \R^n$ be a map as in Lemma~\ref{lem:place} for the numbers $\delta_j$.
For any $a \in \{1, \ldots, N\}$, fix a point $t_a$ of $K_g \cap I_w$ for the $a$-th word $w$ of length $J$ in the order of the intervals $I_w$ in $\R$, and put $y_a := e(t_a)$.
For any $a < b$ in $\{1, \ldots, N\}$, there are an integer $j \in \{0, \ldots, J-1\}$ and a word $w \in \{0,1\}^j$ with $t_a \in I_{w0}$ and $t_b \in I_{w1}$, and, since $I_w$ contains $2^{J-j}$ intervals of the $J$-th step, we have $b - a < 2^{J-j}$, and so $\vert y_a - y_b\vert \geq \delta_j = 2^{(J-j)/n} > (b - a)^{1/n}$.
Since the points $y_a$ are contained in a closed ball of radius $J\, 2^{J/n} + 4$, and since $2^J < 2N$, $J \leq 2 \log_2 N$, and $N^{1/n} \log_2 N \geq 1$, we have
\[
R(N) \leq J\, 2^{\frac{J}{n}} + 4 \leq 2 \log_2 N \cdot (2N)^{\frac{1}{n}} + 4 \leq 8 N^{\frac{1}{n}} \log_2 N
\]
and so the assertion holds.
\end{proof}

By Claims~\ref{claim:chain:lower} and \ref{claim:chain:upper}, the statement (2) holds.
\end{proof}

\subsection{Compact manifolds}\label{sec:tree:compact}

For compact manifolds, the decomposition in Lemma~\ref{thm:norton} is not necessary (Theorem~\ref{thm:compact}).
In the proof of Theorem~\ref{thm:compact} for $k + \kappa \leq 3$, we use the following bounds for two critical points, where $\|\cdot\|$ denotes the operator norms.

\begin{lemma}\label{lem:twopoints}
Let $U \subseteq \R^n$ be an open subset, $x, y \in U$ points such that the segment $[x,y]$ between $x$ and $y$ is contained in $U$, $\lambda \in (0,1]$, and $E \geq 0$.
Then the following statements hold for any $C^1$ function $F \colon U \to \R$ with $x, y \in \mathrm{Crit}(F)$:
\begin{enumerate}
\item If $\|DF(z) - DF(z')\| \leq E\,\vert z - z'\vert^{\lambda}$ for any $z, z' \in [x,y]$, then $\vert F(x) - F(y)\vert \leq E\,\vert x - y\vert^{1+\lambda}$.
\item If $F$ is $C^2$ and $\|D^2F(z) - D^2F(z')\| \leq E\,\vert z - z'\vert^{\lambda}$ for any $z, z' \in [x,y]$, then $\vert F(x) - F(y)\vert \leq E\,\vert x - y\vert^{2+\lambda}$.
\end{enumerate}
\end{lemma}

\begin{proof}
Put $v := y - x$, and let $h \colon [0,1] \to \R$ be the function defined by $h(s) := F(x + sv)$.
Since $x, y \in \mathrm{Crit}(F)$, we have $h'(0) = h'(1) = 0$ and $F(y) - F(x) = \int_0^1 h'(s)\, ds$.

Suppose that the assumption in the statement (1) holds.
For any $s \in [0,1]$, we have $\vert h'(s)\vert = \vert(DF(x + sv) - DF(x))\,v\vert \leq E\, s^{\lambda}\, \vert v\vert^{1+\lambda} \leq E\,\vert v\vert^{1+\lambda}$, which implies the statement (1).

Suppose that the assumption in the statement (2) holds.
Since $h'(0) = h'(1) = 0$ and $\int_0^1 (s - \frac{1}{2})\, ds = 0$, by integration by parts, we have
\[
\int_0^1 h'(s)\, ds = - \int_0^1 \Bigl(s - \frac{1}{2}\Bigr) h''(s)\, ds = - \int_0^1 \Bigl(s - \frac{1}{2}\Bigr) \Bigl(h''(s) - h''\Bigl(\frac{1}{2}\Bigr)\Bigr)\, ds .
\]
Since $h''(s) = D^2F(x + sv)(v,v)$, we have $\vert h''(s) - h''(\frac{1}{2})\vert \leq E\,\vert v\vert^{2+\lambda}\,\vert s - \frac{1}{2}\vert^{\lambda} \leq E\,\vert v\vert^{2+\lambda}$ for any $s \in [0,1]$, and so $\vert F(y) - F(x)\vert \leq E\,\vert v\vert^{2+\lambda} \int_0^1 \vert s - \frac{1}{2}\vert\, ds \leq E\,\vert v\vert^{2+\lambda}$, which implies the statement (2).
\end{proof}

\begin{theorem}\label{thm:compact}
For any compact $n$-dimensional $C^\infty$ manifold $M$, any $C^{k,\kappa}$ function $f \colon M \to \R$, and any non-empty subset $A \subseteq f(\mathrm{Crit}(f))$, there is a bounded inversely $(k+\kappa)$-H\"older map $e \colon A \to \R^n$.
\end{theorem}

\begin{proof}
Put $\beta := k + \kappa$.
By the definition of the $C^{k,\kappa}$ functions on $M$ and since $M$ is compact, there are an integer $p \geq 1$, charts $\varphi_c \colon W_c \to \R^n$ of $M$, $C^{k,\kappa}$ functions $G_c \colon U_c \to \R$ on open balls $U_c \subsetneq \R^n$, and compact subsets $D_c \subseteq U_c \cap \varphi_c(W_c)$ for any $c \in \{1, \ldots, p\}$ such that $G_c = f \circ \varphi_c^{-1}$ on $U_c \cap \varphi_c(W_c)$ for any $c \in \{1, \ldots, p\}$ and that $M = \bigcup_{c=1}^{p} \varphi_c^{-1}(D_c)$.
As in the proof of Lemma~\ref{lem:pieces}, for any $c \in \{1, \ldots, p\}$, the points of $\varphi_c(\mathrm{Crit}(f) \cap W_c) \cap D_c$ are critical points of $G_c$.

\begin{claim}\label{claim:compact}
For any $c \in \{1, \ldots, p\}$, there are an integer $N_c \geq 1$, subsets $Z_{c,1}, \ldots, Z_{c,N_c}$ with $D_c \cap \mathrm{Crit}(G_c) = \bigcup_{r=1}^{N_c} Z_{c,r}$, and a number $E_c \geq 0$ with $\vert G_c(x) - G_c(y)\vert \leq E_c\,\vert x - y\vert^{\beta}$ for any $r \in \{1, \ldots, N_c\}$ and any $x, y \in Z_{c,r}$.
\end{claim}

\begin{proof}[Proof of Claim~\ref{claim:compact}]
Fix any $c \in \{1, \ldots, p\}$.
Suppose that $k + \kappa \leq 3$.
We show the assertion for $N_c := 1$ and $Z_{c,1} := D_c \cap \mathrm{Crit}(G_c)$.
Denote by $\widehat{D}_c$ the convex hull of $D_c$, which is a compact convex subset of the open ball $U_c$ and contains the segment between any two points of $D_c$.
Suppose that $(k,\kappa) = (1,0)$.
Then the assertion holds for $E_c := \max_{z \in \widehat{D}_c} \|DG_c(z)\|$.
Suppose that $\kappa > 0$.
Then $k \in \{1,2\}$, and, since $\widehat{D}_c$ is compact and convex, the $k$-th derivative of $G_c$ is $\kappa$-H\"older continuous on $\widehat{D}_c$.
Therefore, the assertion follows from the statement (1) of Lemma~\ref{lem:twopoints} for $\lambda = \kappa$ if $k = 1$, and from the statement (2) for $\lambda = \kappa$ if $k = 2$.
Suppose that $\kappa = 0$ and $k \in \{2,3\}$.
Since $G_c$ is $C^k$ and $\widehat{D}_c$ is compact and convex, the derivative of order $k-1$ of $G_c$ is Lipschitz continuous on $\widehat{D}_c$.
Therefore, the assertion follows from the statement (1) of Lemma~\ref{lem:twopoints} for $\lambda = 1$ if $k = 2$, and from the statement (2) for $\lambda = 1$ if $k = 3$.

Suppose that $k + \kappa > 3$.
Since $D_c$ is a compact subset of the open ball $U_c$, there is an open ball $U'_c$ with $D_c \subsetneq U'_c$ whose closure is contained in $U_c$.
If $\kappa > 0$, then put $k' := k$ and $\kappa' := \kappa$, and, if $\kappa = 0$, then put $k' := k - 1$ and $\kappa' := 1$.
Since the closure of $U'_c$ is a compact convex subset of $U_c$, there is a number $E \geq 0$ with $\|D^{k'}G_c(z) - D^{k'}G_c(z')\| \leq E\,\vert z - z'\vert^{\kappa'}$ for any $z, z' \in U'_c$.
By Theorem~\ref{thm:uniform} for $k'$, $\kappa'$, and the restriction of $G_c$ to $U'_c$, there are subsets $Z_1, \ldots, Z_N$ with $U'_c \cap \mathrm{Crit}(G_c) = \bigcup_{r=1}^{N} Z_r$ and a number $c_* > 0$ with $\vert G_c(x) - G_c(y)\vert \leq c_* E\,\vert x - y\vert^{\beta}$ for any $r \in \{1, \ldots, N\}$ and any $x, y \in Z_r$, and so the assertion holds for $N_c := N$, $Z_{c,r} := Z_r \cap D_c$, and $E_c := c_* E$.
\end{proof}

Fix points $u_{c,r} \in \R^n$ for the pairs $(c,r)$ with $c \in \{1, \ldots, p\}$ and $r \in \{1, \ldots, N_c\}$ such that the distance between $D_c + u_{c,r}$ and $D_{c'} + u_{c',r'}$ is at least $1$ for any $(c,r) \neq (c',r')$.
For any $t \in A$, fix a point $x(t) \in \mathrm{Crit}(f)$ with $f(x(t)) = t$, an integer $c(t) \in \{1, \ldots, p\}$ with $x(t) \in \varphi_{c(t)}^{-1}(D_{c(t)})$, and an integer $r(t) \in \{1, \ldots, N_{c(t)}\}$ with $\varphi_{c(t)}(x(t)) \in Z_{c(t),r(t)}$, and put $e(t) := \varphi_{c(t)}(x(t)) + u_{c(t),r(t)}$.
The image of the map $e \colon A \to \R^n$ is contained in the bounded subset $\bigcup_{c=1}^{p} \bigcup_{r=1}^{N_c} (D_c + u_{c,r})$.
Fix any $t, t' \in A$.
Suppose that $(c(t),r(t)) = (c(t'),r(t'))$, and put $c := c(t)$ and $r := r(t)$.
Since $\varphi_c(x(t))$ and $\varphi_c(x(t'))$ are points of $Z_{c,r}$ at which the values of $G_c$ are $t$ and $t'$, by Claim~\ref{claim:compact}, we have $\vert t - t'\vert \leq E_c\,\vert e(t) - e(t')\vert^{\beta}$.
Suppose that $(c(t),r(t)) \neq (c(t'),r(t'))$.
Then $\vert e(t) - e(t')\vert \geq 1$, and so $\vert t - t'\vert \leq \mathrm{diam}\, f(M) \leq \mathrm{diam}\, f(M)\,\vert e(t) - e(t')\vert^{\beta}$.
Therefore, the bounded map $e$ is inversely $\beta$-H\"older with constant $\max \{E_1, \ldots, E_p, \mathrm{diam}\, f(M), 1\}$.
\end{proof}

By Theorem~\ref{thm:compact} and Corollary~\ref{cor:chain}~(2), we obtain the following countable compact subset, which has Lebesgue measure zero.

\begin{corollary}\label{cor:countable}
Let $n \in \mathbb{Z}_{\geq 2}$, put $N_i := 2^{2^i}$ for any $i \in \mathbb{Z}_{\geq 1}$, and let
\[
A := \{0\} \cup \bigcup_{i \in \mathbb{Z}_{\geq 1}} \Bigl\{ 2^{-i} \Bigl(1 + \frac{l}{N_i}\Bigr) \Bigm\vert l \in \{0, \ldots, N_i - 1\} \Bigr\} .
\]
Then $A$ is a countable compact subset of $\R$ which is not contained in the set of the critical values of any $C^n$ function on any compact $n$-dimensional $C^\infty$ manifold.
\end{corollary}

\begin{proof}
For any $i \in \mathbb{Z}_{\geq 1}$, the $N_i$ points $2^{-i}(1 + l/N_i)$ belong to $[2^{-i}, 2^{-i+1})$, and so $A$ is a countable compact subset.
Assume that there are a compact $n$-dimensional $C^\infty$ manifold $M$ and a $C^n$ function $f \colon M \to \R$ with $A \subseteq f(\mathrm{Crit}(f))$.
By Theorem~\ref{thm:compact} for $k = n$ and $\kappa = 0$, there is an inversely $n$-H\"older map $e \colon A \to \R^n$ with some constant $C > 0$ whose image is contained in a closed ball of some radius $R > 0$.
Fix any $i \in \mathbb{Z}_{\geq 1}$, and put $t_a := 2^{-i}(1 + (a-1)/N_i)$ and $y_a := (C\, 2^{i} N_i)^{1/n}\, e(t_a)$ for any $a \in \{1, \ldots, N_i\}$.
For any $a, b \in \{1, \ldots, N_i\}$, since $\vert t_a - t_b\vert = 2^{-i}\,\vert a - b\vert/N_i$, we have
\[
\vert y_a - y_b\vert^n = C\, 2^i N_i\, \vert e(t_a) - e(t_b)\vert^n \geq 2^i N_i\, \vert t_a - t_b\vert = \vert a - b\vert .
\]
Since the points $y_1, \ldots, y_{N_i}$ are contained in a closed ball of radius $(C\, 2^{i} N_i)^{1/n} R$, by Corollary~\ref{cor:chain}~(2), we have $\zeta_1 N_i^{1/n} \log N_i \leq (C\, 2^{i} N_i)^{1/n} R$, and so
\[
R \geq \frac{\zeta_1 \log N_i}{C^{\frac{1}{n}}\, 2^{\frac{i}{n}}} = \frac{\zeta_1 \log 2}{C^{\frac{1}{n}}}\; 2^{i(1 - \frac{1}{n})} .
\]
Since $i \in \mathbb{Z}_{\geq 1}$ is chosen arbitrarily and $n \geq 2$, this is a contradiction.
\end{proof}

For $k + \kappa > n$, the $n/(k+\kappa)$-spread of the subset in Corollary~\ref{cor:countable} is infinite.
The following countable compact subset has finite spread.

\begin{corollary}\label{cor:countablespread}
For any $n \in \mathbb{Z}_{\geq 2}$, if $k + \kappa > n$, then there is a countable compact subset $A \subsetneq \R$ with finite $n/(k+\kappa)$-spread which is not contained in the set of the critical values of any $C^{k,\kappa}$ function on any compact $n$-dimensional $C^\infty$ manifold.
\end{corollary}

\begin{proof}
Put $\beta := k + \kappa$ and $\nu := \beta/n - 1 > 0$.
Since $\sum_{j \geq 0} 2^{-j\nu} (j+1)^{-\beta} < \infty$, there is a number $a > 0$ with $a \sum_{j \geq 0} 2^{-j\nu} (j+1)^{-\beta} \leq 1/2$.
Put $\xi_j := (j+1)^{-1}$ for any $j \in \mathbb{Z}_{\geq 0}$, and let $g$ be the gap-length sequence defined by $(\beta,a,\xi)$ (Definition~\ref{def:family}), where $g_j = a\, 2^{-j\beta/n} (j+1)^{-\beta}$ for any $j \in \mathbb{Z}_{\geq 0}$.
Put $c := (1 - 2^{-\nu})^{-1}$.
For any $j \in \mathbb{Z}_{\geq 0}$, we have
\[
g_j \leq \hat{g}_j = \sum_{l \geq 0} 2^{l} g_{j+l} \leq \sum_{l \geq 0} 2^{l}\, 2^{-\frac{l\beta}{n}}\, g_j = c\, g_j .
\]
For any $J \in \mathbb{Z}_{\geq 1}$, put $F_J := \{ \min I_w \mid w \in \{0,1\}^J \} \subsetneq K_g$.

\begin{claim}\label{claim:cs:T}
We have $\lim_{J \to \infty} T_{n,\beta}(F_J) = \infty$.
\end{claim}

\begin{proof}[Proof of Claim~\ref{claim:cs:T}]
Fix any $J \in \mathbb{Z}_{\geq 1}$.
As in the proof of Proposition~\ref{prop:TKg}, the subsets $F_J \cap I_w$ for the words $w$ of length at most $J$ satisfy the assumptions in Lemma~\ref{lem:Tlower}, and, by Lemma~\ref{lem:Kg}~(1), we have $\mathrm{diam}(F_J \cap I_w) = \hat{g}_j - \hat{g}_J \geq \hat{g}_j/2 \geq g_j/2$ for any $j \in \{0, \ldots, J-1\}$ and any $w \in \{0,1\}^j$.
By Lemma~\ref{lem:Tlower}, we obtain that
\[
T_{n,\beta}(F_J) \geq \frac{1}{2} \sum_{j=0}^{J-1} 2^{\frac{j}{n}} \Bigl( \frac{g_j}{2} \Bigr)^{\frac{1}{\beta}} = \frac{1}{2} \Bigl( \frac{a}{2} \Bigr)^{\frac{1}{\beta}} \sum_{j=0}^{J-1} \frac{1}{j+1} .
\]
Since $J \in \mathbb{Z}_{\geq 1}$ is chosen arbitrarily and $\sum_{j \geq 0} 1/(j+1) = \infty$, the assertion holds.
\end{proof}

\begin{claim}\label{claim:cs:V}
There is a number $V > 0$ such that the sum of the $n/\beta$-th powers of the lengths of the bounded connected components of $\R - F_J$ is at most $V$ for any $J \in \mathbb{Z}_{\geq 1}$.
\end{claim}

\begin{proof}[Proof of Claim~\ref{claim:cs:V}]
Fix any $J \in \mathbb{Z}_{\geq 1}$.
For any two consecutive points $t_0 < t_1$ of $F_J$, there are an integer $j \in \{0, \ldots, J-1\}$ and a word $w \in \{0,1\}^j$ with $t_0 \in I_{w0}$ and $t_1 \in I_{w1}$, and we have $t_1 - t_0 \leq \hat{g}_j$ by Lemma~\ref{lem:Kg}~(3).
Since $t_0 = \max (F_J \cap I_{w0})$ and $t_1 = \min (F_J \cap I_{w1})$, the word $w$ determines the points $t_0$ and $t_1$.
Therefore, the sum in the assertion is at most
\[
\sum_{j \geq 0} 2^j\, \hat{g}_j^{\frac{n}{\beta}} \leq c^{\frac{n}{\beta}} \sum_{j \geq 0} 2^j\, g_j^{\frac{n}{\beta}} = (ca)^{\frac{n}{\beta}} \sum_{j \geq 0} (j+1)^{-n}
\]
by Lemma~\ref{lem:family}~(2), and the right-hand side is finite because $n \geq 2$.
\end{proof}

By Claim~\ref{claim:cs:T}, for any $i \in \mathbb{Z}_{\geq 1}$, there is an integer $J_i \geq 1$ with $T_{n,\beta}(F_{J_i}) \geq 4^i$.
Put $A_i := 2^{-i} + 2^{-i\beta} F_{J_i}$ for any $i \in \mathbb{Z}_{\geq 1}$ and $A := \{0\} \cup \bigcup_{i \in \mathbb{Z}_{\geq 1}} A_i$.
Since $F_{J_i} \subsetneq [0,\hat{g}_0] \subseteq [0,1/2]$, $\min F_{J_i} = 0$, and $\beta > 1$, we have $\min A_i = 2^{-i}$ and $A_i \subsetneq [2^{-i}, 2^{-i+1})$ for any $i \in \mathbb{Z}_{\geq 1}$.
Therefore, the subset $A$ is a countable compact subset of $\R$, and so it has Lebesgue measure zero.
Any bounded connected component of $\R - A$ either is a bounded connected component of $\R - A_i$ for some $i \in \mathbb{Z}_{\geq 1}$ or is the open interval between $\max A_{i+1}$ and $\min A_i = 2^{-i}$ for some $i \in \mathbb{Z}_{\geq 1}$, whose length is less than $2^{-i}$.
Since the lengths of the bounded connected components of $\R - A_i$ are $2^{-i\beta}$ times those of $\R - F_{J_i}$, by Claim~\ref{claim:cs:V}, we have
\[
V_{n/\beta}(A) \leq \sum_{i \geq 1} (2^{-i\beta})^{\frac{n}{\beta}}\, V + \sum_{i \geq 1} (2^{-i})^{\frac{n}{\beta}} = \sum_{i \geq 1} 2^{-in}\, V + \sum_{i \geq 1} 2^{-\frac{in}{\beta}} < \infty .
\]

Assume that there are a compact $n$-dimensional $C^\infty$ manifold $M$ and a $C^{k,\kappa}$ function $f \colon M \to \R$ with $A \subseteq f(\mathrm{Crit}(f))$.
By Theorems~\ref{thm:compact} and \ref{thm:mapchar}, the supremum of the numbers $T_{n,\beta}(F)$ for the non-empty finite subsets $F \subseteq A$ is finite.
On the other hand, by the definition of the numbers $T_{n,\beta}$, we have $T_{n,\beta}(A_i) = 2^{-i}\, T_{n,\beta}(F_{J_i}) \geq 2^i$ for any $i \in \mathbb{Z}_{\geq 1}$, which is a contradiction.
\end{proof}

\subsection{Construction of functions}\label{sec:tree:functions}

In this subsection, we construct functions by using the boxes in Lemma~\ref{lem:supergen}.
We use the following lemma.

\begin{lemma}\label{lem:enlarge}
For any $\beta > 0$, any binary splitting $(A_w)_{w \in \{0,1\}^*}$ of a non-empty bounded subset $A \subseteq \R$, and any supersolution $\tau$ for the numbers $\delta_w$ in Definition~\ref{def:delta}, the following statements hold:
\begin{enumerate}
\item The supremum of the numbers $\delta_w$ for the words $w$ of length $N$ tends to zero as $N$ tends to infinity.
\item There are numbers $h_j \geq 1$ for any $j \in \mathbb{Z}_{\geq 0}$ with $h_j \leq h_{j+1}$ for any $j \in \mathbb{Z}_{\geq 0}$ and $\lim_{j \to \infty} h_j = \infty$ and a supersolution $\tau^*$ for the numbers $h_{\vert w\vert}\, \delta_w$ with $\tau^*_\emptyset \leq \tau_\emptyset + 1$.
\end{enumerate}
\end{lemma}

\begin{proof}
For any $N \in \mathbb{Z}_{\geq 0}$, define a function $\tau_N \colon \{0,1\}^* \to [0,\infty)$ by descending induction on the length of the words as follows: $\tau_N(w) := 0$ if $\vert w\vert \geq N$, and $\tau_N(w) := \delta_w + ( \tau_N(w0)^n + \tau_N(w1)^n )^{1/n}$ if $\vert w\vert < N$.

\begin{claim}\label{claim:en:limit}
For any $w \in \{0,1\}^*$, the limit $\tau_\infty(w) := \lim_{N \to \infty} \tau_N(w) \in [0,\tau(w)]$ exists, and we have
\begin{equation}\label{eq:en:equal}
\tau_\infty(w) = \delta_w + \bigl( \tau_\infty(w0)^n + \tau_\infty(w1)^n \bigr)^{\frac{1}{n}} .
\end{equation}
\end{claim}

\begin{proof}[Proof of Claim~\ref{claim:en:limit}]
Fix any $N \in \mathbb{Z}_{\geq 0}$.
We show that $\tau_N(w) \leq \tau_{N+1}(w) \leq \tau(w)$ for any word $w$ with $\vert w\vert \leq N + 1$ by descending induction on $\vert w\vert$.
If $\vert w\vert = N + 1$, then $\tau_N(w) = \tau_{N+1}(w) = 0$.
If $\vert w\vert = N$, then $\tau_N(w) = 0$ and $\tau_{N+1}(w) = \delta_w \leq \tau(w)$ by the inequality in Definition~\ref{def:supersol}.
Suppose that $\vert w\vert < N$ and that the inequalities hold for $w0$ and $w1$.
Then, by the definitions of $\tau_N$ and $\tau_{N+1}$ and the inequality in Definition~\ref{def:supersol}, we have
\[
\tau_N(w) \leq \tau_{N+1}(w) = \delta_w + \bigl( \tau_{N+1}(w0)^n + \tau_{N+1}(w1)^n \bigr)^{\frac{1}{n}} \leq \delta_w + \bigl( \tau(w0)^n + \tau(w1)^n \bigr)^{\frac{1}{n}} \leq \tau(w) .
\]
Since the integer $N \geq 0$ is chosen arbitrarily and $\tau_N(w) = \tau_{N+1}(w) = 0$ if $\vert w\vert > N + 1$, for any $w \in \{0,1\}^*$, the sequence $(\tau_N(w))_{N \geq 0}$ is non-decreasing and bounded by $\tau(w)$, and so the limit exists.
Since $\tau_N(w) = \delta_w + ( \tau_N(w0)^n + \tau_N(w1)^n )^{1/n}$ for any $w \in \{0,1\}^*$ and any integer $N > \vert w\vert$, we obtain the equality~\eqref{eq:en:equal}.
\end{proof}

For any $N \in \mathbb{Z}_{\geq 0}$ and any word $w$ with $\vert w\vert \leq N$, denote by $V_N(w) \geq 0$ the sum of the numbers $\tau_\infty(v)^n$ for the words $v$ of length $N$ which have $w$ as a prefix, and so $V_N(w) = V_N(w0) + V_N(w1)$ if $\vert w\vert < N$.

\begin{claim}\label{claim:en:trunc}
For any $N \in \mathbb{Z}_{\geq 0}$ and any word $w$ with $\vert w\vert \leq N$, we have
\begin{equation}\label{eq:en:trunc}
\tau_\infty(w)^n \geq \tau_N(w)^n + V_N(w) .
\end{equation}
\end{claim}

\begin{proof}[Proof of Claim~\ref{claim:en:trunc}]
Fix any $N \in \mathbb{Z}_{\geq 0}$.
We show the inequality by descending induction on $\vert w\vert$.
If $\vert w\vert = N$, then both sides are $\tau_\infty(w)^n$.
Suppose that $\vert w\vert < N$ and that the inequality~\eqref{eq:en:trunc} holds for $w0$ and $w1$.
Put $P := ( \tau_N(w0)^n + \tau_N(w1)^n )^{1/n}$ and $Q := ( P^n + V_N(w) )^{1/n} \geq P$.
By the inductive hypothesis, we have $\tau_\infty(w0)^n + \tau_\infty(w1)^n \geq Q^n$, and so, by the equality~\eqref{eq:en:equal}, we have $\tau_\infty(w) \geq \delta_w + Q$.
Since the function $x \mapsto (x + Q)^n - (x + P)^n$ on $[0,\infty)$ is non-decreasing, we obtain that
\[
\tau_\infty(w)^n \geq (\delta_w + Q)^n \geq (\delta_w + P)^n + Q^n - P^n = \tau_N(w)^n + V_N(w) .
\]
Therefore, the assertion holds.
\end{proof}

\begin{claim}\label{claim:en:tail}
The numbers $u_N := V_N(w)^{1/n}$ for the empty word $w$ and the integers $N \geq 0$ satisfy $\lim_{N \to \infty} u_N = 0$.
\end{claim}

\begin{proof}[Proof of Claim~\ref{claim:en:tail}]
For any $N \in \mathbb{Z}_{\geq 0}$, by the inequality~\eqref{eq:en:trunc} for the empty word $w$, we have $u_N^n \leq \tau_\infty(w)^n - \tau_N(w)^n$, which tends to zero as $N$ tends to infinity by the definition of $\tau_\infty$.
\end{proof}

For any $N \in \mathbb{Z}_{\geq 0}$ and any word $w$ of length $N$, by the equality~\eqref{eq:en:equal}, we have $\delta_w \leq \tau_\infty(w) \leq u_N$, and so the statement (1) follows from Claim~\ref{claim:en:tail}.

By Claim~\ref{claim:en:tail}, there is an increasing sequence $(N_i)_{i \geq 0}$ of integers with $N_0 = 0$ such that $u_{N_i} \leq 2^{-i}$ for any $i \in \mathbb{Z}_{\geq 1}$.
For any $j \in \mathbb{Z}_{\geq 0}$, denote by $h_j \geq 1$ the number of the integers $i \geq 0$ with $N_i \leq j$.
Then $h_j \leq h_{j+1}$ for any $j \in \mathbb{Z}_{\geq 0}$ and $\lim_{j \to \infty} h_j = \infty$.
For any $i \in \mathbb{Z}_{\geq 0}$ and any $w \in \{0,1\}^*$, put $\sigma_i(w) := \tau_\infty(w)$ if $\vert w\vert \geq N_i$, and $\sigma_i(w) := V_{N_i}(w)^{1/n}$ if $\vert w\vert < N_i$.
Then, for any $i \in \mathbb{Z}_{\geq 0}$ and any $w \in \{0,1\}^*$, we have $\sigma_i(w) \leq u_{N_i}$ if $\vert w\vert < N_i$, and, by the equality~\eqref{eq:en:equal} and the equality $V_{N_i}(w) = V_{N_i}(w0) + V_{N_i}(w1)$ for the words $w$ with $\vert w\vert < N_i$, we have
\[
\sigma_i(w) =
\begin{cases}
\delta_w + \bigl( \sigma_i(w0)^n + \sigma_i(w1)^n \bigr)^{\frac{1}{n}} & \text{if } N_i \leq \vert w\vert \\
\bigl( \sigma_i(w0)^n + \sigma_i(w1)^n \bigr)^{\frac{1}{n}} & \text{if } N_i > \vert w\vert
\end{cases}
.
\]
Put $\tau^*(w) := \sum_{i \geq 0} \sigma_i(w)$ for any $w \in \{0,1\}^*$.
Since $\sigma_i(w) \leq 2^{-i}$ for any $i \in \mathbb{Z}_{\geq 1}$ with $\vert w\vert < N_i$, we have $\tau^*(w) < \infty$ for any $w \in \{0,1\}^*$, and, since $\sigma_0 = \tau_\infty \leq \tau$ and $N_i > 0$ for any $i \in \mathbb{Z}_{\geq 1}$, we have $\tau^*_\emptyset \leq \tau_\emptyset + \sum_{i \geq 1} 2^{-i} = \tau_\emptyset + 1$.
For any $w \in \{0,1\}^*$, by the Minkowski inequality for the norm $(x,y) \mapsto (\vert x\vert^n + \vert y\vert^n)^{1/n}$ on $\R^2$, we obtain that
\[
\tau^*(w) = h_{\vert w\vert}\, \delta_w + \sum_{i \geq 0} \bigl( \sigma_i(w0)^n + \sigma_i(w1)^n \bigr)^{\frac{1}{n}} \geq h_{\vert w\vert}\, \delta_w + \bigl( \tau^*(w0)^n + \tau^*(w1)^n \bigr)^{\frac{1}{n}} .
\]
Since $h_{\vert w\vert}\, \delta_w = 0$ for any word $w$ which is not branching, the function $\tau^*$ is a supersolution for the numbers $h_{\vert w\vert}\, \delta_w$, and so the statement (2) holds.
\end{proof}

By Lemmas~\ref{lem:supergen} and \ref{lem:enlarge}, we obtain the first statement in Table~\ref{tab:critical} as follows.

\begin{theorem}\label{thm:equal}
For any non-empty compact subset $A \subsetneq \R$ such that the supremum of the numbers $T_{n,k+\kappa}(F)$ for the non-empty finite subsets $F \subseteq A$ is finite, and any $a_0 \in A$, there is a $C^{k,\kappa}$ function $f \colon M \to \R$ such that $f = a_0$ on the complement of a compact subset of $M$ and that $f(\mathrm{Crit}(f)) = A$.
\end{theorem}

\begin{proof}
Put $\beta := k + \kappa$.
If $A$ is a one-point subset, then the constant function with the value $a_0$ satisfies the assertion.
Suppose that $A$ has at least two points.
Write $\overline{T} := \overline{T}_{n,\beta}$.
Since $\overline{T}(A) < \infty$, there is a binary splitting $(A_w)_{w \in \{0,1\}^*}$ of $A$ as in Lemma~\ref{lem:split}; let $\mathcal{A}$ and $\mathcal{V}$ be the tree and the branching subset of this binary splitting.
Let the numbers $h_j$ and the function $\tau^*$ be as in Lemma~\ref{lem:enlarge}~(2) for the supersolution $w \mapsto \overline{T}(A_w)$ for the numbers $\delta_w$.
Put $\delta^*_w := h_{\vert w\vert}\, \delta_w$ for any $w \in \{0,1\}^*$, and put $\Lambda := \tau^*_\emptyset$.
Since $\delta^*_w \geq \delta_w > 0$ for any branching word $w$ by Lemma~\ref{lem:split}~(1), by Lemma~\ref{lem:supergen} for the supersolution $\tau^*$ for the numbers $\delta^*_w$, there is a system $( (Q_w)_{w \in \mathcal{A}}, (p_w, a_w, b_w)_{w \in \mathcal{V}} )$ of boxes in $[0,\Lambda]^n$ with the gaps $\delta^*_w$.
For any $w \in \mathcal{A}$, put $m_w := \inf A_w$ and $M_w := \sup A_w$.
Since $A$ is closed, we have $m_w, M_w \in A$.
By Lemma~\ref{lem:split}~(1), we have $M_{w0} \leq m_{w1}$ for any $w \in \mathcal{V}$, and $m_w = M_w$ for any $w \in \mathcal{A} - \mathcal{V}$, and so $\delta_w = \mathrm{diam}(A_w)^{1/\beta}$ and $M_w - m_w = \delta_w^{\beta}$ for any $w \in \mathcal{A}$.
Since $A_{w'} \subseteq A_w$ for any $w \in \{0,1\}^*$ and any $w' \in \{w0, w1\}$, we obtain that $\delta_v \leq \delta_w$ for any $v \in \mathcal{A}$ and any prefix $w$ of $v$, and that any prefix of any branching word is branching.

For any multi-index $\alpha = (\alpha_1, \ldots, \alpha_n) \in \mathbb{Z}_{\geq 0}^n$, put $\vert\alpha\vert := \sum_{i=1}^{n} \alpha_i$, and denote by $D^\alpha$ the partial derivative $\partial_1^{\alpha_1} \cdots \partial_n^{\alpha_n}$.
Fix a $C^\infty$ function $\chi \colon \R \to [0,1]$ with $\chi = 0$ on $(-\infty,0]$, $\chi = 1$ on $[1,\infty)$, and $\chi' > 0$ on $(0,1)$, and put $c := \max \{ 1, \sup \vert\chi^{(i)}\vert \mid i \in \{1, \ldots, k+1\} \}$ and $K := (2c)^n$.
For any $w \in \mathcal{V}$, define a $C^\infty$ function $\chi_w \colon \R^n \to [0,1]$ by $\chi_w(x) := \chi((x_{p_w} - a_w)/\delta^*_w)$ for any $x = (x_1, \ldots, x_n) \in \R^n$.
Then $\chi_w(x)$ depends only on $x_{p_w}$, we have $\chi_w(x) = 0$ if $x_{p_w} \leq a_w$ and $\chi_w(x) = 1$ if $x_{p_w} \geq b_w$, any partial derivative of $\chi_w$ of positive order vanishes at any $x$ with $x_{p_w} \notin (a_w,b_w)$, we have $\partial_{p_w} \chi_w(x) > 0$ if $x_{p_w} \in (a_w,b_w)$, and $\vert\partial_{p_w}^i \chi_w\vert \leq c\, (\delta^*_w)^{-i}$ for any $i \in \{1, \ldots, k+1\}$.

We say that a finite subset $\mathcal{W} \subseteq \mathcal{V}$ is \emph{admissible} if any prefix of any word of $\mathcal{W}$ belongs to $\mathcal{W}$.
For any admissible subset $\mathcal{W}$, define $C^\infty$ functions $f^{\mathcal{W}}_w \colon \R^n \to \R$ for any $w \in \mathcal{A}$ as follows: $f^{\mathcal{W}}_w$ is the constant function with the value $m_w$ if $w \notin \mathcal{W}$, and
\[
f^{\mathcal{W}}_w := (1 - \chi_w)\, f^{\mathcal{W}}_{w0} + \chi_w\, f^{\mathcal{W}}_{w1}
\]
if $w \in \mathcal{W}$, by descending induction on the length of $w \in \mathcal{W}$.
By induction, we have $m_w \leq f^{\mathcal{W}}_w \leq M_w$ for any $w \in \mathcal{A}$, and so $0 \leq f^{\mathcal{W}}_{w1} - f^{\mathcal{W}}_{w0} \leq \delta_w^{\beta}$ for any $w \in \mathcal{V}$.

We say that a family $(g_w)_{w \in \mathcal{A}}$ of functions $g_w \colon \R^n \to \R$ satisfies the condition $(\mathrm{I})$ if, for any $w \in \mathcal{V}$ and any points $x, y \in \R^n$ whose $q$-th coordinates coincide for any $q \neq p_w$, we have $g_{w0}(x) = g_{w0}(y)$ if $x_{p_w}, y_{p_w} \geq a_w$, and $g_{w1}(x) = g_{w1}(y)$ if $x_{p_w}, y_{p_w} \leq b_w$.

\begin{claim}\label{claim:eq:indep}
For any admissible subset $\mathcal{W}$, the family $(f^{\mathcal{W}}_w)_{w \in \mathcal{A}}$ satisfies the condition $(\mathrm{I})$, and, for any $p \in \{1, \ldots, n\}$ and any points $x, y \in \R^n$ whose $q$-th coordinates coincide for any $q \neq p$, we have $f^{\mathcal{W}}_w(x) = f^{\mathcal{W}}_w(y)$ for the empty word $w$ if $x_p, y_p \leq 0$ or $x_p, y_p \geq \Lambda$.
\end{claim}

\begin{proof}[Proof of Claim~\ref{claim:eq:indep}]
Fix any $w \in \mathcal{V}$, and put $p := p_w$.
Let $v \in \mathcal{V}$ be a word with $p_v = p$ which has $w0$ as a prefix.
By Definition~\ref{def:boxes}, the numbers $a_v$ and $b_v$ belong to the $p$-th factor of $Q_v$, and the $p$-th coordinate of any point of $Q_v \subseteq Q_{w0}$ is at most $a_w$, and so $b_v \leq a_w$, which implies that $\chi_v(x) = 1$ for any $x$ with $x_p \geq a_w$.
Therefore, for any $v \in \mathcal{V}$ which has $w0$ as a prefix, the restriction of $\chi_v$ to the subset $\{ x \in \R^n \mid x_p \geq a_w \}$ does not depend on $x_p$, and so, by the definition of the functions, the assertion for $f^{\mathcal{W}}_{w0}$ holds.
By the same argument with $a_v \geq b_w$ for any $v \in \mathcal{V}$ with $p_v = p$ which has $w1$ as a prefix, the assertion for $f^{\mathcal{W}}_{w1}$ holds.
Since $a_v, b_v \in [0,\Lambda]$ for any $v \in \mathcal{V}$, the same argument shows the assertion for the empty word.
\end{proof}

\begin{claim}\label{claim:eq:general}
Let $\mathcal{W}$ be an admissible subset, $\mathcal{U} \subseteq \mathcal{V} - \mathcal{W}$ a subset, $J \in \{1, \ldots, k+1\}$, $\lambda \geq 0$, and $\sigma_w \geq 0$ a number for any $w \in \mathcal{W}$.
Let $(g_w)_{w \in \mathcal{A}}$ be a family of $C^\infty$ functions $g_w \colon \R^n \to \R$ which satisfies the condition $(\mathrm{I})$ such that $g_w = (1 - \chi_w)\, g_{w0} + \chi_w\, g_{w1}$ and $\vert g_{w1} - g_{w0}\vert \leq \sigma_w$ for any $w \in \mathcal{W}$, and that $\vert D^\gamma g_v(x)\vert \leq \lambda \sup \{ h_{\vert u\vert}^{-1}\, \delta_u^{\beta - \vert\gamma\vert} \mid u \in \mathcal{U},\ v \text{ is a prefix of } u \}$ for any $v \in \mathcal{A} - \mathcal{W}$, any $x \in \R^n$, and any multi-index $\gamma$ with $1 \leq \vert\gamma\vert \leq J$, where $\vert u\vert$ denotes the length of $u$ and the supremum of the empty set is zero.
Then, for any $w \in \mathcal{A}$, any $x \in \R^n$, and any multi-index $\alpha$ with $1 \leq \vert\alpha\vert \leq J$, we have $\vert D^\alpha g_w(x)\vert \leq K\, E_{\vert\alpha\vert}(w)$, where, for any $j \in \{1, \ldots, J\}$,
\[
E_j(w) := \max \Bigl\{ \sup_{v} \sigma_v\, h_{\vert v\vert}^{-1}\, \delta_v^{-j},\ \ \max\{1,\lambda\} \sup_{u} h_{\vert u\vert}^{-1}\, \delta_u^{\beta - j} \Bigr\} ,
\]
$v$ runs over the words of $\mathcal{W}$ which have $w$ as a prefix, and $u$ runs over the words of $\mathcal{U}$ which have $w$ as a prefix.
\end{claim}

\begin{proof}[Proof of Claim~\ref{claim:eq:general}]
Fix any $x \in \R^n$.
For any multi-index $\alpha$, denote by $r(\alpha)$ the number of the indices $q$ with $\alpha_q > 0$.
We show that $\vert D^\alpha g_w(x)\vert \leq c\,(2c)^{r(\alpha) - 1} E_{\vert\alpha\vert}(w)$ for any $w \in \mathcal{A}$ and any multi-index $\alpha$ with $1 \leq \vert\alpha\vert \leq J$, by induction on $r(\alpha)$ and, for a fixed multi-index $\alpha$, by descending induction on the length of the words $w \in \mathcal{W}$.
Fix any such $\alpha$, put $j := \vert\alpha\vert$, and suppose that the inequality holds for any multi-index $\alpha'$ with $r(\alpha') < r(\alpha)$.
If $w \notin \mathcal{W}$, then the inequality holds by the assumption on $g_w$.
Fix any $w \in \mathcal{W}$, put $p := p_w$ and $i := \alpha_p$, and suppose that the inequality for $\alpha$ holds for $w0$ and $w1$.
We have $E_{j'}(w') \leq E_{j'}(w)$ for any $w' \in \{w0, w1\}$ and any $j'$.
By the Leibniz rule for $g_w = g_{w0} + \chi_w (g_{w1} - g_{w0})$, since $\chi_w$ depends only on the $p$-th coordinate, we have
\[
D^\alpha g_w = (1 - \chi_w)\, D^\alpha g_{w0} + \chi_w\, D^\alpha g_{w1} + \sum_{l=1}^{i} \binom{i}{l}\, \partial_p^l \chi_w \cdot D^{\alpha - l \varepsilon_p} (g_{w1} - g_{w0}) ,
\]
where $\varepsilon_p$ is the multi-index whose $p$-th component is $1$ and whose other components are $0$.
Suppose that $i = 0$ or $x_p \notin (a_w,b_w)$.
Then the sum vanishes at $x$, and so $\vert D^\alpha g_w(x)\vert \leq \max \{ \vert D^\alpha g_{w0}(x)\vert, \vert D^\alpha g_{w1}(x)\vert \}$, which implies the inequality for $w$.
Suppose that $i \geq 1$ and $x_p \in (a_w,b_w)$.
By the condition $(\mathrm{I})$, the functions $g_{w0}$ and $g_{w1}$ do not depend on the $p$-th coordinate on the open subset $\{ y \in \R^n \mid y_p \in (a_w,b_w) \}$, and so $D^\gamma g_{w0}(x) = D^\gamma g_{w1}(x) = 0$ for any multi-index $\gamma$ with $\gamma_p > 0$.
Therefore, for $\alpha' := \alpha - i \varepsilon_p$, we have
\[
D^\alpha g_w(x) = \partial_p^i \chi_w(x) \cdot D^{\alpha'} (g_{w1} - g_{w0})(x) .
\]
If $\alpha' = 0$, then $j = i$ and $\vert D^\alpha g_w(x)\vert \leq c\,(\delta^*_w)^{-j} \sigma_w \leq c\, \sigma_w h_{\vert w\vert}^{-1} \delta_w^{-j} \leq c\, E_j(w)$, because $\delta^*_w = h_{\vert w\vert} \delta_w$ and $h_{\vert w\vert} \geq 1$.
Suppose that $\alpha' \neq 0$.
Then $r(\alpha') = r(\alpha) - 1$ and $\vert\alpha'\vert = j - i$, and, by the inductive hypothesis, we have
\[
\vert D^\alpha g_w(x)\vert \leq c\,(\delta^*_w)^{-i} \cdot 2c\,(2c)^{r(\alpha) - 2} \max \{ E_{j-i}(w0), E_{j-i}(w1) \} .
\]
Since $\delta^*_w \geq \delta_w \geq \delta_v$ for any $v \in \mathcal{V}$ which has $w$ as a prefix, we have $(\delta^*_w)^{-i} \delta_v^{-(j-i)} \leq \delta_v^{-j}$ and $(\delta^*_w)^{-i} \delta_v^{\beta - (j-i)} \leq \delta_v^{\beta - j}$ for any such $v$, and so $(\delta^*_w)^{-i} E_{j-i}(w') \leq E_j(w)$ for any $w' \in \{w0, w1\}$, which implies the inequality for $w$.
Since $c\,(2c)^{r(\alpha) - 1} \leq K$, the assertion holds.
\end{proof}

\begin{claim}\label{claim:eq:bounds}
The following statements hold for any admissible subsets $\mathcal{W} \subseteq \mathcal{W}'$, any $w \in \mathcal{A}$, and any $x \in \R^n$:
\begin{enumerate}
\item For any multi-index $\alpha$ with $1 \leq \vert\alpha\vert \leq k+1$, we have $\vert D^\alpha f^{\mathcal{W}}_w(x)\vert \leq K \sup \{ h_{\vert v\vert}^{-1}\, \delta_v^{\beta - \vert\alpha\vert} \mid v \in \mathcal{W},\ w \text{ is a prefix of } v \}$, where the supremum of the empty set is zero.
\item For any $\varepsilon \geq 0$ with $\delta_v^{\beta} \leq \varepsilon$ for any $v \in \mathcal{W}' - \mathcal{W}$, we have $\vert f^{\mathcal{W}'}_w(x) - f^{\mathcal{W}}_w(x)\vert \leq \varepsilon$, and, for any multi-index $\alpha$ with $1 \leq \vert\alpha\vert \leq k$,
\[
\bigl\vert D^\alpha \bigl( f^{\mathcal{W}'}_w - f^{\mathcal{W}}_w \bigr)(x) \bigr\vert \leq 2K^2 \max \Bigl\{ \sup_{v \in \mathcal{W}} \min\{\varepsilon, \delta_v^{\beta}\}\, h_{\vert v\vert}^{-1}\, \delta_v^{-\vert\alpha\vert},\ \sup_{u \in \mathcal{W}' - \mathcal{W}} h_{\vert u\vert}^{-1}\, \delta_u^{\beta - \vert\alpha\vert} \Bigr\} .
\]
\end{enumerate}
\end{claim}

\begin{proof}[Proof of Claim~\ref{claim:eq:bounds}]
By Claim~\ref{claim:eq:indep}, the statement (1) follows from Claim~\ref{claim:eq:general} for $g_w := f^{\mathcal{W}}_w$, $\mathcal{U} := \emptyset$, $J := k+1$, $\lambda := 0$, and $\sigma_v := \delta_v^{\beta}$.

Put $g_w := f^{\mathcal{W}'}_w - f^{\mathcal{W}}_w$ for any $w \in \mathcal{A}$.
By Claim~\ref{claim:eq:indep}, the family $(g_w)_{w \in \mathcal{A}}$ satisfies the condition $(\mathrm{I})$, and $g_w = (1 - \chi_w)\, g_{w0} + \chi_w\, g_{w1}$ for any $w \in \mathcal{W}$.
Fix any $v \in \mathcal{A} - \mathcal{W}$.
If $v \notin \mathcal{W}'$, then $g_v = 0$.
If $v \in \mathcal{W}'$, then $g_v = f^{\mathcal{W}'}_v - m_v$ and $0 \leq g_v \leq \delta_v^{\beta} \leq \varepsilon$, and, since any word of $\mathcal{W}'$ which has $v$ as a prefix does not belong to the admissible subset $\mathcal{W}$, by the statement (1) for $\mathcal{W}'$, we have $\vert D^\gamma g_v(x)\vert \leq K \sup \{ h_{\vert u\vert}^{-1} \delta_u^{\beta - \vert\gamma\vert} \mid u \in \mathcal{W}' - \mathcal{W},\ v \text{ is a prefix of } u \}$ for any multi-index $\gamma$ with $1 \leq \vert\gamma\vert \leq k$.
Since $v \in \mathcal{A} - \mathcal{W}$ is chosen arbitrarily, by descending induction on the length of the words of $\mathcal{W}$, we have $\vert g_w\vert \leq \varepsilon$ for any $w \in \mathcal{A}$.
For any $w \in \mathcal{W}$, we have $\vert g_{w1} - g_{w0}\vert \leq 2\varepsilon$, and, since both of $f^{\mathcal{W}'}_{w1} - f^{\mathcal{W}'}_{w0}$ and $f^{\mathcal{W}}_{w1} - f^{\mathcal{W}}_{w0}$ have values in $[0, \delta_w^{\beta}]$, we have $\vert g_{w1} - g_{w0}\vert \leq \delta_w^{\beta}$.
Therefore, the statement (2) follows from Claim~\ref{claim:eq:general} for $\mathcal{U} := \mathcal{W}' - \mathcal{W}$, $J := k$, $\lambda := K$, and $\sigma_v := 2 \min\{\varepsilon, \delta_v^{\beta}\}$.
\end{proof}

For any $N \in \mathbb{Z}_{\geq 0}$, denote by $\mathcal{W}_N$ the set of the words of $\mathcal{V}$ of length less than $N$, which is an admissible subset, and put $\varepsilon_N := \sup \{ \delta_v^{\beta} \mid v \in \mathcal{V} - \mathcal{W}_N \}$ and $\zeta^j_N := \sup \{ h_{\vert u\vert}^{-1}\, \delta_u^{\beta - j} \mid u \in \mathcal{V} - \mathcal{W}_N \}$ for any $j \in \{1, \ldots, k\}$, where the supremum of the empty set is zero.
By Lemma~\ref{lem:enlarge}~(1), we have $\lim_{N \to \infty} \varepsilon_N = 0$.
For any $j \in \{1, \ldots, k\}$, we have $\lim_{N \to \infty} \zeta^j_N = 0$: if $j < \beta$, then $\zeta^j_N \leq \varepsilon_N^{(\beta - j)/\beta}$, and if $j = \beta$, then $\zeta^j_N \leq h_N^{-1}$.

\begin{claim}\label{claim:eq:limit}
For any $w \in \mathcal{A}$, the functions $f^{\mathcal{W}_N}_w$ converge uniformly on $\R^n$ to a $C^k$ function $f_w \colon \R^n \to \R$ as $N$ tends to infinity, and, for any multi-index $\alpha$ with $1 \leq \vert\alpha\vert \leq k$, the functions $D^\alpha f^{\mathcal{W}_N}_w$ converge uniformly on $\R^n$ to $D^\alpha f_w$.
\end{claim}

\begin{proof}[Proof of Claim~\ref{claim:eq:limit}]
Fix any $j \in \{1, \ldots, k\}$ and any $\eta > 0$.
Fix an integer $N_0 \geq 0$ with $\zeta^j_{N_0} \leq \eta$, a number $\rho > 0$ with $\rho \leq \delta_v$ for any word $v$ of the finite set $\mathcal{W}_{N_0}$, and an integer $N_1 \geq N_0$ with $\varepsilon_{N_1} \leq \eta \rho^j$.
Fix any integers $N' \geq N \geq N_1$.
By Claim~\ref{claim:eq:bounds}~(2) for $\mathcal{W}_N \subseteq \mathcal{W}_{N'}$ and $\varepsilon := \varepsilon_N$, we have $\vert f^{\mathcal{W}_{N'}}_w - f^{\mathcal{W}_N}_w\vert \leq \varepsilon_N$, and, for any multi-index $\alpha$ with $\vert\alpha\vert = j$, the function $\vert D^\alpha ( f^{\mathcal{W}_{N'}}_w - f^{\mathcal{W}_N}_w )\vert$ is at most $2K^2$ times the maximum of the numbers $\min\{\varepsilon_N, \delta_v^{\beta}\}\, h_{\vert v\vert}^{-1} \delta_v^{-j}$ for $v \in \mathcal{W}_N$ and the number $\zeta^j_N \leq \eta$.
For any $v \in \mathcal{W}_{N_0}$, we have $\varepsilon_N \delta_v^{-j} \leq \varepsilon_{N_1} \rho^{-j} \leq \eta$, and, for any $v \in \mathcal{W}_N - \mathcal{W}_{N_0}$, we have $h_{\vert v\vert}^{-1} \delta_v^{\beta - j} \leq \zeta^j_{N_0} \leq \eta$.
Therefore, we have $\vert D^\alpha ( f^{\mathcal{W}_{N'}}_w - f^{\mathcal{W}_N}_w )\vert \leq 2K^2 \eta$ on $\R^n$.
Since $j \in \{1, \ldots, k\}$ and $\eta > 0$ are chosen arbitrarily and $\lim_{N \to \infty} \varepsilon_N = 0$, the assertion holds.
\end{proof}

By the definition of the functions $f^{\mathcal{W}_N}_w$, Claim~\ref{claim:eq:indep}, and Claim~\ref{claim:eq:bounds}~(1), the functions $f_w$ in Claim~\ref{claim:eq:limit} satisfy the following statements:
\begin{enumerate}
\item[(L1)] For any $w \in \mathcal{A} - \mathcal{V}$, the function $f_w$ is the constant function with the value $m_w$. For any $w \in \mathcal{V}$, we have $f_w = (1 - \chi_w)\, f_{w0} + \chi_w\, f_{w1}$. For any $w \in \mathcal{A}$, we have $m_w \leq f_w \leq M_w$.
\item[(L2)] The family $(f_w)_{w \in \mathcal{A}}$ satisfies the condition $(\mathrm{I})$, and, for any $p \in \{1, \ldots, n\}$ and any points $x, y \in \R^n$ whose $q$-th coordinates coincide for any $q \neq p$, we have $f_w(x) = f_w(y)$ for the empty word $w$ if $x_p, y_p \leq 0$ or $x_p, y_p \geq \Lambda$.
\item[(L3)] For any $w \in \mathcal{A}$, any $x \in \R^n$, and any multi-index $\alpha$ with $1 \leq \vert\alpha\vert \leq k$, we have $\vert D^\alpha f_w(x)\vert \leq K \sup \{ h_{\vert v\vert}^{-1}\, \delta_v^{\beta - \vert\alpha\vert} \mid v \in \mathcal{V},\ w \text{ is a prefix of } v \}$.
\end{enumerate}
Denote by $F$ the function $f_w$ for the empty word $w$.
By the statements (L1) and (L3), the function $F$ and its partial derivatives of orders at most $k$ are bounded.

\begin{claim}\label{claim:eq:holder}
If $\kappa > 0$, then $\vert D^\alpha F(x) - D^\alpha F(y)\vert \leq (4K^2 + \sqrt{n}\, K)\, \vert x - y\vert^{\kappa}$ for any $x, y \in \R^n$ and any multi-index $\alpha$ with $\vert\alpha\vert = k$.
\end{claim}

\begin{proof}[Proof of Claim~\ref{claim:eq:holder}]
Fix any $x \neq y \in \R^n$, any multi-index $\alpha$ with $\vert\alpha\vert = k$, and any $N \in \mathbb{Z}_{\geq 0}$, put $r := \vert x - y\vert$, and denote by $\mathcal{W}$ the set of the words $v \in \mathcal{W}_N$ with $\delta_v \geq r$, which is an admissible subset.
For any $v \in \mathcal{W}_N - \mathcal{W}$, we have $\delta_v^{\beta} < r^{\beta}$.
By Claim~\ref{claim:eq:bounds}~(2) for $\mathcal{W} \subseteq \mathcal{W}_N$ and $\varepsilon := r^{\beta}$, since $r^{\beta} \delta_v^{-k} \leq r^{\kappa}$ for any $v \in \mathcal{W}$ and $\delta_u^{\beta - k} < r^{\kappa}$ for any $u \in \mathcal{W}_N - \mathcal{W}$, the function $\vert D^\alpha ( f^{\mathcal{W}_N}_w - f^{\mathcal{W}}_w )\vert$ for the empty word $w$ is at most $2K^2 r^{\kappa}$ on $\R^n$.
By Claim~\ref{claim:eq:bounds}~(1) for $\mathcal{W}$, since $\delta_v^{\beta - k - 1} \leq r^{\kappa - 1}$ for any $v \in \mathcal{W}$, any partial derivative of order $k+1$ of the function $f^{\mathcal{W}}_w$ for the empty word $w$ is at most $K r^{\kappa - 1}$ in absolute value, and so $\vert D^\alpha f^{\mathcal{W}}_w(x) - D^\alpha f^{\mathcal{W}}_w(y)\vert \leq \sqrt{n}\, K r^{\kappa - 1} \cdot r$.
Therefore, for the empty word $w$, we have
\[
\begin{split}
&\vert D^\alpha f^{\mathcal{W}_N}_w(x) - D^\alpha f^{\mathcal{W}_N}_w(y)\vert
\\
&\leq \vert D^\alpha ( f^{\mathcal{W}_N}_w - f^{\mathcal{W}}_w )(x)\vert + \vert D^\alpha f^{\mathcal{W}}_w(x) - D^\alpha f^{\mathcal{W}}_w(y)\vert + \vert D^\alpha ( f^{\mathcal{W}}_w - f^{\mathcal{W}_N}_w )(y)\vert
\\
&\leq 2K^2 r^{\kappa} + \sqrt{n}\, K r^{\kappa} + 2K^2 r^{\kappa} = (4K^2 + \sqrt{n}\, K)\, r^{\kappa} .
\end{split}
\]
Since the integer $N \geq 0$ is chosen arbitrarily, by Claim~\ref{claim:eq:limit}, the assertion holds.
\end{proof}

By the statements (L1) and (L2) and the properties of the functions $\chi_w$, for any $w \in \mathcal{V}$ and any $x \in \R^n$, the following statements hold for $p := p_w$:
\begin{enumerate}
\item[(D1)] If $x_p \leq a_w$ $($resp. $x_p \geq b_w)$, then $f_w(x) = f_{w'}(x)$ and $Df_w(x) = Df_{w'}(x)$ for $w' := w0$ $($resp. $w' := w1)$.
\item[(D2)] If $x_p \in (a_w,b_w)$, then $\partial_p f_w(x) = \partial_p \chi_w(x)\, ( f_{w1}(x) - f_{w0}(x) )$ and $\partial_p \chi_w(x) > 0$.
\end{enumerate}

\begin{claim}\label{claim:eq:values}
We have $F(x) \in A$ for any $x \in \mathrm{Crit}(F)$, and, for any $t \in A$, there is a point $x \in \mathrm{Crit}(F) \cap [0,\Lambda]^n$ with $F(x) = t$.
\end{claim}

\begin{proof}[Proof of Claim~\ref{claim:eq:values}]
Fix any $x \in \mathrm{Crit}(F)$.
Define words $u_i$ with $A_{u_i} \neq \emptyset$, $f_{u_i}(x) = F(x)$, and $Df_{u_i}(x) = 0$ by induction on $i \geq 0$ as follows.
Let $u_0$ be the empty word.
Suppose that $u_i$ is defined, and put $w := u_i$.
If $w \notin \mathcal{V}$, then $F(x) = m_w \in A$ by the statement (L1).
If $w \in \mathcal{V}$ and $x_{p_w} \in (a_w,b_w)$, then, by the statement (D2), we have $f_{w0}(x) = f_{w1}(x)$, and, since $f_{w0}(x) \leq M_{w0} \leq m_{w1} \leq f_{w1}(x)$ by the statement (L1), we have $f_{w0}(x) = f_{w1}(x) = M_{w0}$, and so $F(x) = f_w(x) = M_{w0} \in A$.
If $w \in \mathcal{V}$ and $x_{p_w} \notin (a_w,b_w)$, then let $u_{i+1}$ be the word $w'$ in the statement (D1).
If $u_i$ is defined for any $i \in \mathbb{Z}_{\geq 0}$, then $m_{u_i} \leq F(x) \leq M_{u_i}$ and $m_{u_i} \in A$ for any $i \in \mathbb{Z}_{\geq 0}$, and $\lim_{i \to \infty} (M_{u_i} - m_{u_i}) = 0$ by Lemma~\ref{lem:enlarge}~(1), and so $F(x) \in A$, because $A$ is closed.

Fix any $t \in A$, and fix a point $x \in \bigcap_{j \in \mathbb{Z}_{\geq 0}} Q_{w_j(t)}$.
For any $j \in \mathbb{Z}_{\geq 0}$ with $w := w_j(t) \in \mathcal{V}$, since $x \in Q_{w_{j+1}(t)}$, by Definition~\ref{def:boxes}, we have $x_{p_w} \leq a_w$ if $w_{j+1}(t) = w0$ and $x_{p_w} \geq b_w$ if $w_{j+1}(t) = w1$, and so, by the statement (D1), we have $f_{w_j(t)}(x) = f_{w_{j+1}(t)}(x)$ and $Df_{w_j(t)}(x) = Df_{w_{j+1}(t)}(x)$.
If $w_j(t) \notin \mathcal{V}$ for some $j \in \mathbb{Z}_{\geq 0}$, then $A_{w_j(t)} = \{t\}$, and so $F(x) = t$ and $DF(x) = 0$ by the statement (L1).
Suppose that $w_j(t) \in \mathcal{V}$ for any $j \in \mathbb{Z}_{\geq 0}$.
Since $F(x) = f_{w_j(t)}(x) \in [m_{w_j(t)}, M_{w_j(t)}]$ and $t \in [m_{w_j(t)}, M_{w_j(t)}]$ for any $j \in \mathbb{Z}_{\geq 0}$, we have $F(x) = t$.
By the equality $DF(x) = Df_{w_j(t)}(x)$ and the statement (L3) for $w_j(t)$, any partial derivative of $F$ of order $1$ at $x$ is at most $K \zeta^1_j$ in absolute value for any $j \in \mathbb{Z}_{\geq 0}$, and so $DF(x) = 0$.
\end{proof}

Fix a $C^\infty$ function $\theta \colon \R \to [0,1]$ with $\theta = 1$ on $[0,\Lambda]$, $\theta = 0$ on $\R - (-1, \Lambda + 1)$, and $\theta' \neq 0$ on $(-1,0) \cup (\Lambda, \Lambda + 1)$, and define a function $G \colon \R^n \to \R$ by
\[
G(x) := a_0 + \Bigl( \prod_{q=1}^{n} \theta(x_q) \Bigr) ( F(x) - a_0 ) .
\]
Since the function $F$ and its partial derivatives of orders at most $k$ are bounded, by Claim~\ref{claim:eq:holder}, the function $G$ is of class $C^{k,\kappa}$, and $G = a_0$ on $\R^n - [-1, \Lambda + 1]^n$.

\begin{claim}\label{claim:eq:cut}
We have $G(\mathrm{Crit}(G)) = A$.
\end{claim}

\begin{proof}[Proof of Claim~\ref{claim:eq:cut}]
Fix any $x \in \mathrm{Crit}(G)$.
If $\theta(x_q) = 0$ for some $q$, then $G(x) = a_0 \in A$.
Suppose that $\theta(x_q) > 0$ for any $q$.
If $x_p \notin [0,\Lambda]$ for some $p$, then $\theta'(x_p) \neq 0$, and, by the statement (L2), the function $F$ does not depend on the $p$-th coordinate on a neighborhood of $x$, and so $0 = \partial_p G(x) = \theta'(x_p) \prod_{q \neq p} \theta(x_q)\, ( F(x) - a_0 )$, which implies that $F(x) = a_0$ and $G(x) = a_0 \in A$.
If $x \in [0,\Lambda]^n$, then $\theta(x_q) = 1$ and $\theta'(x_q) = 0$ for any $q$, and so $G(x) = F(x)$ and $DG(x) = DF(x)$, which implies that $x \in \mathrm{Crit}(F)$ and $G(x) \in A$ by Claim~\ref{claim:eq:values}.
Therefore, we have $G(\mathrm{Crit}(G)) \subseteq A$.
By the same equalities and Claim~\ref{claim:eq:values}, the subset $G(\mathrm{Crit}(G) \cap [0,\Lambda]^n)$ contains $A$.
\end{proof}

Since the complement of the boundary of $M$ is a non-empty open subset of $M$, there is a chart $\varphi \colon W \to \R^n$ of $M$ whose image is an open subset of $\R^n$.
Replacing $G$ by its composition with a map of the form $x \mapsto ax + b$ for some $a > 0$ and $b \in \R^n$, we may assume that the image $S$ of $[-1, \Lambda + 1]^n$ under the inverse of this map is contained in $\varphi(W)$; then $G = a_0$ on $\R^n - S$, and the equality $G(\mathrm{Crit}(G)) = A$ is preserved.
Let $f \colon M \to \R$ be the function defined by $f := G \circ \varphi$ on $W$ and $f := a_0$ on $M - W$.
Then $f$ is of class $C^{k,\kappa}$, we have $f = a_0$ on the complement of the compact subset $\varphi^{-1}(S)$, and, since $G(\mathrm{Crit}(G)) = A$ and, by the proof of Claim~\ref{claim:eq:cut}, any point of $A$ is the value of $G$ at a point of $\mathrm{Crit}(G) \cap S$, we have $f(\mathrm{Crit}(f)) = A$.
\end{proof}

For compact manifolds, Theorems~\ref{thm:mapchar}, \ref{thm:compact}, and \ref{thm:equal} imply the following characterization.

\begin{theorem}\label{thm:contained}
Suppose that $k + \kappa > 1$.
For any $n \in \mathbb{Z}_{\geq 2}$, any compact $n$-dimensional $C^\infty$ manifold $M$, and any non-empty compact subset $A \subsetneq \R$, the following conditions are equivalent:
\begin{enumerate}
\item There is a $C^{k,\kappa}$ function $f \colon M \to \R$ with $A = f(\mathrm{Crit}(f))$.
\item There is a $C^{k,\kappa}$ function $f \colon M \to \R$ with $A \subseteq f(\mathrm{Crit}(f))$.
\item There is a bounded inversely $(k+\kappa)$-H\"older map $e \colon A \to \R^n$.
\item The supremum of the numbers $T_{n,k+\kappa}(F)$ for the non-empty finite subsets $F \subseteq A$ is finite.
\end{enumerate}
\end{theorem}

\begin{proof}
The condition (1) implies the condition (2), and the condition (2) implies the condition (3) by Theorem~\ref{thm:compact}.
Since $k + \kappa > 1$, the conditions (3) and (4) are equivalent by Theorem~\ref{thm:mapchar}.
The condition (4) implies the condition (1) by Theorem~\ref{thm:equal}.
\end{proof}

By Theorem~\ref{thm:equal}, we have the following sufficient condition in terms of the covering numbers in Definition~\ref{def:covering}.

\begin{corollary}\label{cor:entropy}
Suppose that $k + \kappa > 1$.
For any $n \in \mathbb{Z}_{\geq 2}$ and any bounded subset $A \subsetneq \R$ with at least two points such that the integral
\[
\int_0^{d} N(A,\varepsilon)^{\frac{1}{n}}\, \varepsilon^{\frac{1}{k+\kappa} - 1}\, d\varepsilon
\]
is finite, where $d := \mathrm{diam}\, A$, there is a $C^{k,\kappa}$ function $f \colon M \to \R$ such that $f$ is constant on the complement of a compact subset of $M$ and that $f(\mathrm{Crit}(f))$ is the closure of $A$.
In particular, such a function exists if there are numbers $C > 0$ and $s \in [0, n/(k+\kappa))$ with $N(A,\varepsilon) \leq C \varepsilon^{-s}$ for any $\varepsilon \in (0,d]$.
\end{corollary}

\begin{proof}
Put $\beta := k + \kappa$, and denote by $\overline{A}$ the closure of $A$, which is a compact subset with $\mathrm{diam}\, \overline{A} = d$.
Since the union of finitely many closed intervals is closed, we have $N(\overline{A},\varepsilon) = N(A,\varepsilon)$ for any $\varepsilon > 0$.
By Corollary~\ref{cor:integral} for $\overline{A}$, there is a bounded inversely $\beta$-H\"older map $e \colon \overline{A} \to \R^n$.
By Theorem~\ref{thm:mapchar}, the supremum of the numbers $T_{n,\beta}(F)$ for the non-empty finite subsets $F \subseteq \overline{A}$ is finite, and so, by Theorem~\ref{thm:equal}, there is a function $f$ as in the assertion.
If $N(A,\varepsilon) \leq C \varepsilon^{-s}$ for any $\varepsilon \in (0,d]$ with $C > 0$ and $s \in [0, n/\beta)$, then the integrand is at most $C^{1/n} \varepsilon^{1/\beta - s/n - 1}$ with $1/\beta - s/n > 0$, and so the integral is finite.
\end{proof}

For $k + \kappa < n$, any non-empty compact subset of $\R$ is the set of the critical values of a function as follows.

\begin{corollary}\label{cor:allcompact}
If $k + \kappa < n$, then, for any non-empty compact subset $A \subsetneq \R$, there is a $C^{k,\kappa}$ function $f \colon M \to \R$ such that $f$ is constant on the complement of a compact subset of $M$ and that $f(\mathrm{Crit}(f)) = A$.
\end{corollary}

\begin{proof}
Let $A \subsetneq \R$ be a non-empty compact subset.
Since $k + \kappa \geq 1$, we have $n \geq 2$.

Suppose that $k + \kappa > 1$.
By Lemma~\ref{lem:allbounded}, there is a bounded inversely $(k+\kappa)$-H\"older map $e \colon A \to \R^n$.
By Theorem~\ref{thm:mapchar}, the supremum of the numbers $T_{n,k+\kappa}(F)$ for the non-empty finite subsets $F \subseteq A$ is finite, and so the assertion follows from Theorem~\ref{thm:equal}.

Suppose that $k + \kappa = 1$.
Then we have $(k,\kappa) = (1,0)$.
Since $3/2 < n$, by the case $k + \kappa > 1$ for $(1,1/2)$ in place of $(k,\kappa)$, there is a function $f$ of class $C^{1,1/2}$ as in the assertion, which is a $C^1$ function.
\end{proof}

\subsection{Non-compact manifolds}\label{sec:tree:noncompact}

For non-compact manifolds, we have the following necessary and sufficient condition.
For $M = \R^n$, any integer $k \geq n$, and the functions which are of class $C^{s}$ for any real number $s \in (0,k)$, a characterization by countable unions of compact subsets is stated in \cite[Main Theorem]{Ainouline}.

\begin{theorem}\label{thm:noncompact}
Suppose that $k + \kappa > 1$.
For any $n \in \mathbb{Z}_{\geq 2}$, any non-compact $n$-dimensional $C^\infty$ manifold $M$, and any non-empty subset $A \subseteq \R$, the following conditions are equivalent:
\begin{enumerate}
\item There is a $C^{k,\kappa}$ function $f \colon M \to \R$ with $A \subseteq f(\mathrm{Crit}(f))$.
\item There are non-empty compact subsets $A_i \subsetneq \R$ for any $i \in \mathbb{Z}_{\geq 1}$ with $A \subseteq \bigcup_{i \in \mathbb{Z}_{\geq 1}} A_i$ such that, for any $i \in \mathbb{Z}_{\geq 1}$, the supremum of the numbers $T_{n,k+\kappa}(F)$ for the non-empty finite subsets $F \subseteq A_i$ is finite.
\end{enumerate}
The condition (1) implies the condition (2) for any $n$-dimensional $C^\infty$ manifold $M$.
Moreover, for the non-compact manifold $M$, there is a $C^{k,\kappa}$ function $f \colon M \to \R$ with $A = f(\mathrm{Crit}(f))$ if and only if $A = \bigcup_{i \in \mathbb{Z}_{\geq 1}} A_i$ for some subsets $A_i$ as in the condition (2), and the necessity holds for any $n$-dimensional $C^\infty$ manifold.
\end{theorem}

\begin{proof}
Suppose that the condition (1) holds for an $n$-dimensional $C^\infty$ manifold $M$, and let $Z$, $\Lambda$, $B_i$, $F_i$, and $H_i$ be as in Lemma~\ref{lem:pieces}.
By removing the elements $i$ with $B_i = \emptyset$ from $\Lambda$, we may assume that $B_i \neq \emptyset$ for any $i \in \Lambda$.
For any $z \in Z$, we have $T_{n,k+\kappa}(\{z\}) = 0$.

\begin{claim}\label{claim:nc:pieces}
For any $i \in \Lambda$, the subset $F_i(B_i)$ is a non-empty compact subset of $\R$, and the supremum of the numbers $T_{n,k+\kappa}(F)$ for the non-empty finite subsets $F \subseteq F_i(B_i)$ is finite.
\end{claim}

\begin{proof}[Proof of Claim~\ref{claim:nc:pieces}]
Fix any $i \in \Lambda$.
Since $\vert F_i(x) - F_i(y)\vert \leq H_i \vert x - y\vert^{k+\kappa}$ for any $x, y \in B_i$, the function $F_i$ is continuous, and so $F_i(B_i)$ is a non-empty compact subset of $\R$.
For any $t \in F_i(B_i)$, fix a point $e(t) \in B_i$ with $F_i(e(t)) = t$.
Then the map $e \colon F_i(B_i) \to \R^n$ is a bounded inversely $(k+\kappa)$-H\"older map with constant $H_i$, and so, by Theorem~\ref{thm:mapchar}, the supremum of the numbers $T_{n,k+\kappa}(F)$ for the non-empty finite subsets $F \subseteq F_i(B_i)$ is finite.
\end{proof}

Since $A \subseteq Z \cup \bigcup_{i \in \Lambda} F_i(B_i)$, by Claim~\ref{claim:nc:pieces}, the condition (2) holds for the one-point subsets $\{z\}$ for $z \in Z$ and the subsets $F_i(B_i)$ for $i \in \Lambda$.
If $A = f(\mathrm{Crit}(f))$, then we have $A = \bigcup_{z \in Z} \{z\} \cup \bigcup_{i \in \Lambda} F_i(B_i)$.

Suppose that $M$ is non-compact and that the condition (2) holds.
Since $M$ is non-compact, there are compact subsets $K_j \subsetneq M$ for any $j \in \mathbb{Z}_{\geq 1}$ such that $K_j$ is contained in the interior of $K_{j+1}$ for any $j \in \mathbb{Z}_{\geq 1}$, that $M = \bigcup_{j \in \mathbb{Z}_{\geq 1}} K_j$, and that $M - K_j \neq \emptyset$ for any $j \in \mathbb{Z}_{\geq 1}$.
Since the complement of the boundary of $M$ is a dense open subset of $M$, by induction on $i$, there are an increasing sequence $(j_i)_{i \geq 1}$ of positive integers and non-empty open subsets $W_i \subsetneq M$ for any $i \in \mathbb{Z}_{\geq 1}$ such that, for any $i \in \mathbb{Z}_{\geq 1}$, the subset $W_i$ is disjoint from the boundary of $M$ and is contained in the interior of $K_{j_{i+1}}$, and $W_i \cap K_{j_i} = \emptyset$.
Then the subsets $W_i$ are pairwise disjoint, and, for any $j \in \mathbb{Z}_{\geq 1}$, the interior of $K_j$ intersects $W_i$ for at most finitely many $i$.
Put $\beta := k + \kappa$, fix a point $a_0 \in A_1$, and put $A'_i := A_i \cup \{a_0\}$ for any $i \in \mathbb{Z}_{\geq 1}$.

\begin{claim}\label{claim:nc:functions}
For any $i \in \mathbb{Z}_{\geq 1}$, there are a $C^{k,\kappa}$ function $f_i \colon W_i \to \R$ and a compact subset $S_i \subseteq W_i$ such that $f_i = a_0$ on $W_i - S_i$ and that $f_i(\mathrm{Crit}(f_i)) = A'_i$.
\end{claim}

\begin{proof}[Proof of Claim~\ref{claim:nc:functions}]
Fix any $i \in \mathbb{Z}_{\geq 1}$.
For any non-empty finite subset $F \subseteq A'_i$, by Lemma~\ref{lem:Tprop}~(2) for the intervals $(-\infty,a_0)$, $[a_0,a_0]$, and $(a_0,\infty)$, the number $T_{n,\beta}(F)$ is at most the sum of $2\, \mathrm{diam}(A'_i)^{1/\beta}$ and $2^{1/n}$ times the supremum in the condition (2) for $A_i$.
By Theorem~\ref{thm:equal} for the manifold $W_i$, the subset $A'_i$, and the point $a_0$, there are a $C^{k,\kappa}$ function $f_i \colon W_i \to \R$ and a compact subset $S_i \subseteq W_i$ such that $f_i = a_0$ on $W_i - S_i$ and that $f_i(\mathrm{Crit}(f_i)) = A'_i$.
\end{proof}

Let $f_i$ and $S_i$ be as in Claim~\ref{claim:nc:functions} for any $i \in \mathbb{Z}_{\geq 1}$, and let $f \colon M \to \R$ be the function defined by $f := f_i$ on $W_i$ for any $i \in \mathbb{Z}_{\geq 1}$ and $f := a_0$ on $M - \bigcup_{i \in \mathbb{Z}_{\geq 1}} W_i$.
Since the subsets $S_i$ are compact and any point of $M$ has a neighborhood which intersects $S_i$ for at most finitely many $i$, the union $\bigcup_{i \in \mathbb{Z}_{\geq 1}} S_i$ is closed in $M$, and so the function $f$ is of class $C^{k,\kappa}$, because $f = f_i$ on the open subset $W_i$ for any $i \in \mathbb{Z}_{\geq 1}$ and $f = a_0$ on the open subset $M - \bigcup_{i \in \mathbb{Z}_{\geq 1}} S_i$.
Since $\mathrm{Crit}(f) \cap W_i = \mathrm{Crit}(f_i)$ for any $i \in \mathbb{Z}_{\geq 1}$ and $a_0 \in A_1$, we have $f(\mathrm{Crit}(f)) = \bigcup_{i \in \mathbb{Z}_{\geq 1}} A'_i = \bigcup_{i \in \mathbb{Z}_{\geq 1}} A_i$, which contains $A$, and which is $A$ if $A = \bigcup_{i \in \mathbb{Z}_{\geq 1}} A_i$.
\end{proof}

For compact manifolds, the condition (2) in Theorem~\ref{thm:noncompact} is not sufficient in general: the subset $A$ in Corollary~\ref{cor:countable} is countable, and so it satisfies the condition (2) for the one-point subsets of $A$.

\section{Decompositions of the sets of critical points}\label{sec:problems}

The following decomposition of the sets of the critical points is used in the proof of Theorem~\ref{thm:compact} for $k + \kappa > 3$.

\begin{theorem}\label{thm:uniform}
For any $\kappa \in (0,1]$, there are an integer $N \geq 1$ and a number $c > 0$ which depend only on $n$, $k$, and $\kappa$ such that, for any convex open subset $U \subseteq \R^n$, any $E \geq 0$, and any $C^k$ function $F \colon U \to \R$ with $\|D^kF(z) - D^kF(z')\| \leq E\,\vert z - z'\vert^{\kappa}$ for any $z, z' \in U$, there are subsets $Z_1, \ldots, Z_N$ with $\mathrm{Crit}(F) = \bigcup_{r=1}^{N} Z_r$ and $\vert F(x) - F(y)\vert \leq c\,E\,\vert x - y\vert^{k+\kappa}$ for any $r \in \{1, \ldots, N\}$ and any $x, y \in Z_r$.
\end{theorem}

Here $\|\cdot\|$ denotes the operator norm of multilinear forms, as in Lemma~\ref{lem:twopoints}.
Theorem~\ref{thm:uniform} is proved in Section~\ref{sec:uniform}; for $k \leq 2$, the statement holds for $N = 1$ and $c = 1$ by Lemma~\ref{lem:twopoints}.
For $k \geq 3$, we have $N \geq 2$, because the function $F \colon \R^n \to \R$ defined by $F(x) := x_1^2/2 - x_1^3/3$ for any $x = (x_1, \ldots, x_n) \in \R^n$ satisfies the assumption for $E = 0$ and has critical points with distinct values.

\begin{corollary}\label{cor:uniformCk}
For any $k \in \mathbb{Z}_{\geq 2}$, there are an integer $N \geq 1$ and a number $c > 0$ which depend only on $n$ and $k$ such that, for any convex open subset $U \subseteq \R^n$, any $E \geq 0$, and any $C^k$ function $F \colon U \to \R$ with $\|D^kF(z)\| \leq E$ for any $z \in U$, there are subsets $Z_1, \ldots, Z_N$ with $\mathrm{Crit}(F) = \bigcup_{r=1}^{N} Z_r$ and $\vert F(x) - F(y)\vert \leq c\,E\,\vert x - y\vert^k$ for any $r \in \{1, \ldots, N\}$ and any $x, y \in Z_r$.
\end{corollary}

\begin{proof}
Since $U$ is convex, we have $\|D^{k-1}F(z) - D^{k-1}F(z')\| \leq E\,\vert z - z'\vert$ for any $z, z' \in U$, and so the assertion follows from Theorem~\ref{thm:uniform} for $k - 1$ and $\kappa = 1$ in place of $k$ and $\kappa$.
\end{proof}

\subsection{Proof of Theorem~\ref{thm:uniform}}\label{sec:uniform}

Throughout this subsection, let $\kappa \in (0,1]$.

\begin{definition}[Definable subsets]\label{def:definable}
A subset of $\R^d$ is \emph{definable} if it is definable in the structure generated by the semialgebraic subsets and the function $x \mapsto x^{\kappa}$ on $(0,\infty)$, and a map is \emph{definable} if its graph is definable.
\end{definition}

\begin{lemma}\label{lem:uni:omin}
The structure in Definition~\ref{def:definable} is o-minimal.
\end{lemma}

\begin{proof}
Any definable subset is definable in the structure of the real field with the restricted analytic functions and the power functions, which is o-minimal \cite[0.5]{Miller}.
Therefore, any definable subset of $\R$ is a finite union of points and open intervals, which implies the assertion.
\end{proof}

By Lemma~\ref{lem:uni:omin}, we can use the cylindrical cell decomposition, the monotonicity theorem, the uniform finiteness, and the definable choice for the definable subsets \cite[Theorems~2.10, 2.1, 2.9, and 3.1]{Coste}.

\begin{lemma}\label{lem:uni:classes}
There are an integer $N_1 \geq 1$ and a number $C_1 > 0$ which depend only on $n$, $k$, and $\kappa$ such that, for any convex open subset $U \subseteq \R^n$, any $E > 0$, any $C^k$ function $F \colon U \to \R$ with $\|D^kF(z) - D^kF(z')\| \leq E\,\vert z - z'\vert^{\kappa}$ for any $z, z' \in U$, and any $a \in U$, there are subsets $Y_1, \ldots, Y_{N_1}$ with $\mathrm{Crit}(F) \setminus \{a\} = \bigcup_{r=1}^{N_1} Y_r$ and
\[
\vert F(y) - F(y')\vert \leq C_1\, E \max\{ \vert y - a\vert, \vert y' - a\vert \}^{k+\kappa}
\]
for any $r \in \{1, \ldots, N_1\}$ and any $y, y' \in Y_r$.
\end{lemma}

\begin{proof}
Let $d$ be the sum of $1$ and the dimension of the vector space of the polynomials of $n$ variables of degree at most $k$, and, for any $q \in \R^{d-1} \times (0,\infty)$, denote by $P_q$ the polynomial of degree at most $k$ whose coefficients are the first $d-1$ components of $q$, and by $E_q > 0$ the last component of $q$.
Put
\begin{align*}
X &:= \bigl\{ (q,m,y) \bigm\vert q \in \R^{d-1} \times (0,\infty),\ m > 0,\ y \in \R^n,\ \vert y\vert = m,\ \vert\nabla P_q(y)\vert \leq E_q\, m^{k-1+\kappa} \bigr\} , \\
\Gamma &:= \bigl\{ (q,m,v) \in \R^{d+2} \bigm\vert \text{there is } y \in \R^n \text{ with } (q,m,y) \in X \text{ and } P_q(y) = v \bigr\} ,
\end{align*}
which are definable subsets determined by $n$, $k$, and $\kappa$.
For any $(q,m)$, the subset $\{ v \in \R \mid (q,m,v) \in \Gamma \}$ is compact, because it is the image of the compact subset $\{ y \mid (q,m,y) \in X \}$ under $P_q$.
By the cylindrical cell decomposition with respect to the order $(q,m,v)$ of the coordinates, there is a partition of $\R^{d+2}$ into finitely many definable subsets, called cells, such that $\Gamma$ is a union of cells and that any cell $\Delta \subseteq \Gamma$ is one of the following subsets for a definable subset $B \subseteq \R^{d+1}$ whose intersection $B_q := \{ m \mid (q,m) \in B \}$ with the line over any $q$ is empty, a point, or an open interval, and for continuous definable functions $\underline{h} \leq \overline{h}$ on $B$: the graph of $\underline{h} = \overline{h}$, or the subset $\{ (q,m,v) \mid (q,m) \in B,\ \underline{h}(q,m) < v < \overline{h}(q,m) \}$; here the functions are finite because the subsets $\{ v \mid (q,m,v) \in \Gamma \}$ are bounded, and their graphs are contained in $\Gamma$ because these subsets are closed.
Let $N_1$ be the number of the cells contained in $\Gamma$.

\begin{claim}\label{claim:uni:mono}
There is an integer $\nu \geq 0$ depending only on $n$, $k$, and $\kappa$ such that, for any cell $\Delta \subseteq \Gamma$ with $B$, $\underline{h}$, and $\overline{h}$ as above, there are maps $y \colon B \to \R^n$ and $z \colon \Gamma \to \R^n$ with the following properties:
\begin{enumerate}
\item For any $(q,m) \in B$, we have $(q,m,y(q,m)) \in X$ and $P_q(y(q,m)) = \underline{h}(q,m)$.
For any $(q,m,v) \in \Gamma$, we have $(q,m,z(q,m,v)) \in X$ and $P_q(z(q,m,v)) = v$.
\item For any $q$, the subset $B_q$ is the union of at most $\nu$ points and at most $\nu + 1$ open intervals on each of which any component of the map $m \mapsto y(q,m)$ is continuous and monotone.
\item For any $(q,m) \in B$, the interval $(\underline{h}(q,m), \overline{h}(q,m))$ is the union of at most $\nu$ points and at most $\nu + 1$ open intervals on each of which any component of the map $v \mapsto z(q,m,v)$ is continuous and monotone.
\end{enumerate}
\end{claim}

\begin{proof}[Proof of Claim~\ref{claim:uni:mono}]
Since there are finitely many cells, it suffices to show the assertion for each cell.
Fix any cell $\Delta \subseteq \Gamma$ with $B$, $\underline{h}$, and $\overline{h}$ as above.
By the definable choice, there are definable maps $y \colon B \to \R^n$ and $z \colon \Gamma \to \R^n$ with $(q,m,y(q,m)) \in X$ and $P_q(y(q,m)) = \underline{h}(q,m)$ for any $(q,m) \in B$, and with $(q,m,z(q,m,v)) \in X$ and $P_q(z(q,m,v)) = v$ for any $(q,m,v) \in \Gamma$.
For any component $y_i$ of the map $y$, the subset of the points $(q,m) \in B$ such that $m$ is an interior point of $B_q$ and that there is no neighborhood of $m$ in $B_q$ on which the function $y_i(q,\cdot)$ is continuous and either constant, strictly increasing, or strictly decreasing is definable, and its intersection with the line over any $q$ is finite by the monotonicity theorem.
On any open interval contained in $B_q$ which is disjoint from these subsets for the components of $y$, any component of $y(q,\cdot)$ is continuous and monotone, because, for each component, the three properties on neighborhoods of the points define pairwise disjoint open subsets which cover the interval.
The same holds for the components of the map $z$ and the lines over the points $(q,m)$.
Therefore, by the uniform finiteness, there is an integer $\nu \geq 0$ with the properties (2) and (3), and, since the cell $\Delta$ is determined by $n$, $k$, and $\kappa$, we can choose $\nu$ depending only on $n$, $k$, and $\kappa$.
\end{proof}

Let $\nu$ be the integer in Claim~\ref{claim:uni:mono}.

\begin{claim}\label{claim:uni:cell}
For any cell $\Delta \subseteq \Gamma$ with $B$, $\underline{h}$, and $\overline{h}$ as above, any $q$, and any $m' \leq m$ in $B_q$, we have $\vert\underline{h}(q,m) - \underline{h}(q,m')\vert \leq 4n(\nu+1)\, E_q\, m^{k+\kappa}$ and $\overline{h}(q,m) - \underline{h}(q,m) \leq 4n(\nu+1)\, E_q\, m^{k+\kappa}$.
\end{claim}

\begin{proof}[Proof of Claim~\ref{claim:uni:cell}]
Fix any cell $\Delta \subseteq \Gamma$ with $B$, $\underline{h}$, and $\overline{h}$ as above, let $y$ and $z$ be maps as in Claim~\ref{claim:uni:mono}, fix any $q$, and let $[s,s']$ be a closed interval contained in one of the open intervals for $B_q$.
For any $s = m_0 < m_1 < \cdots < m_l = s'$, since any component of $m \mapsto y(q,m)$ is monotone on $[s,s']$ with values in $[-s',s']$, we have $\sum_{i=0}^{l-1} \vert y(q,m_{i+1}) - y(q,m_i)\vert \leq 2n s'$.
Since $\vert\nabla P_q\vert \leq E_q\, s'^{k-1+\kappa}$ on the compact subset $y(q,[s,s'])$ and $E_q > 0$, by the uniform continuity of $\nabla P_q$ on compact subsets and of $m \mapsto y(q,m)$ on $[s,s']$, the points $m_i$ can be chosen so that $\vert\nabla P_q\vert \leq 2 E_q\, s'^{k-1+\kappa}$ on the segment between $y(q,m_i)$ and $y(q,m_{i+1})$ for any $i$, and so
\[
\vert\underline{h}(q,s') - \underline{h}(q,s)\vert \leq \sum_{i=0}^{l-1} \vert P_q(y(q,m_{i+1})) - P_q(y(q,m_i))\vert \leq 2 E_q\, s'^{k-1+\kappa} \cdot 2n s' = 4n\, E_q\, s'^{k+\kappa} .
\]
Since $\underline{h}(q,\cdot)$ is continuous on $B_q$ and $B_q$ is the union of at most $\nu$ points and at most $\nu+1$ such open intervals, the first inequality holds.
Fix any $(q,m) \in B$, and let $[v,v']$ be a closed interval contained in one of the open intervals for $(\underline{h}(q,m), \overline{h}(q,m))$.
By the same argument for the map $v \mapsto z(q,m,v)$, whose values have norm $m$, and the equality $P_q(z(q,m,v)) = v$, we have $v' - v \leq 4n\, E_q\, m^{k+\kappa}$, and so the second inequality holds.
\end{proof}

Let $U$, $E$, $F$, and $a$ be as in the statement.
By a translation, we may assume that $a = 0$.
Let $P$ be the Taylor polynomial of $F$ at $0$ of degree $k$, and let $q$ be the point with $P_q = P$ and $E_q = E$.
Since $U$ is convex, by the Taylor theorem with the integral remainder and the assumption on $D^kF$, we have $\vert F(y) - P(y)\vert \leq E\,\vert y\vert^{k+\kappa}$ and $\vert\nabla F(y) - \nabla P(y)\vert \leq E\,\vert y\vert^{k-1+\kappa}$ for any $y \in U$.
Therefore, for any $y \in \mathrm{Crit}(F) \setminus \{0\}$, we have $(q,\vert y\vert,y) \in X$ and $(q,\vert y\vert,P(y)) \in \Gamma$.
For any cell $\Delta \subseteq \Gamma$, let $Y_\Delta$ be the subset of the points $y \in \mathrm{Crit}(F) \setminus \{0\}$ with $(q,\vert y\vert,P(y)) \in \Delta$.
Fix any cell $\Delta \subseteq \Gamma$ and any $y, y' \in Y_\Delta$ with $m' := \vert y'\vert \leq m := \vert y\vert$.
Since $\underline{h}(q,m) \leq P(y) \leq \overline{h}(q,m)$ and $\underline{h}(q,m') \leq P(y') \leq \overline{h}(q,m')$, by Claim~\ref{claim:uni:cell}, we have
\[
\begin{split}
\vert P(y) - P(y')\vert &\leq \vert P(y) - \underline{h}(q,m)\vert + \vert\underline{h}(q,m) - \underline{h}(q,m')\vert + \vert\underline{h}(q,m') - P(y')\vert
\\
&\leq 4n(\nu+1)\, E\, \bigl( m^{k+\kappa} + m^{k+\kappa} + m'^{k+\kappa} \bigr) \leq 12n(\nu+1)\, E\, m^{k+\kappa}
\end{split}
\]
and so
\[
\begin{split}
\vert F(y) - F(y')\vert &\leq \vert F(y) - P(y)\vert + \vert P(y) - P(y')\vert + \vert P(y') - F(y')\vert
\\
&\leq E\, m^{k+\kappa} + 12n(\nu+1)\, E\, m^{k+\kappa} + E\, m'^{k+\kappa} \leq (12n(\nu+1) + 2)\, E\, m^{k+\kappa} .
\end{split}
\]
Therefore, the assertion holds for $C_1 := 12n(\nu+1) + 2$.
\end{proof}

Let $N_1$ and $C_1$ be as in Lemma~\ref{lem:uni:classes}, and put $c_1 := 3^{k+\kappa} C_1$ and $p := \sum_{i=0}^{N_1+1} N_1^i$.

\begin{lemma}\label{lem:uni:ramsey}
For any $U$, $E > 0$, and $F$ as in Lemma~\ref{lem:uni:classes}, any finite subset $S \subseteq \mathrm{Crit}(F)$ with $\vert F(x) - F(y)\vert > c_1 E\,\vert x - y\vert^{k+\kappa}$ for any $x \neq y \in S$ has fewer than $p$ points.
\end{lemma}

\begin{proof}
Assume that $S$ has at least $p$ points, and put $s := N_1 + 1$.
For any $a \in U$ and any $y \neq y' \in S$ which belong to the same one of the subsets $Y_1, \ldots, Y_{N_1}$ in Lemma~\ref{lem:uni:classes} for $a$, we have $c_1 E\,\vert y - y'\vert^{k+\kappa} < C_1 E \max\{\vert y - a\vert, \vert y' - a\vert\}^{k+\kappa}$, and so
\begin{equation}\label{eq:uni:third}
\vert y - y'\vert < \tfrac{1}{3} \max\{ \vert y - a\vert, \vert y' - a\vert \} .
\end{equation}
Define points $a_i$ and subsets $S_i \subseteq S$ with at least $\sum_{l=0}^{s-i} N_1^l$ points for $i \in \{0, \ldots, s\}$ by induction as follows.
Put $S_0 := S$.
If $S_i$ is defined, then fix a point $a_i \in S_i$, and, if $i < s$, let $S_{i+1}$ be one of the intersections of $S_i - \{a_i\}$ and the subsets $Y_1, \ldots, Y_{N_1}$ for $a_i$ with the largest number of points, which has at least $\bigl( \sum_{l=0}^{s-i} N_1^l - 1 \bigr)/N_1 = \sum_{l=0}^{s-i-1} N_1^l$ points.
Put $\rho_i := \vert a_i - a_s\vert$ for any $i \in \{0, \ldots, s-1\}$.
Then $\rho_i > 0$.
For any $i, j \in \{0, \ldots, s-1\}$ with $i < j$, the points $a_j$ and $a_s$ are distinct points of $S_{i+1}$, and so, by the inequality~\eqref{eq:uni:third} for $a := a_i$, we have $\rho_j < \frac{1}{3} \max\{ \vert a_j - a_i\vert, \rho_i \} \leq \frac{1}{3} (\rho_i + \rho_j)$, which implies that $\rho_j < \rho_i/2$.
Since the points $a_0, \ldots, a_{N_1}$ are $N_1 + 1$ points of $\mathrm{Crit}(F) - \{a_s\}$, there are $i < j$ in $\{0, \ldots, N_1\}$ such that $a_i$ and $a_j$ belong to the same one of the subsets $Y_1, \ldots, Y_{N_1}$ for $a_s$.
By the inequality~\eqref{eq:uni:third} for $a := a_s$, we have $\vert a_i - a_j\vert < \frac{1}{3} \max\{\rho_i, \rho_j\} = \rho_i/3$, which contradicts that $\vert a_i - a_j\vert \geq \rho_i - \rho_j > \rho_i/2$.
\end{proof}

We now prove Theorem~\ref{thm:uniform}, which follows from Lemma~\ref{lem:uni:ramsey}.

\begin{proof}[Proof of Theorem~\ref{thm:uniform}]
Put $c := c_1\, p^{k+\kappa-1}$ and $N := p - 1$.
Let $U$, $E$, and $F$ be as in the statement.

Suppose that $E > 0$.
We say that a finite sequence $x_1, \ldots, x_l$ of points of $\mathrm{Crit}(F)$ with $l \geq 1$ is a \emph{steep sequence} of length $l$ if $F(x_i) - F(x_{i+1}) > c\,E\,\vert x_i - x_{i+1}\vert^{k+\kappa}$ for any $i \in \{1, \ldots, l-1\}$.
For any steep sequence $x_1, \ldots, x_l$ with $l \leq p$ and any $i < j$ in $\{1, \ldots, l\}$, by the convexity of the function $x \mapsto x^{k+\kappa}$ on $[0,\infty)$, we have
\[
F(x_i) - F(x_j) > c\,E \sum_{u=i}^{j-1} \vert x_u - x_{u+1}\vert^{k+\kappa} \geq c\,E\,(j-i)^{1-k-\kappa}\, \vert x_i - x_j\vert^{k+\kappa} \geq c_1 E\,\vert x_i - x_j\vert^{k+\kappa} ,
\]
and so $l < p$ by Lemma~\ref{lem:uni:ramsey}.
Since the first $p$ points of a steep sequence of length at least $p$ form a steep sequence, any steep sequence has length at most $p - 1$.
For any $x \in \mathrm{Crit}(F)$, denote by $r(x) \in \{1, \ldots, p-1\}$ the maximum of the lengths of the steep sequences whose first points are $x$, and put $Z_r := \{ x \in \mathrm{Crit}(F) \mid r(x) = r \}$ for any $r \in \{1, \ldots, p-1\}$.
Assume that there are $r$ and $x, y \in Z_r$ with $F(x) - F(y) > c\,E\,\vert x - y\vert^{k+\kappa}$.
Then the sequence of $x$ and the points of a steep sequence of length $r$ whose first point is $y$ is a steep sequence of length $r+1$, which contradicts that $r(x) = r$.
Therefore, the assertion holds.

Suppose that $E = 0$.
Assume that $F(\mathrm{Crit}(F))$ has at least $p$ points, and fix a subset $S \subseteq \mathrm{Crit}(F)$ of $p$ points at which the values of $F$ are pairwise distinct.
Then there is a number $E' > 0$ with $\vert F(x) - F(y)\vert > c_1 E'\,\vert x - y\vert^{k+\kappa}$ for any $x \neq y \in S$, which contradicts Lemma~\ref{lem:uni:ramsey} for $E'$.
Therefore, the subset $F(\mathrm{Crit}(F))$ has at most $p - 1$ points, and the assertion holds for the inverse images of these points in $\mathrm{Crit}(F)$.
\end{proof}

\appendix

\section{Proof of Lemma~\ref{nec:fact:perimeter}}\label{nec:app:perimeter}

In this appendix, we prove Lemma~\ref{nec:fact:perimeter}.
Let $n \geq 2$ be an integer.
We use the following property of neighborhoods.

\begin{lemma}\label{nec:lem:semigroup}
For any subset $T \subseteq \R^n$ and any $a, b > 0$, we have $B_b(B_a(T)) = B_{a+b}(T)$.
\end{lemma}

\begin{proof}
By the triangle inequality, we have $B_b(B_a(T)) \subseteq B_{a+b}(T)$.
Conversely, fix any $x \in B_{a+b}(T)$.
Then there is a point $y \in T$ with $\vert x - y\vert < a+b$.
The point $z := y + \frac{a}{a+b}(x - y) \in \R^n$ satisfies $\vert z - y\vert = \frac{a}{a+b} \vert x - y\vert < a$ and $\vert x - z\vert = \frac{b}{a+b} \vert x - y\vert < b$, and so $x \in B_b(B_a(T))$.
Therefore, we have $B_{a+b}(T) \subseteq B_b(B_a(T))$.
\end{proof}

\begin{lemma}\label{nec:lem:dini}
For any $\rho > 0$, any $\gamma \in \R$, and any non-decreasing function $V \colon [0,\rho] \to \R$ with $V(\rho) - V(0) < \gamma \rho$, there are $t_* \in [0,\rho)$ and $\eta_* \in (0, \rho - t_*]$ such that $V(t_* + h) - V(t_*) \leq \gamma h$ for any $h \in (0,\eta_*]$.
\end{lemma}

\begin{proof}
Assume that the assertion fails.
Then, for any $t \in [0,\rho)$ and any $\eta_* \in (0,\rho - t]$, there is $h \in (0,\eta_*]$ with $V(t+h) - V(t) > \gamma h$.
Define $G \colon [0,\rho] \to \R$ by $G(t) := V(t) - \gamma t$, and put $\tau := \sup \{ t \in [0,\rho] \mid G(t) \geq G(0) \}$.

\begin{claim}\label{claim:dini}
We have $G(\tau) \geq G(0)$.
\end{claim}

\begin{proof}[Proof of Claim~\ref{claim:dini}]
By the definition of $\tau$, there are numbers $t_l \in [0,\tau]$ for any $l \in \mathbb{Z}_{\geq 0}$ with $G(t_l) \geq G(0)$ and $\lim_{l \to \infty} t_l = \tau$.
Since $V$ is non-decreasing, we have
\[
G(\tau) = V(\tau) - \gamma \tau \geq V(t_l) - \gamma \tau = G(t_l) - \gamma (\tau - t_l) \geq G(0) - \gamma (\tau - t_l)
\]
for any $l \in \mathbb{Z}_{\geq 0}$, and so $G(\tau) \geq G(0)$.
\end{proof}

If $\tau < \rho$, then, by the assumption, there is $h \in (0, \rho - \tau]$ with $V(\tau + h) - V(\tau) > \gamma h$, and so, by Claim~\ref{claim:dini}, we have $G(\tau + h) > G(\tau) \geq G(0)$, which contradicts the definition of $\tau$.
Thus, we have $\tau = \rho$ and $G(\rho) \geq G(0)$, which means that $V(\rho) - V(0) \geq \gamma\rho$.
This contradicts the hypothesis.
\end{proof}

\begin{lemma}\label{nec:lem:small}
For any bounded subset $S \subseteq \R^n$ and any $\varepsilon > 0$, there are a bounded measurable subset $T \subseteq \R^n$ with $S \subseteq T$ and a number $\eta_* > 0$ such that $\Leb(B_h(T) - T) \leq (P(S) + \varepsilon)\, h$ for any $h \in (0,\eta_*]$.
\end{lemma}

\begin{proof}
By the definition of $P(S)$, there are a bounded measurable subset $T' \subseteq \R^n$ with $S \subseteq T'$ and a number $\rho > 0$ with $\Leb(B_\rho(T') - T') < (P(S) + \varepsilon)\rho$.
Define $V \colon [0,\rho] \to \R$ by $V(0) := \Leb(T')$ and $V(t) := \Leb(B_t(T'))$ for any $t \in (0,\rho]$.
Since $T' \subseteq B_t(T') \subseteq B_{t'}(T')$ for any $0 < t \leq t' \leq \rho$, the function $V$ is non-decreasing, and $V(\rho) - V(0) = \Leb(B_\rho(T') - T') < (P(S) + \varepsilon)\rho$.
By Lemma~\ref{nec:lem:dini} for $\gamma = P(S) + \varepsilon$, there are $t_* \in [0,\rho)$ and $\eta_* \in (0,\rho - t_*]$ such that $V(t_* + h) - V(t_*) \leq (P(S) + \varepsilon) h$ for any $h \in (0,\eta_*]$.
Put $T := T'$ if $t_* = 0$ and $T := B_{t_*}(T')$ if $t_* > 0$.
Then $T$ is a bounded measurable subset with $S \subseteq T' \subseteq T$ and $\Leb(T) = V(t_*)$.
For any $h \in (0,\eta_*]$, we have $B_h(T) = B_{t_* + h}(T')$ by the definition of $T$ and Lemma~\ref{nec:lem:semigroup}, and so $\Leb(B_h(T) - T) = V(t_* + h) - V(t_*) \leq (P(S) + \varepsilon) h$, because $T \subseteq B_h(T)$.
\end{proof}

\begin{proof}[Proof of Lemma~\ref{nec:fact:perimeter}]
Fix any bounded measurable subset $S \subseteq \R^n$.
Let $T \subseteq \R^n$ be a bounded measurable subset with $S \subseteq T$ and let $\rho > 0$.
We may assume that $\Leb(T) > 0$.
For any compact subset $K \subseteq T$ with $\Leb(K) > 0$, since $B_\rho(K) = K + B_\rho(0)$, the Brunn--Minkowski inequality implies that $\Leb(B_\rho(T))^{1/n} \geq \Leb(B_\rho(K))^{1/n} \geq \Leb(K)^{1/n} + \omega_n^{1/n} \rho$.
Since $\Leb(T)$ is the supremum of the numbers $\Leb(K)$ over the compact subsets $K \subseteq T$, we have $\Leb(B_\rho(T))^{1/n} \geq \Leb(T)^{1/n} + \omega_n^{1/n}\rho$.
By the inequality $(x + y)^n - x^n \geq n x^{n-1} y$ for any $x, y \geq 0$ and by $T \subseteq B_\rho(T)$, we obtain that
\[
\Leb(B_\rho(T) - T) = \Leb(B_\rho(T)) - \Leb(T) \geq n\, \omega_n^{\frac{1}{n}}\, \rho\, \Leb(T)^{\frac{n-1}{n}} \geq \gamma_n\, \rho\, \Leb(S)^{\frac{n-1}{n}}.
\]
Since $T$ and $\rho$ are chosen arbitrarily, the statement (1) holds.

The statement (2) follows from the definition of $P(S)$, because $S \in \mathcal{T}(S)$.

Let $\Theta$, $\alpha$, $F_\theta$, $S_i$, and $\lambda_i$ be as in the statement (3).
By the hypothesis, we have $F_\theta \subseteq F_{\theta'}$ for any $0 \leq \theta \leq \theta' \leq \Theta$.
Fix any $\varepsilon > 0$.
By Lemma~\ref{nec:lem:small}, for any $i \in \{1, \ldots, m\}$, there are $T_i \in \mathcal{T}(S_i)$ and a number $\eta_i > 0$ such that $\Leb(B_{h'}(T_i) - T_i) \leq (P(S_i) + \varepsilon)\, h'$ for any $h' \in (0,\eta_i]$.
Fix any $l_0 \in \mathbb{Z}_{\geq 1}$ such that the number $h := \Theta/l_0$ satisfies $\alpha h \leq \eta_i$ for any $i \in \{1, \ldots, m\}$, and put $\theta_l := lh$ for any $l \in \{0, \ldots, l_0\}$.
For any $l \in \{0, \ldots, l_0 - 1\}$, let $A_l \subseteq \{1, \ldots, m\}$ be the subset of the indices $i$ with $S_i \cap F_{\theta_{l+1}} \neq \emptyset$ and $S_i \not\subseteq F_{\theta_l}$.

\begin{claim}\label{claim:per:count}
For any $i \in \{1, \ldots, m\}$, the number of the integers $l \in \{0, \ldots, l_0 - 1\}$ with $i \in A_l$ is at most $\lambda_i/h + 2$.
\end{claim}

\begin{proof}[Proof of Claim~\ref{claim:per:count}]
Fix any $i \in \{1, \ldots, m\}$.
We may assume that there is such an integer.
Let $l_1 \leq l_2$ be the minimal one and the maximal one of such integers.
If $l_2 \geq l_1 + 1$, then $\theta_{l_1+1} \leq \theta_{l_2}$, $S_i \cap F_{\theta_{l_1+1}} \neq \emptyset$, and $S_i \not\subseteq F_{\theta_{l_2}}$, and so $(l_2 - l_1 - 1) h = \theta_{l_2} - \theta_{l_1+1} \leq \lambda_i$ by the hypothesis.
Therefore, we have $l_2 - l_1 + 1 \leq \lambda_i/h + 2$ in any case.
\end{proof}

\begin{claim}\label{claim:per:step}
For any $l \in \{0, \ldots, l_0 - 1\}$, we have
\[
\alpha h\, P(F_0) \leq \Leb\Bigl( (F_{\theta_{l+1}} - F_{\theta_l}) \setminus \bigcup_{i=1}^m S_i \Bigr) + \alpha h \sum_{i \in A_l} (P(S_i) + \varepsilon).
\]
\end{claim}

\begin{proof}[Proof of Claim~\ref{claim:per:step}]
Fix any $l \in \{0, \ldots, l_0 - 1\}$.
The subset $Z_l := F_{\theta_l} \cup \bigcup_{i \in A_l} T_i$ belongs to $\mathcal{T}(F_0)$, and so $\alpha h\, P(F_0) \leq \Leb(B_{\alpha h}(Z_l) - Z_l)$ by the definition of $P(F_0)$.
Since $B_{\alpha h}(Z_l) = B_{\alpha h}(F_{\theta_l}) \cup \bigcup_{i \in A_l} B_{\alpha h}(T_i)$ and $B_{\alpha h}(F_{\theta_l}) \subseteq F_{\theta_{l+1}}$, we have
\[
B_{\alpha h}(Z_l) - Z_l \subseteq \Bigl( F_{\theta_{l+1}} \setminus \Bigl( F_{\theta_l} \cup \bigcup_{i \in A_l} T_i \Bigr) \Bigr) \cup \bigcup_{i \in A_l} \bigl( B_{\alpha h}(T_i) - T_i \bigr).
\]
For any $i \in \{1, \ldots, m\} - A_l$, we have $S_i \cap (F_{\theta_{l+1}} - F_{\theta_l}) = \emptyset$, because a point of this intersection would show that $S_i \cap F_{\theta_{l+1}} \neq \emptyset$ and $S_i \not\subseteq F_{\theta_l}$.
Since $S_i \subseteq T_i$ and $\Leb(B_{\alpha h}(T_i) - T_i) \leq (P(S_i) + \varepsilon)\, \alpha h$ for any $i \in A_l$, we obtain that
\[
\begin{split}
\alpha h\, P(F_0) &\leq \Leb(B_{\alpha h}(Z_l) - Z_l) \leq \Leb\Bigl( F_{\theta_{l+1}} \setminus \Bigl( F_{\theta_l} \cup \bigcup_{i \in A_l} T_i \Bigr) \Bigr) + \sum_{i \in A_l} \Leb(B_{\alpha h}(T_i) - T_i)
\\
&\leq \Leb\Bigl( (F_{\theta_{l+1}} - F_{\theta_l}) \setminus \bigcup_{i=1}^m S_i \Bigr) + \alpha h \sum_{i \in A_l} (P(S_i) + \varepsilon).
\end{split}
\]
\end{proof}

Since $F_\Theta - F_0 = \bigsqcup_{l = 0}^{l_0 - 1} (F_{\theta_{l+1}} - F_{\theta_l})$ and $l_0 h = \Theta$, taking the sum over $l$ of the inequality in Claim~\ref{claim:per:step}, by Claim~\ref{claim:per:count}, we obtain that
\[
\begin{split}
\alpha\, \Theta\, P(F_0) = \sum_{l=0}^{l_0-1} \alpha h\, P(F_0) &\leq \Leb\Bigl( F_\Theta \setminus \Bigl( F_0 \cup \bigcup_{i=1}^m S_i \Bigr) \Bigr) + \alpha h \sum_{l=0}^{l_0-1} \sum_{i \in A_l} (P(S_i) + \varepsilon)
\\
&\leq \Leb\Bigl( F_\Theta \setminus \Bigl( F_0 \cup \bigcup_{i=1}^m S_i \Bigr) \Bigr) + \alpha h \sum_{i=1}^m \Bigl( \frac{\lambda_i}{h} + 2 \Bigr) (P(S_i) + \varepsilon)
\\
&= \Leb\Bigl( F_\Theta \setminus \Bigl( F_0 \cup \bigcup_{i=1}^m S_i \Bigr) \Bigr) + \alpha \sum_{i=1}^m (\lambda_i + 2h)(P(S_i) + \varepsilon).
\end{split}
\]
Since the integer $l_0$ can be chosen arbitrarily large and $\varepsilon > 0$ is chosen arbitrarily, the statement (3) holds.
\end{proof}

\section*{Use of AI tools}
The author used Claude Opus (Anthropic) to develop ideas, to find, write, and check proofs, including those of the main theorems, to draft and revise the text, to prepare the figures, and to search the literature. 
The author reviewed and revised the manuscript, and takes full responsibility for its content.

\bibliographystyle{amsplain}
\bibliography{problem5}

\end{document}